\documentclass{article}
\usepackage{graphicx} 
\usepackage{cancel}

\usepackage{stackengine}
\stackMath
\makeatletter

\newcommand{\tsupaux}[2]{%
  \stackon[-1.3ex]{%
    \stackon[-1ex]{\m@th#1#2}{\mathchar"307E}%
  }{\mathchar"307E}%
}

\makeatother

\usepackage{titlesec}
\usepackage{comment}
\usepackage{amsmath, amsthm, amsfonts, amssymb, xcolor, mathtools, tikz}
 \usetikzlibrary{patterns}
 \usetikzlibrary{patterns.meta}
\newcommand{\sectionbreak}{\ifnum\value{section}>1 \clearpage\fi}
\usepackage{stmaryrd}
\newtheorem{theorem}{Theorem}[section]
\newtheorem{definition}[theorem]{Definition}
\newtheorem{proposition}[theorem]{Proposition}
\newtheorem{lemma}[theorem]{Lemma}
\newtheorem{corollary}[theorem]{Corollary}
\newtheorem{claim}[theorem]{Claim}

\newtheorem{conjecture}[theorem]{Conjecture}

\theoremstyle{remark} 
\newtheorem{remark}[theorem]{Remark}

\title{Boundary Rigidity of Thin Bands}

\author{Tal Hershko\thanks{Department of Mathematics, California Institute of Technology, 1200 E California Blvd, MC 253-37, Pasadena, CA 91125, USA.\\
Emails: \texttt{thershko@caltech.edu} (T.~Hershko), \texttt{lsoldevi@caltech.edu} (L.~Soldevilla Estrada), \texttt{aysong@caltech.edu} (A.~Song)}
\and Luis Soldevilla Estrada\footnotemark[1]
\and Antoine Song\footnotemark[1]}

\date{\today}

\begin{document}

\maketitle

\begin{abstract}
    We show that thin tubular neighborhoods of compact submanifolds (of codimension at least 1) inside simple manifolds are minimal fillings and boundary rigid. 
Our proof partly builds on a framework developed by Burago-Ivanov. However, in contrast to all previous works on minimal fillings we are aware of, we do not use a projection argument but instead a slicing argument from minimal surface theory. 
Our main result gives new examples of minimal fillings and boundary rigid domains, and qualitatively generalizes Burago-Ivanov's theorem on almost Euclidean domains.
\end{abstract}

\section{Introduction}\label{sec:introduction}

\subsection{Background}

The boundary rigidity problem, a fundamental question in Riemannian geometry, asks which Riemannian manifolds are \emph{boundary rigid}. Consider a connected, compact Riemannian $n$-manifold $(M,g)$. It is called boundary rigid when it is fully determined by the restriction of Riemannian distance $d_g$ on the boundary. More precisely, being boundary rigid means that for any  connected, compact Riemannian $n$-manifold $(\tilde{M},\tilde{g})$, if  $\partial \tilde{M}=\partial M$ and $d_{\tilde{g}}(x,y)=d_g(x,y)$ for any $x,y\in \partial M$, then  $(\tilde{M},\tilde{g})$ is isometric to $(M,g)$ via a boundary-preserving isometry.

Easy constructions show that not all compact Riemannian manifolds are boundary rigid. For example, consider a disk which is flat except near the center, where there is a large localized bump. Since shortest paths joining pairs of boundary points avoid the bump, the boundary distance function does not detect the geometry of the bump.

To rule out counterexamples of this type, it is natural to impose the additional assumption of simplicity. Recall that a Riemannian manifold $(M,g)$ is \emph{simple}
if it is compact and connected with strictly convex boundary,
any two points in $M$ are joined by a unique geodesic,
and geodesics have no conjugate points \cite[Section 3.8]{PaternainSaloUhlmann2023}. In particular, every interior point of a simple manifold lies on a minimizing geodesic joining two boundary points. We note that every simple $n$-dimensional manifold is diffeomorphic to the closed unit disk $\mathbb{D}^n$
\cite[Proposition 3.8.5]{PaternainSaloUhlmann2023},
and can thus be identified with $(\mathbb{D}^n,g)$ for some Riemannian metric $g$.

The following well-known conjecture of Michel \cite{Michel1981} has guided most of the work on the boundary rigidity problem.

\begin{conjecture}[Michel \cite{Michel1981}]
Every simple manifold is boundary rigid.
\end{conjecture}

There has been a lot of activity around this question. 
Pestov and Uhlmann proved boundary rigidity for two-dimensional simple manifolds \cite[Theorem 1.1]{PestovUhlmann2005}. 
Stefanov and Uhlmann established generic local uniqueness and stability results for simple metrics \cite{StefanovUhlmann2005}. 
More recently, a far-reaching result of Stefanov, Uhlmann, and Vasy \cite{StefanovUhlmannVasy2021} establishes boundary
rigidity within the class of simple Riemannian manifolds satisfying
a certain convex foliation condition. This condition is
satisfied, for instance, if the sectional curvature is
everywhere nonnegative or everywhere nonpositive, or if
the manifold has no focal points. The analysis in the two previous papers is based on the geodesic X-ray transform of symmetric two-tensors 
which, by linearizing distances, associates to a metric perturbation an integral along any geodesic. 

The work of Burago and Ivanov \cite{Burago-Ivanov-2010, Burago-Ivanov-2013} introduced a different strategy to tackle the Michel conjecture by extending it to a stronger conjecture. In order to state the new problem and the result of Burago and Ivanov, we define $(M,g)$ to be a \emph{minimal filling} when the following holds:   for every compact Riemannian manifold $(\tilde{M},\tilde{g})$ with $\partial \tilde{M} = \partial M$, if $ d_{\tilde{g}}(x,y)\geq d_{g}(x,y)$ for all $x,y\in \partial M$ then $\mathrm{vol}_{\tilde{g}}(\tilde{M})\geq \mathrm{vol}_g(M).$
We say that $(M,g)$ is a \emph{strict minimal filling} if, in addition, the equality $\mathrm{vol}_{\tilde{g}}(\tilde{M}) = \mathrm{vol}_g(M)$ implies that $(\tilde{M},\tilde{g})$ is isometric to $(M,g)$ via a boundary-preserving isometry \cite[Definition 1.3]{Burago-Ivanov-2010}. We also write \emph{strict orientable minimal filling} if the comparison is done only among orientable competitors $(\tilde{M},\tilde{g})$.

\begin{conjecture}[Burago-Ivanov \cite{Burago-Ivanov-2010}]\label{conj:Conj_min_filling}
    Every simple manifold is a strict minimal filling. 
\end{conjecture}

Since strict (orientable) filling minimality implies
boundary rigidity for simple Riemannian manifolds
(see \cite[pp.~1186--1187]{Burago-Ivanov-2010}),
the above conjecture strengthens Michel's conjecture. 

Ivanov  \cite{ivanov2011filling} proved Conjecture \ref{conj:Conj_min_filling}  in dimension $2$ . Burago and Ivanov \cite[Theorem 1]{Burago-Ivanov-2010} proved 
strict orientable filling minimality, and thus boundary rigidity, for smooth domains with metrics sufficiently $C^2$-close to the Euclidean metric. Their follow-up paper \cite[Theorem 1.3]{Burago-Ivanov-2013} and a paper of Ruan \cite{Ruan2024} show analogous results using the same framework for metrics close to hyperbolic metrics and more generally to negatively curved symmetric metrics.
A key part of the proof of Burago and Ivanov and the other papers is the use of a ``projection method'', one of the rare general methods for comparing volumes between manifolds. The method can roughly be described as follows: 

\emph{To prove that the $n$-dimensional manifold $(\tilde{M},\tilde{g})$ has larger volume than another $n$-dimensional manifold $(M,g)$, construct a map  $\Phi:\tilde{M}\to M$ whose Jacobian satisfies $|J\Phi|\leq 1$.}

We remark that strict filling minimality is a very strong property. One aspect that makes this property difficult to establish is that the competitor manifolds are allowed to have arbitrary topology. Consequently, so far the family of known strict (orientable) minimal fillings is much smaller than the known family of boundary rigid manifolds. 

Our main result adds new examples of strict orientable minimal fillings that we call ``thin bands'', namely thin tubular neighborhoods of compact orientable submanifolds embedded in simple manifolds. The main novelty is in the proof strategy, which differs from Burago-Ivanov and all other works on proving metric minimality results we are aware of: rather than using a projection argument, we employ a slicing argument coming from minimal surface theory.

\subsection{Statement of the main result}

Let $\Sigma$ be a compact submanifold of a Riemannian manifold $(M,g)$ (in this paper, we only consider smoothly embedded submanifolds), possibly with boundary. For $\varepsilon>0$ sufficiently small, we denote by $N_\varepsilon(\Sigma)$ its closed tubular neighborhood
of radius $\varepsilon$, which is defined by
\[
    N_\varepsilon(\Sigma):=\exp^\perp(\nu_{\leq \varepsilon}\Sigma),
\]
where $\exp^\perp$ is the normal exponential map and
$\nu_{\leq \varepsilon}\Sigma$ consists of the normal vectors to
$\Sigma$ of length at most $\varepsilon$.

\begin{figure}[htbp]
\centering

\tikzset{every picture/.style={line width=0.75pt}}

\begin{tikzpicture}[x=0.75pt,y=0.75pt,yscale=-1,xscale=1,scale=0.8]

\definecolor{tubered}{RGB}{208,2,27}

\draw
    (218,118)
    .. controls (218,69.95) and (256.95,31) .. (305,31)
    .. controls (353.05,31) and (392,69.95) .. (392,118)
    .. controls (392,166.05) and (353.05,205) .. (305,205)
    .. controls (256.95,205) and (218,166.05) .. (218,118)
    -- cycle;

\draw[blue,line width=1.5pt]
    (286,92)
    .. controls (267.58,66.49) and (296.85,64.08) .. (317.61,71.24)
    .. controls (326.15,74.19) and (333.25,78.75) .. (335,84)
    .. controls (341,102) and (351,105) .. (341,136)
    .. controls (331,167) and (309,175) .. (289,145)
    .. controls (269,115) and (312,128) .. (286,92)
    -- cycle;

\def\TubeHalfWidth{6.5}

\foreach \i/\cx/\cy/\nx/\ny in {
     1/283.679/88.498/-0.85767/0.51419,
     2/280.435/80.786/-0.98012/0.19840,
     3/282.011/72.818/-0.77805/-0.62820,
     4/289.185/68.710/-0.25382/-0.96725,
     5/297.513/67.743/-0.00381/-0.99999,
     6/305.887/68.381/0.14707/-0.98913,
     7/314.100/70.143/0.27100/-0.96258,
     8/322.011/72.963/0.40433/-0.91461,
     9/329.314/77.092/0.59379/-0.80462,
    10/334.761/83.365/0.92221/-0.38669,
    11/337.862/91.174/0.90866/-0.41755,
    12/341.515/98.744/0.90599/-0.42331,
    13/344.397/106.624/0.97279/-0.23169,
    14/345.241/114.964/0.99979/0.02072,
    15/344.323/123.310/0.98324/0.18230,
    16/342.373/131.484/0.96194/0.27325,
    17/339.791/139.481/0.93683/0.34979,
    18/336.382/147.159/0.88467/0.46622,
    19/331.852/154.225/0.78553/0.61883,
    20/325.857/160.079/0.58258/0.81278,
    21/318.242/163.484/0.19479/0.98084,
    22/309.922/163.120/-0.26765/0.96352,
    23/302.390/159.476/-0.56825/0.82286,
    24/296.058/153.970/-0.72494/0.68881,
    25/290.722/147.483/-0.81070/0.58547,
    26/286.230/140.387/-0.88510/0.46539,
    27/283.556/132.472/-0.99565/0.09314,
    28/286.011/124.671/-0.78201/-0.62327,
    29/291.774/118.558/-0.77330/-0.63404,
    30/294.624/110.852/-0.99985/0.01724,
    31/292.506/102.777/-0.91128/0.41180,
    32/288.387/95.459/-0.83622/0.54839
}{
    \coordinate (out-\i) at
        ({\cx+\TubeHalfWidth*\nx},
         {\cy+\TubeHalfWidth*\ny});

    \coordinate (in-\i) at
        ({\cx-\TubeHalfWidth*\nx},
         {\cy-\TubeHalfWidth*\ny});

    \draw[tubered,line width=0.75pt]
        (in-\i) -- (out-\i);
}

\draw[tubered,line width=1.5pt]
    plot[smooth cycle,tension=0.6] coordinates {
        (out-1)  (out-2)  (out-3)  (out-4)
        (out-5)  (out-6)  (out-7)  (out-8)
        (out-9)  (out-10) (out-11) (out-12)
        (out-13) (out-14) (out-15) (out-16)
        (out-17) (out-18) (out-19) (out-20)
        (out-21) (out-22) (out-23) (out-24)
        (out-25) (out-26) (out-27) (out-28)
        (out-29) (out-30) (out-31) (out-32)
    };

\draw[tubered,line width=1.5pt]
    plot[smooth cycle,tension=0.6] coordinates {
        (in-1)  (in-2)  (in-3)  (in-4)
        (in-5)  (in-6)  (in-7)  (in-8)
        (in-9)  (in-10) (in-11) (in-12)
        (in-13) (in-14) (in-15) (in-16)
        (in-17) (in-18) (in-19) (in-20)
        (in-21) (in-22) (in-23) (in-24)
        (in-25) (in-26) (in-27) (in-28)
        (in-29) (in-30) (in-31) (in-32)
    };

\draw (280,145)
    node[anchor=north east,inner sep=0.75pt,blue]
    {$\Sigma$};

\draw (317,175)
    node[anchor=north,inner sep=0.75pt,tubered]
    {$N_{\varepsilon}(\Sigma)$};

\draw (367,30.4)
    node[anchor=north west,inner sep=0.75pt]
    {$\left(\mathbb{D}^{n},g\right)$};

\end{tikzpicture}

\caption{A thin tubular neighborhood $N_\varepsilon(\Sigma)$ of a compact submanifold $\Sigma$ in a simple manifold $(\mathbb{D}^n,g)$.}
\label{fig:Normal_nbhd_Sigma}
\end{figure}
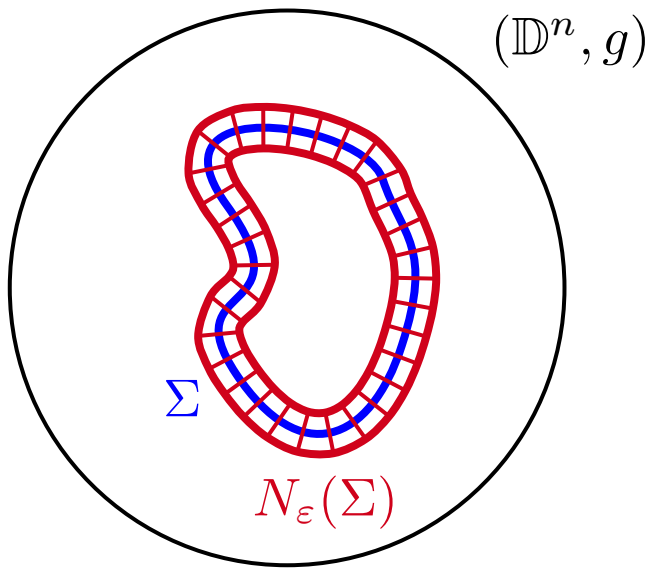

The following theorem is the main result of the paper (see Figure \ref{fig:Normal_nbhd_Sigma}). 

\begin{theorem}\label{thm:main_theorem}
    Let $(\mathbb{D}^n,g)$ be a simple manifold, and let
    $\Sigma\subseteq \mathrm{Int}(\mathbb{D}^n)$ be a
    connected, orientable, compact submanifold
    of dimension $0\leq k<n$, possibly with boundary.
    Then there exists $\varepsilon>0$ such that every
    compact smooth domain $N\subseteq N_\varepsilon(\Sigma)$
    is a strict orientable minimal filling and is
    boundary rigid.

    Moreover, the constant $\varepsilon$ can be chosen to depend
    only on upper bounds on $\|g\|_{C^m}$ and
    $\|\mathrm{II}_\Sigma\|_{C^m}$ for some sufficiently large
    integer $m$, a uniform ellipticity bound on $g$, and a
    positive lower bound on the normal injectivity radius
    of $\Sigma$.
\end{theorem}

A few remarks concerning the main theorem are in order. First, note that when $\Sigma$ is a single point, a sufficiently small tubular
neighborhood $N_\varepsilon(\Sigma)$ is, after rescaling,
close to the Euclidean unit disk. This suggests that Theorem \ref{thm:main_theorem} should
recover some version of the result of Burago and Ivanov \cite{Burago-Ivanov-2010} on boundary rigidity of almost Euclidean manifolds. Indeed, in Corollary \ref{cor:deducing_Burago_Ivanov} we deduce from Theorem \ref{thm:main_theorem} a slightly weaker version of their result, with $C^m$-closeness to the Euclidean metric in place of $C^2$-closeness.

Second, a careful analysis of our proof shows that one may take
$m=8$ in the quantitative assertion of
Theorem \ref{thm:main_theorem}. To keep the focus of the paper on the main geometric ideas and avoid long and technical estimates, we omit the detailed bookkeeping of the geometric bounds involved in the choice of $\varepsilon$.

Finally, although our result assumes orientability of the submanifold $\Sigma$ and of the competitor fillings, we
expect the same proof strategy to apply without any orientability assumptions. The main modification would be to carry out the arguments
involving integral currents in the framework of currents
modulo $2$. We refer the reader to \cite{AmbrosioKatz2011} for the theory of metric currents modulo $p$.

\subsection{Outline of the proof}\label{subsec:proof_outline}

Let $(\mathbb{D}^n,g)$ and $\Sigma$ be as in Theorem \ref{thm:main_theorem}. Let $N_\varepsilon(\Sigma)$
be the closed tubular neighborhood of $\Sigma$ of radius
$\varepsilon>0$, to be chosen sufficiently small, and let $N\subseteq N_{\varepsilon}(\Sigma)$ be a compact smooth domain. From Proposition \ref{prop:fillimg_minimality_implies_boundary_rigidity}, strict orientable filling minimality of $N$ implies boundary rigidity. Therefore, it suffices to prove that $N$ is a strict orientable minimal filling.

To establish filling minimality of $N$, we need to compare its volume with those of its competitor fillings. To that end, we begin by following the approach of Burago and Ivanov, whose general framework is presented in
\cite[Section 3]{Burago-Ivanov-2013}. The idea is to map $N$ and its competitor fillings into a common Hilbert space $\mathcal{L}$ and compare the volumes of their images. Thus, the first step of the proof, which we carry out in Section \ref{sec:minimal_embedding}, is to construct a special embedding $\Phi:N\to\mathcal{L}$
and equip an open neighborhood $\mathcal{U}$ of $\Phi(N)$
with a special Riemannian metric $G$. Here, by ``special'' we mean that $\Phi$ and $G$ satisfy
the conditions in \cite[Definition 3.1]{Burago-Ivanov-2013}
and \cite[Definition 3.4]{Burago-Ivanov-2013}, respectively.
In particular, these conditions ensure that $\Phi$ is an
isometric embedding and that $\Phi(N)$ is a minimal
submanifold of $(\mathcal{U},G)$.

The second step of the proof is to show that for $\varepsilon$ sufficiently small,  $\Phi(N)$ is not only a minimal submanifold of $(\mathcal{U},G)$,
but is in fact strictly volume-minimizing among sufficiently
close competitors. 
It is at this critical step that our approach departs from that of Burago and Ivanov: rather than using a projection
argument, we employ the slicing method of Lawlor and Morgan
\cite{Lawlor-1998, Lawlor-Morgan-1996}. In Section \ref{sec:slicing_method}, we give a self-contained presentation of this method in a general geometric setting, and use it to prove that $\Phi(N)$ is strictly volume-minimizing in a small neighborhood $\mathcal{V}\subseteq \mathcal{U}$. 

The third step is to extend the strict volume minimality of $\Phi(N)$ to competitors that are not necessarily contained in $\mathcal{V}$. The idea is to intersect each competitor with $\mathcal{V}$, thereby obtaining a new competitor that may have additional
boundary along $\partial\mathcal{V}$. In Section
\ref{sec:global_minimality}, we show that, by further reducing $\varepsilon$, strict volume minimality of $\Phi(N)$ can be established among such competitors as well. Finally, in Section \ref{sec:proof_of_main_thm}, we combine
the results of the preceding sections to complete the proof
of Theorem \ref{thm:main_theorem}. 

For the reader's convenience, we include three appendices containing background material and supplementary results. In Appendix \ref{sec:Hilbert_manifolds}, we discuss Hilbert manifolds: manifolds modeled on possibly infinite-dimensional Hilbert spaces. In Appendix \ref{sec:GMT}, we review the theory of metric integral currents, which provide a generalized notion of oriented submanifolds and play an important role in the volume minimization arguments in Sections \ref{sec:slicing_method} and \ref{sec:global_minimality}. Finally, Appendix C contains proofs of two supplementary results: deducing boundary rigidity of almost Euclidean manifolds from our main theorem, and local volume minimality of minimal submanifolds.

\vspace{2em}
\textbf{Acknowledgments:} 
We would like to thank Riccardo Caniato for comments on Theorem \ref{thm:general_minimal_submanifold_slicing}.
A.S. is also grateful to Frank Morgan and Sergei Ivanov for helpful email exchanges at an early stage of this project a few years ago.

A. S. was partially supported by NSF grant DMS-2405175 and an Alfred P. Sloan Research Fellowship.

\vspace{2em}
\textbf{On the use of AI.} 
The research ideas and the proofs were all developed without the use of AI tools.
The authors used Claude (Opus 5.5) and ChatGPT (GPT-6.2) solely to improve the clarity and presentation of the exposition, simplify some technical arguments in existing proofs, create the figures appearing in this manuscript, check for gaps in the mathematical reasoning and assist in verifying the dependence of the constant $\varepsilon$ on the geometric quantities specified in the main theorem. 
All AI-generated simplifying mathematical arguments were independently checked by the authors, who take responsibility for the content of this paper.

\section{A minimal embedding into a Hilbert space}\label{sec:minimal_embedding}

Let $(\mathbb{D}^n,g)$ be a simple manifold, and let $N\subseteq \mathrm{Int}(\mathbb{D}^n)$ be a compact smooth domain. Let $\mathcal{L}:=L^2(\mathbb{S}^{n-1})$ denote the Hilbert space of square-integrable real-valued functions on the sphere $\mathbb{S}^{n-1}=\partial \mathbb{D}^n$. The goal of this section is to construct a special embedding $\Phi:N\rightarrow\mathcal{L}$ and a special Riemannian metric $G$ on an open neighborhood $\mathcal{U}$ of $\Phi(N)$, making $\Phi$ an isometric embedding and $\Phi(N)$ a minimal submanifold of $(\mathcal{U},G)$. We follow the general framework developed by Burago and Ivanov in \cite[Section 3]{Burago-Ivanov-2013}.

We note that Burago and Ivanov work with embeddings into the Banach space $L^\infty(\mathbb{S}^{n-1})$. Since $L^\infty(\mathbb{S}^{n-1})$ is embedded in $L^2(\mathbb{S}^{n-1})$, their embeddings can also be viewed as embeddings into $\mathcal{L}$.

Throughout the paper, we frequently work with Riemannian manifolds modeled on infinite-dimensional Hilbert spaces. We refer the reader to Appendix \ref{sec:Hilbert_manifolds} for the relevant background. 

\subsection{A special embedding}

We begin by introducing some notations and definitions.

Denote $S=\mathbb{S}^{n-1}$, and endow $\mathcal{L}=L^2(S)$ with the normalized $L^2$ metric
\[
\left\langle f _1, f_2\right \rangle _{\mathcal{L}}= \int _S f_1 (s)f_2 (s) d\mathrm{vol}_S(s),
\]
where $\mathrm{vol}_S$ denotes the standard probability measure on the sphere $S$.

Recall that a map $\Phi:N\rightarrow\mathcal{L}$ is \emph{smooth} if it is Fréchet differentiable of every order (see Definitions \ref{def:Frechet_differential} and \ref{def:Frechet_smooth}). A convenient way to construct smooth maps into $\mathcal{L}$ is by specifying a smooth family of \emph{coordinate functions}. More precisely, let $\{\Phi_s:N\rightarrow\mathbb{R}\}_{s\in S}$ be a family of functions such that the map
\[
    N\times S\rightarrow\mathbb{R},\qquad (x,s)\mapsto\Phi_s(x)
\]
is smooth in the usual finite-dimensional sense. Then the map $\Phi:N\rightarrow\mathcal{L}$ defined by $\Phi(x)(s)=\Phi_s(x)$ is smooth (see Remark \ref{rem:coordinate_functions}).

\begin{definition}[{\cite[Definition 3.1]{Burago-Ivanov-2013}}]\label{def:special_embedding}
    Let $\Phi:N\rightarrow\mathcal{L}$ be a smooth embedding with smooth coordinate functions $\{\Phi_s\}_{s\in S}$. We say that $\Phi$ is a \emph{special embedding} if every coordinate function $\Phi_s$ is distance-like, that is, $\|\mathrm{grad}\Phi_s(x)\|=1$ for every $x\in N$, and the map
\begin{equation}\label{eq:alpha_def}
    \alpha:N\times S\rightarrow UTN,\qquad \alpha(x,s)=\mathrm{grad}\Phi_s(x)
\end{equation}
is a diffeomorphism, where $UTN$ denotes the unit tangent bundle of $N$.
\end{definition}
Note that a special embedding $\Phi$ is a $1$-Lipschitz map into $\mathcal{L}$. 

We now fix a compact smooth domain $N\subseteq \mathrm{Int}(\mathbb{D}^n)$ and construct a special embedding of $N$ into $\mathcal{L}$. The embedding is defined in terms of the Riemannian distance function in $(\mathbb{D}^n,g)$. 

\begin{definition}\label{def:constructing_special_embedding}
    For every $s\in S$, define $\Phi_s:N\rightarrow \mathbb{R}$ by 
    \[
    \Phi_s(x)=d_g(x,s).
    \]
    Let $\Phi:N\rightarrow \mathcal{L}$ be the map with coordinate functions $\left\{ \Phi_s\right\}_{s\in S}$. 
\end{definition}

\begin{proposition}
The map $\Phi:N\rightarrow \mathcal{L}$ defined above is a special embedding. 
\end{proposition}

\begin{proof}
We begin with smoothness. Since $(\mathbb{D}^n,g)$ is simple, every pair of points $(x,s)\in N\times S$ is joined by a unique minimizing geodesic with no conjugate points. This implies smoothness of the distance function $d_g(\cdot, \cdot)$ around $(x,s)$. Therefore $\Phi$ is smooth.

Before showing that $\Phi$ is an embedding, we verify the two conditions in Definition \ref{def:special_embedding}. First, the equality $\|\mathrm{grad}\Phi_s(x)\|=1$ follows from the definition of the coordinate functions $\Phi_s$ as distance functions. Second, the fact that $\alpha$ is a diffeomorphism follows from simplicity of $(\mathbb{D}^n,g)$ (see \cite[Proposition 3.8.5]{PaternainSaloUhlmann2023}). 

Next, we prove that $\Phi$ is an immersion. That is, we show that the differential $D_x \Phi: T_x N\rightarrow \mathcal{L}$ is injective for every $x\in N$. Indeed, let $v,v'\in T_ x N$ such that $D_x \Phi [v] = D_x \Phi [v']$. Then for every $s\in S$,
$$g(v, \mathrm{grad}\Phi_s(x))=g(v', \mathrm{grad}\Phi_s(x)).$$
Since $\alpha$ is a diffeomorphism, we deduce $g(v,u)=g(v',u)$ for every $u\in UT_xN$. This proves $v=v'$.

Finally, we prove that $\Phi$ is an embedding.  Since $\Phi$ is an immersion, it is a local embedding, so it suffices to prove that $\Phi$ is injective. To this end, assume $x,x'\in N$ are distinct. Let $\gamma$ be the unique geodesic ray in $(\mathbb{D}^n,g)$ starting from $x$ and passing through $x'$, and continue $\gamma$ until it hits $S= \partial \mathbb{D}^n$ at some point $s$ (such a point must exist since $(\mathbb{D}^n,g)$ is simple). Then $d_g(x,s)>d_g(x',s)$, and so $\Phi(x')\neq \Phi(x)$. This completes the proof. 
\end{proof}

From now on, the notation $\Phi$ always refers to the map from Definition \ref{def:constructing_special_embedding}. 

\subsection{A special Riemannian metric}

Recall that a \emph{smooth Riemannian metric} on an open set $\mathcal{U}\subseteq \mathcal{L}$ is defined as follows. Let $\mathrm{Sym}^2(\mathcal{L})$ denote the Banach space of bounded symmetric bilinear forms on $\mathcal{L}$ (with the operator norm). Then a smooth Riemannian metric on $\mathcal{U}$ is a smooth map $G:\mathcal{U}\rightarrow \mathrm{Sym}^2(\mathcal{L})$ such that $G_\varphi=G(\varphi)$ is positive definite for every $\varphi\in \mathcal{U}$. In this case, the pair $(\mathcal{U},G)$ is called a \emph{Riemannian Hilbert domain} (see Section \ref{subsec:Riemannian_Hilbert_domains}).

In \cite{Burago-Ivanov-2013}, Burago and Ivanov introduce the notion of a special Riemannian metric associated with a special embedding and show that, with respect to such a metric, the embedding is isometric and minimal. Before stating their definition, we need a few additional preliminaries.

\begin{definition}
    Let $\alpha : N\times S\rightarrow UTN$ be the diffeomorphism defined in (\ref{eq:alpha_def}). Note that for every $x\in N$, the map
    \[
    \alpha_x=\alpha(x,\cdot):S\rightarrow UT_xN
    \]
    is also a diffeomorphism. Let 
    \[
    \omega :UTN\rightarrow N\times S, \quad \omega_{x} :UT_{x}N\rightarrow S
    \]
    denote the inverses of $\alpha$ and $\alpha_x$, respectively.
\end{definition}

\begin{figure}[htbp]
  \centering
\tikzset{every picture/.style={line width=0.75pt}} 

\begin{tikzpicture}[x=0.75pt,y=0.75pt,yscale=-1,xscale=1,scale=0.7]

\draw
    (218,142.5)
    .. controls (218,90.86) and (259.86,49) .. (311.5,49)
    .. controls (363.14,49) and (405,90.86) .. (405,142.5)
    .. controls (405,194.14) and (363.14,236) .. (311.5,236)
    .. controls (259.86,236) and (218,194.14) .. (218,142.5)
    -- cycle;

\draw[color={rgb,255:red,208;green,2;blue,27}]
    (273.5,181.5) circle (33);

\draw[fill={rgb,255:red,208;green,2;blue,27}]
    (272.25,182.75)
    .. controls (272.25,182.06) and (272.81,181.5) .. (273.5,181.5)
    .. controls (274.19,181.5) and (274.75,182.06) .. (274.75,182.75)
    .. controls (274.75,183.44) and (274.19,184) .. (273.5,184)
    .. controls (272.81,184) and (272.25,183.44) .. (272.25,182.75)
    -- cycle;

\draw[blue]
    (273.5,181.5)
    .. controls (287,142) and (339,101) .. (378,78);

\draw[fill=blue]
    (378,78)
    .. controls (378,77.31) and (378.56,76.75) .. (379.25,76.75)
    .. controls (379.94,76.75) and (380.5,77.31) .. (380.5,78)
    .. controls (380.5,78.69) and (379.94,79.25) .. (379.25,79.25)
    .. controls (378.56,79.25) and (378,78.69) .. (378,78)
    -- cycle;

\draw[->] (273.5,181.5) -- ++(-67.83:33);

\node[font=\small,color={rgb,255:red,208;green,2;blue,27},
      inner sep=0.75pt]
    at (273.5,194.5) {$x$};

\node[font=\small,inner sep=0.75pt]
    at (264,165) {$-v$};

\node[anchor=north west,inner sep=0.75pt,blue]
    at (299,104.4) {$\gamma$};

\node[anchor=north west,inner sep=0.75pt,blue]
    at (384,60.4) {$\omega_x(v)$};

\end{tikzpicture}
  \caption{Illustration of the map $\omega_x: UT_xN\rightarrow S$.}
  \label{fig:omega_x}
\end{figure}
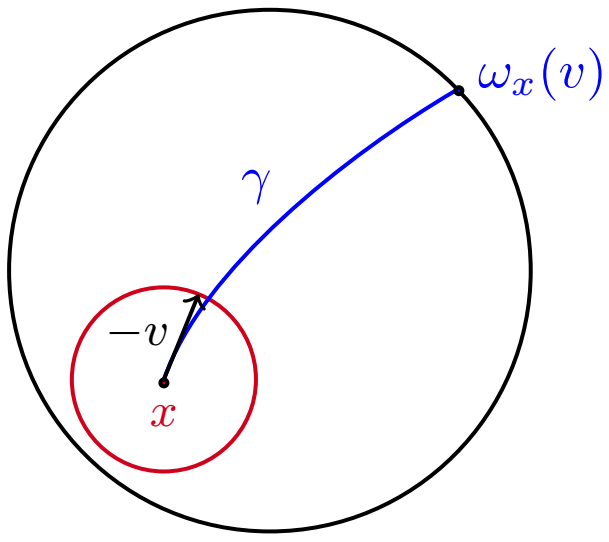

The diffeomorphism $\omega$ has a simple geometric meaning, illustrated in Figure \ref{fig:omega_x}. For every $x\in N$ and tangent unit vector $v\in T_x N$, $\omega_x(v)$ is the point where the geodesic $\gamma$, starting from $x$ with velocity $-v$, hits the boundary $S=\partial \mathbb{D}^n$. 

\begin{definition}
    For every $x\in N$, let $\mu_x$ be the pushforward of the standard probability measure on $UT_xN$ under the diffeomorphism $\omega_x :UT_xN\rightarrow S$.
\end{definition}

By definition, $\mu_x$ is a probability measure on $S$. Moreover, it is absolutely continuous with respect to the standard probability measure $\mathrm{vol}_S$, with its density function (the Radon–Nikodym derivative) given by
\[
\frac{d\mu_x}{d\mathrm{vol}_S}(s) = \det (D_s \omega_x^{-1}) =  \det (D_s \alpha_x).
\]
Since $\alpha, \omega$ are diffeomorphisms, it follows that the density function $\frac{d\mu_x}{d\mathrm{vol}_S}(s)$ is positive and depends smoothly on $s$ and $x$. In particular, since $N$ and $S$ are both compact, there exists a positive constant $\lambda$ such that for every $x\in N$ and $s\in S$,
\begin{equation}\label{eq:mu_x density}
    \mathrm{e}^{-\lambda}\leq \frac{d\mu_x}{d\mathrm{vol}_S} (s)\leq \mathrm{e}^{\lambda}.
\end{equation}
We also note that for every integrable function $f:S\rightarrow \mathbb{R}$,
\begin{equation}\label{eq:mu_x to UT_xN}
    \int_S f(s) d\mu_x(s) = \int _{UT_xN}f(\omega_x(v))d\mathrm{vol}(v).
\end{equation} 

\begin{definition}[{\cite[Definition 3.4]{Burago-Ivanov-2013}}]\label{def:special_metric}
Let $\mathcal{U}\subseteq\mathcal{L}$ be an open set containing $\Phi(N)$, and let $G:\mathcal{U}\rightarrow \mathrm{Sym}^2(\mathcal{L})$ be a smooth Riemannian metric. We say that $G$ is \emph{special} (with respect to $\Phi$) if it satisfies the following properties:
\begin{enumerate}
    \item For every $\varphi\in \mathcal{U}$, the scalar product $G_\varphi$ has the form
    \[
    G_{\varphi}(f_1,f_2)=n\int_S f_1(s)f_2(s)d\nu_{\varphi}(s)
    \]
    where $\nu_\varphi$ is a probability measure on $S$.
    \item Every probability measure $\nu_\varphi$ has positive density, separated away from zero and depending smoothly on $\varphi$. 
    \item If $\varphi = \Phi(x)$ for $x\in N$, then $\nu_\varphi=\mu_x$.
\end{enumerate}
\end{definition}

\begin{remark}
    The factor $n$ in the first condition is a normalization constant. It is chosen so that $\Phi$ is an isometric embedding (see \cite[Lemma 3.5]{Burago-Ivanov-2013}).
\end{remark}

To construct a special Riemannian metric, we begin by constructing an open set $\mathcal{U}$ containing $\Phi(N)$. A natural choice for $\mathcal{U}$ would be a tubular neighborhood of $\Phi(N)$. However, since $N$ has a boundary, this is not an open set. To fix this, let $X\subseteq \mathbb{D}^n$ be an open set containing $N$, such that $\overline{X}$ is also a compact smooth domain contained in $\mathrm{Int}(\mathbb{D}^n)$. The definition of $\Phi$ naturally extends to $X$, as do all subsequent definitions from this section. From the Tubular Neighborhood Theorem (Theorem \ref{thm:tubular_neighborhood}), $\Phi(X)$ admits a tubular neighborhood $\mathcal{U}$ in $\mathcal{L}$. Note that $\mathcal{U}$ is indeed an open set in $\mathcal{L}$ containing $\Phi(N)$. Also recall that $\mathcal{U}$ is naturally equipped with a smooth canonical projection $P:\mathcal{U}\rightarrow \Phi(X)$.

\begin{definition}\label{def:constructing_special_metric}
    We construct a smooth Riemannian metric $G:\mathcal{U}\rightarrow \mathrm{Sym}^2(\mathcal{L})$ in two steps. First, define $G$ on $\Phi(X)$ as follows:
        \[
        G_{\Phi(x)}(f_1,f_2)=n\int_S f_1(s)f_2(s) d\mu_x(s) \qquad \forall x \in X.
        \]
        Second, extend $G$ to $\mathcal{U}$ by setting $G(\varphi)=G(P(\varphi))$ for every $\varphi \in \mathcal{U}$.
\end{definition}

\begin{proposition}
    The Riemannian metric $G$ defined above is special (with respect to $\Phi$).
\end{proposition}

\begin{proof}
Smoothness of $G$ on $\Phi(X)$ follows from smoothness of the density function
\[
\frac{d\mu_x}{d\mathrm{vol}_S}(s) =   \det (D_s \alpha_x).
\]
Smoothness of $G$ on $\mathcal{U}$ follows from smoothness of the canonical projection $P$. 

It remains to verify the three properties from Definition \ref{def:special_metric}. The first and third properties follow immediately from the construction of $G$. The second property follows from Equation (\ref{eq:mu_x density}), which remains valid with $N$ replaced by $X$ (albeit possibly with a different constant $\lambda$).
\end{proof}

Let $h=g|_N$ denote the induced metric on $N$. Since we endow $\mathcal{L}$ with a special metric, Lemma $3.5$ and Proposition $3.7$ in \cite{Burago-Ivanov-2013} apply to our case and we get:

\begin{corollary}\label{cor:minimal_embedding}
    $\Phi:(N,h)\rightarrow (\mathcal{U},G)$ is an isometric embedding, and $\Phi(N)$ is a minimal submanifold in $(\mathcal{U},G)$.
\end{corollary}
We refer the reader to Section \ref{subsec:minimal_embedding_into_Hilbert} for a review of minimal embeddings into Riemannian Hilbert domains. From now on, the notation $G$ will always refer to the Riemannian metric from Definition \ref{def:constructing_special_metric}.

\section{Volume-minimality among nearby competitors}\label{sec:slicing_method}

Let $(\mathbb{D}^n,g)$ and $\Sigma$ be as in Theorem \ref{thm:main_theorem}. 
 The goal of this section is to prove that, for $\varepsilon>0$ sufficiently small, the image of the special embedding $\Phi:N_{\varepsilon}(\Sigma)\rightarrow \mathcal{L}$ is not only a minimal submanifold, but is in fact \emph{strictly volume-minimizing} in a sufficiently small neighborhood. The precise statement is given below in Theorem \ref{thm:locally_volume_minimizing}. 

\subsection{Integral-current formulation of volume-minimization}

In the formulation of Theorem \ref{thm:locally_volume_minimizing} below, volume-minimization is stated with \emph{integral currents} as competitors. This somewhat stronger formulation will be useful in Section \ref{sec:global_minimality}, where completeness properties of integral currents will play an important role. The theory of integral currents in complete metric spaces, which we apply here in the special setting of Riemannian Hilbert domains, was originally developed by Ambrosio and Kirchheim \cite{ambrosio2000currents, Ambrosio-Kirchheim2000}. For the reader's convenience, we review the relevant background in Appendix \ref{sec:GMT}, with the special case of Riemannian Hilbert domains discussed in Section \ref{subsec:currents_in_Hilbert_manifolds}. We also provide an intuitive geometric description below.  

Currents can be thought of as generalizations of oriented submanifolds, over which one can integrate differential forms. More precisely, an $n$-dimensional \emph{integer-rectifiable current} $T$ in a Riemannian Hilbert domain $(\mathcal{U},G)$ is described by a countably $\mathcal{H}^n$-rectifiable set $X\subseteq \mathcal{U}$, together with an integer-valued multiplicity function $\theta$ and an orientation $\tau$ (see Definition \ref{def:associated_integer_rectifiable_current} and Theorem \ref{thm:integer-rectifiable_currents_in_Hilbert_manifolds}). Here $\mathcal{H}^n$ denotes the $n$-dimensional Hausdorff measure, and a \emph{countably $\mathcal{H}^n$-rectifiable set} is a set that, except for an $\mathcal{H}^n$-null set, is covered by countably many Lipschitz images of subsets of $\mathbb{R}^n$ (Definition \ref{def:countably_rectifiable_set}). 
We write $T=\llbracket X,\theta,\tau\rrbracket.$

Just as one can integrate an $n$-form over an oriented smooth manifold, one can integrate expressions of the form $fd\pi_1 \wedge \dots \wedge d\pi_n$ over $T$, where $f,\pi_1,\dots,\pi_n$ are Lipschitz functions (Definition \ref{def:associated_integer_rectifiable_current}). The \emph{mass} of $T$, which plays the role of $n$-dimensional volume, is given by
\[
\mathbf{M}(T)=\int _X |\theta(x)|d\mathcal{H}^n(x).
\]

A smooth embedding $\Phi:N\rightarrow \mathcal{U}$ of an oriented $n$-dimensional manifold $N$ induces an integer-rectifiable current in $(\mathcal{U},G)$, given by $\llbracket \Phi(N), 1, \tau \rrbracket$ where $\tau$ is the induced orientation on $\Phi(N)$.

Finally, the boundary $\partial T$ of a current $T$ is defined through a generalization of Stokes' Theorem (see Definition \ref{def:current_boundary}). An \emph{integral current} is an integer-rectifiable current whose boundary has finite mass. It can be shown that the boundary of an integral current is itself an integer-rectifiable current \cite[Theorem 8.6]{ambrosio2000currents}.

The following theorem is the main result of this section. Recall that a subset $\mathcal{V}\subseteq \mathcal{U}$ is a \emph{closed piecewise-smooth domain} if $\mathcal{V}=\overline{\mathrm{Int}(\mathcal{V})}$ and $\partial \mathcal{V}$ is a piecewise-smooth hypersurface.

\begin{theorem}\label{thm:locally_volume_minimizing}
  There exists $\varepsilon_1>0$ such that the following holds. Let $N_1=N_{\varepsilon_1}(\Sigma)$, let $\Phi:N_1\rightarrow\mathcal{L}$ be the special embedding from Definition \ref{def:constructing_special_embedding}, and let $G$ be the special Riemannian metric from Definition \ref{def:constructing_special_metric}, defined on an open neighborhood $\mathcal{U}$ of $\Phi(N_1)$.
  
    Let $S$ denote the integral $n$-current in $(\mathcal{U},G)$ induced by $\Phi$. Then there exists a closed piecewise-smooth domain $\mathcal{V}_1\subseteq \mathcal{U}$ containing $\Phi(N_1)$ such that $S$
    is strictly mass-minimizing in $\mathcal{V}_1$. 
\end{theorem}

Recall that strict mass-minimality of $S$ in $\mathcal{V}_1$ means that for every integral $n$-current $T$ in $(\mathcal{V}_1,G)$ satisfying $\partial T=\partial S$, we have
\[
    \mathbf{M}_G(T)\geq \mathbf{M}_G(S)=\mathrm{vol}_G(\Phi(N_1)),
\]
with equality if and only if $T=S$ (see Definition \ref{def:mass_minimizing_current}).

To prove Theorem \ref{thm:locally_volume_minimizing}, we first give a self-contained presentation of the Lawlor--Morgan slicing method in a general geometric setting in Section \ref{subsec:general_slicing}. We then apply this method to our setting in Section \ref{subsec:slicing_the_special_embedding}.

\subsection{The Lawlor-Morgan slicing method}\label{subsec:general_slicing}

The Lawlor-Morgan slicing method \cite{Lawlor-1998, Lawlor-Morgan-1996} is one of a handful of known methods for proving that a given submanifold is volume-minimizing in an ambient manifold. The idea is to construct a smooth map on the ambient manifold, whose level sets slice the submanifold into lower-dimensional slices. The problem is then reduced to proving that each slice is volume-minimizing within its corresponding level set (equipped with a new, suitably rescaled metric). The coarea formula then allows us to integrate the resulting slicewise inequalities and deduce the volume-minimality of the original submanifold.

Our application of the slicing method is inspired by the argument given in \cite[Theorem 2.1]{Lawlor-Morgan-1996}, proving that a minimal submanifold is locally volume-minimizing. Although originally formulated in the finite-dimensional setting, we shall see that the method extends directly to Riemannian Hilbert manifolds.

We work in the following general setting. Let $(\mathcal{U},G)$ be a Riemannian Hilbert domain, where $\mathcal{U}$ is an open set in a Hilbert space $\mathcal{L}$. Let $N\subseteq \mathcal{U}$ be a smoothly embedded, oriented, $n$-dimensional compact submanifold with boundary $\partial N$, and let $h=G|_N$ denote the induced Riemannian metric on $N$. We allow $N$ to have corners (note that this is the case for the tubular neighborhood $N_{\varepsilon}(\Sigma)$ when $\Sigma$ has boundary).

Furthermore, let $\Sigma\subseteq N$ be a smoothly embedded, oriented, compact submanifold of dimension $0\leq k<n$, possibly with boundary.

\subsubsection*{Defining the slicing function}

We define the slicing function $f$ as the composition of the nearest-point projection onto $N$ with respect to $G$ and the nearest-point projection onto $\Sigma$ with respect to $h$. We begin by restricting to suitable domains on which both projections are well-defined and smooth.

For sufficiently small $\varepsilon>0$, let $N_\varepsilon(\Sigma)$ denote the closed tubular neighborhood of $\Sigma$ of radius $\varepsilon$ in $(N,h)$, given by
\[
    N_\varepsilon(\Sigma)=\exp^h(\nu_{\leq\varepsilon}\Sigma)\subseteq N.
\]
Recall that for a smooth map $F:\mathcal{X}\rightarrow \mathcal{Y}$ between Riemannian Hilbert domains and a positive integer $k$, the \emph{$k$-dimensional Jacobian} of $F$ at $x\in \mathcal{X}$ is given by 
\[
J_x^kF:=\sup\left\{ \|D_xF(e_1)\wedge \dots \wedge D_xF(e_k)\|: e_1\dots,e_k\in T_x\mathcal{X}\;\mathrm{orthonormal}\right\}.
\]
In words, this is the supremal factor by which $D_xF$ scales $k$-dimensional volume. By convention, the $0$-dimensional Jacobian is $J^0_xF=1$. If $\mathcal{Y}$ is $k$-dimensional, we can also write
\[
J_x^kF=\sqrt{\det((D_xF)(D_xF)^*)}.
\]
This quantity plays an important role in the coarea formula, which will be used extensively in this section. 

\begin{lemma}\label{lem:N_epsilon(Sigma)}
    There exists $\varepsilon_0>0$ such that the nearest-point projection $P_{\Sigma}:N_{\varepsilon_0}(\Sigma)\rightarrow \Sigma$
    is well-defined and is a smooth Lipschitz submersion. Moreover, the normal exponential map
$E_\Sigma:\nu_{\leq\varepsilon_0}\Sigma\rightarrow N_{\varepsilon_0}(\Sigma)$
and its inverse have uniformly bounded differentials, and for every $x\in N_{\varepsilon_0}(\Sigma)$, 
    $$\frac{1}{2}\leq J_x^kP_{\Sigma}\leq 2.$$
\end{lemma}
\begin{proof}
    From the Tubular Neighborhood Theorem (Theorem \ref{thm:tubular_neighborhood}) and compactness of $\Sigma$, there exists $\varepsilon_0>0$ such that
    the normal exponential map defines a diffeomorphism
\[
    E_\Sigma:\nu_{\leq\varepsilon_0}\Sigma\rightarrow N_{\varepsilon_0}(\Sigma),\qquad
    E_\Sigma(c,v)=\exp_c^h(v).
\]
Since both $\nu_{\leq\varepsilon_0}\Sigma$ and
$N_{\varepsilon_0}(\Sigma)$ are compact, the differentials
of $E_\Sigma$ and $E_\Sigma^{-1}$ are uniformly bounded.
Let $\pi:\nu_{\leq\varepsilon_0}\Sigma\rightarrow \Sigma$
    be the canonical bundle projection. Then the nearest-point projection is given by
    \[
    P_\Sigma = \pi \circ E_\Sigma^{-1}:N_{\varepsilon_0}(\Sigma)\rightarrow \Sigma.
    \]
    Since $\pi$ is a smooth submersion and $E_\Sigma$ is a diffeomorphism, we get that $P_\Sigma$ is a smooth submersion. Since $N_{\varepsilon_0}(\Sigma)$ is compact, we also get that $P_\Sigma$ is Lipschitz. 

    Finally, note that for every $c\in \Sigma$, the differential $D_{c}P_\Sigma:T_cN\rightarrow T_c\Sigma$ is the $h_c$-orthogonal projection onto $T_c\Sigma$. Therefore $J_c^kP_{\Sigma}=1$. From continuity of the Jacobian it follows, after decreasing $\varepsilon_0$ if necessary, that $J_x^kP_{\Sigma}\in [1/2,2]$ for every $x\in N_{\varepsilon_0}(\Sigma)$. 
\end{proof}

From now on, let $N_0:=N_{\varepsilon_0}(\Sigma)$. Next, we follow a similar process to extend $N_0$ into a tubular neighborhood $\mathcal{V}_0$ in $(\mathcal{U},G)$. 
For sufficiently small $\delta>0$, let $\mathcal{V}_\delta(N_0)$ denote the closed tubular neighborhood of $N_0$ of radius $\delta$ in $(\mathcal{U},G)$, given by
\[
\mathcal{V}_\delta(N_0)=\exp^G(\nu_{\leq\delta}N_0)\subseteq \mathcal{U}. 
\]

\begin{lemma}\label{lem:V_delta(N)}
    There exists $\delta_0>0$ such that the nearest-point projection
    $P_N:\mathcal{V}_{\delta_0}(N_0)\rightarrow N_0$
    is well-defined and is a smooth Lipschitz submersion. Moreover, $\|DP_N\|\leq 2$ on $\mathcal{V}_{\delta_0}(N_0)$, the normal exponential map
$E_N:\nu_{\leq\delta_0}N_0\rightarrow\mathcal{V}_{\delta_0}(N_0)$
    and its inverse have uniformly bounded differentials, and for every $\varphi \in \mathcal{V}_{\delta_0}(N_0)$,
    \[
    \frac{1}{4}\leq J_\varphi^k(P_\Sigma\circ P_N)\leq 4.
    \]
\end{lemma}

\begin{proof}
    As in the proof of Lemma \ref{lem:N_epsilon(Sigma)}, the Tubular Neighborhood Theorem and compactness of $N_0$ yield a constant $\delta_0>0$ such that the normal exponential map  defines a diffeomorphism
\[
    E_N:\nu_{\leq\delta_0}N_0\rightarrow
    \mathcal{V}_{\delta_0}(N_0),\qquad
    E_N(x,v)=\exp_x^G(v),
\]
and the nearest-point projection $P_N=\pi \circ E_N^{-1}$ is a smooth submersion. 

Observe that for every $x\in N_0$, the differential of $E_N$ at $(x,0)\in \nu N_0$ is a linear isometry. Hence, by continuity and compactness of $N_0$, after decreasing $\delta_0$ if necessary, both $E_N$ and $E_N^{-1}$ have uniformly bounded differentials. This also implies that $P_N$ is Lipschitz.

    Next, we prove that $J_\varphi^k(P_\Sigma\circ P_N)\in[1/4,4]$. For $\varphi\in\mathcal{V}_{\delta_0}(N_0)$, write
    \[
        x=P_N(\varphi),\qquad A=D_\varphi P_N,\qquad B=D_xP_\Sigma.
    \]
    At every $x\in N_0$, the differential $D_xP_N$ is the orthogonal projection onto $T_xN$, and hence $(D_xP_N)(D_xP_N)^*=\mathrm{Id}_{T_xN}$. By continuity and compactness of $N_0$, after decreasing $\delta_0$ again if necessary, we have
    \begin{equation}\label{eq:DP_N_bound}
        2^{-2/n}\mathrm{Id}_{T_xN}\leq AA^*\leq 2^{2/n}\mathrm{Id}_{T_xN} 
    \end{equation}
    for every $\varphi\in\mathcal{V}_{\delta_0}(N_0)$. In particular, $\|A\|\leq 2^{1/n}\leq 2$. 
    
    As a result,
    \[
        2^{-2/n}BB^*\leq BAA^*B^*\leq 2^{2/n}BB^*.
    \]
    Taking determinants and square roots, we obtain
    \[
        2^{-k/n}J_x^kP_\Sigma
        \leq J_\varphi^k(P_\Sigma\circ P_N)
        \leq 2^{k/n}J_x^kP_\Sigma.
    \]
    Since $k<n$ and $J_x^kP_\Sigma\in[1/2,2]$ by Lemma \ref{lem:N_epsilon(Sigma)}, the desired bounds follow.
    \end{proof}

From now on, let $\mathcal{V}_0:=\mathcal{V}_{\delta_0}(N_0)$ . Define the \emph{slicing function} $f:\mathcal{V}_0\rightarrow \Sigma$ as
\begin{equation}\label{eq:slicing_function}
    f=P_\Sigma\circ P_N. 
\end{equation}
Then $f$ is also a smooth Lipschitz submersion, and the last lemma shows that
\begin{equation}\label{eq:Jf_bounds}
    \frac{1}{4}\leq J_\varphi ^kf\leq 4.
\end{equation}

For every $c\in \Sigma$, denote
\[
\mathcal{V}_0[c]:=f^{-1}(c), \quad N_0[c]:=N_0\cap f^{-1}(c).
\]
Then each slice $N_0[c]$ is an $(n-k)$-dimensional submanifold of $N_0$, and each level set $\mathcal{V}_0[c]$ is a codimension-$k$ submanifold of $\mathcal{V}_0$ (possibly with corners). Also see illustration in Figure \ref{fig:slices}.

\usetikzlibrary{arrows.meta}
\begin{figure}[htbp]
  \centering
\tikzset{
pattern size/.store in=\mcSize, 
pattern size = 5pt,
pattern thickness/.store in=\mcThickness, 
pattern thickness = 0.3pt,
pattern radius/.store in=\mcRadius, 
pattern radius = 1pt}
\makeatletter
\pgfutil@ifundefined{pgf@pattern@name@_lpw5xak08}{
\pgfdeclarepatternformonly[\mcThickness,\mcSize]{_lpw5xak08}
{\pgfqpoint{0pt}{-\mcThickness}}
{\pgfpoint{\mcSize}{\mcSize}}
{\pgfpoint{\mcSize}{\mcSize}}
{
\pgfsetlinewidth{\mcThickness}
\pgfpathmoveto{\pgfqpoint{0pt}{\mcSize}}
\pgfpathlineto{\pgfpoint{\mcSize+\mcThickness}{-\mcThickness}}
\pgfusepath{stroke}
}}
\makeatother
\tikzset{every picture/.style={line width=0.75pt}} 

\begin{tikzpicture}[x=0.75pt,y=0.75pt,yscale=-1,xscale=1,scale=0.7]

\draw[color={rgb,255:red,208;green,2;blue,27},draw opacity=1]
    (88,197) -- (232,197) -- (232,229) -- (88,229) -- cycle;

\draw[color={rgb,255:red,208;green,2;blue,27},draw opacity=1]
    (284,65) -- (428,65) -- (428,97) -- (284,97) -- cycle;

\draw[color={rgb,255:red,208;green,2;blue,27},draw opacity=1]
    (88,197) .. controls (104,139) and (256,109) .. (284,65);

\draw[color={rgb,255:red,208;green,2;blue,27},draw opacity=1]
    (88,229) .. controls (104,171) and (256,141) .. (284,97);

\draw[color={rgb,255:red,208;green,2;blue,27},draw opacity=1]
    (232,197) .. controls (248,139) and (400,109) .. (428,65);

\draw[color={rgb,255:red,208;green,2;blue,27},draw opacity=1]
    (232,229) .. controls (248,171) and (400,141) .. (428,97);

\draw[blue]
    (88,213) .. controls (104,155) and (256,125) .. (284,81);

\draw[blue]
    (232,213) .. controls (248,155) and (400,125) .. (428,81);

\draw[blue] (88,213) -- (232,213);
\draw[blue] (284,81) -- (428,81);

\draw[black]
    (160,213) .. controls (176,155) and (328,125) .. (356,81);

\draw[color={rgb,255:red,208;green,2;blue,27},draw opacity=1]
    [pattern=_lpw5xak08,
     pattern size=6pt,
     pattern thickness=0.75pt,
     pattern radius=0pt,
     pattern color={rgb,255:red,208;green,2;blue,27}]
    (173,130) -- (317,130) -- (317,162) -- (173,162) -- cycle;

\draw[blue, very thick] (173,146) -- (317,146);

\draw[fill=black,fill opacity=1]
    (239,146)
    .. controls (239,144.34) and (240.34,143) .. (242,143)
    .. controls (243.66,143) and (245,144.34) .. (245,146)
    .. controls (245,147.66) and (243.66,149) .. (242,149)
    .. controls (240.34,149) and (239,147.66) .. (239,146)
    -- cycle;


\tikzset{
    lbl/.style={inner sep=1pt},
    lblarrow/.style={
        -{Stealth[length=4pt,width=3pt]},
        line width=0.5pt,
        shorten >=1pt
    }
}

\node[lbl,font=\small] (S) at (150,262) {$\Sigma$};
\draw[lblarrow] (S) -- (160,215);

\node[lbl,color={rgb,255:red,208;green,2;blue,27}]
    (V0) at (475,74) {$\mathcal{V}_{0}$};

\draw[lblarrow,color={rgb,255:red,208;green,2;blue,27}]
    (V0) -- (429,74);

\node[lbl,blue] (N0) at (430,130) {$N_{0}$};
\draw[lblarrow,blue] (N0) -- (351,130);

\node[lbl] (cl) at (300,212) {$c$};
\draw[lblarrow] (cl) -- (244,148);

\node[lbl,color={rgb,255:red,208;green,2;blue,27}]
    (Vc) at (110,100) {$\mathcal{V}_{0}[c]$};

\draw[lblarrow,color={rgb,255:red,208;green,2;blue,27}]
    (Vc) -- (175,131);

\node[lbl,blue] (Nc) at (60,146) {$N_{0}[c]$};
\draw[lblarrow,blue] (Nc) -- (178,146);

\end{tikzpicture}

  \caption{An illustration of the manifolds $\Sigma$, $N_0$, $\mathcal{V}_0$ and the slices $N_0[c]$ and $\mathcal{V}_0[c]$ for $c\in \Sigma$.}\label{fig:slices}
\end{figure}
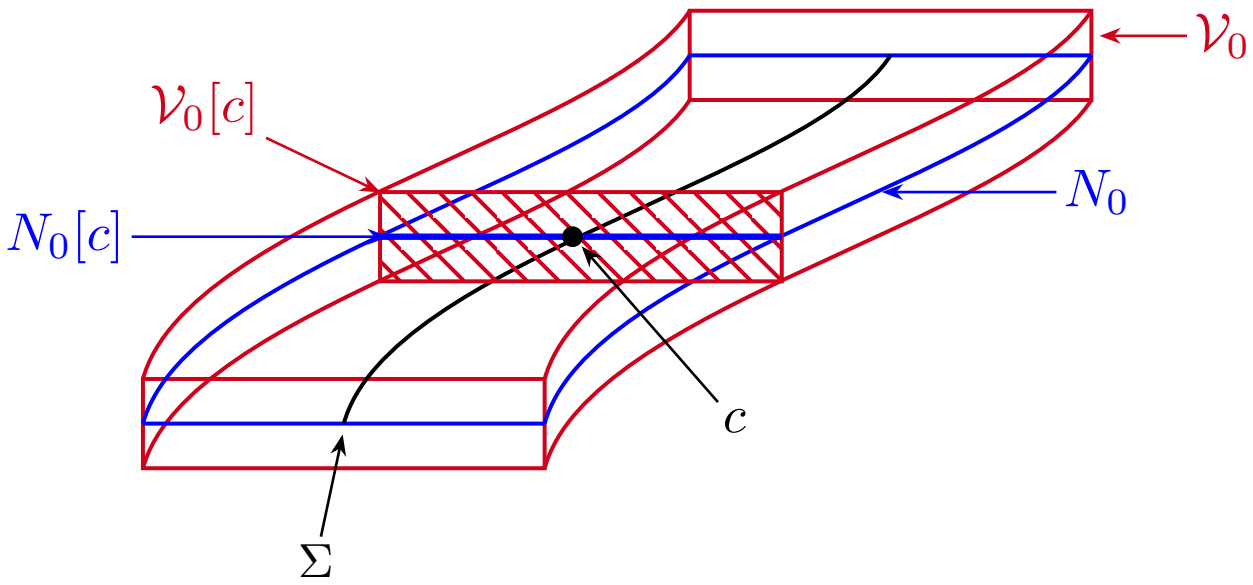

\begin{remark}\label{rem:slices_orientation}
Let $\tau_{N},\tau_\Sigma$ be orientations on $N,\Sigma$, respectively. Then these orientations induce an orientation on each slice $N_0[c]$ as follows. Fix $c\in \Sigma$ and $x\in N_0[c]$, and choose a positively oriented basis $u_1,\dots ,u_k$ of $T_c\Sigma$. Since $P_{\Sigma}$ is a submersion, there exist vectors $v_1,\dots, v_k\in T_x N_0$ such that
\[
D_xP_{\Sigma}[v_i]=u_i, \quad i=1,\dots,k. 
\]
A basis $e_1,\dots,e_{n-k}$ of $T_x(N_0[c])$ is declared positively oriented if 
\[
v_1,\dots,v_k,e_1,\dots,e_{n-k}
\]
is a positively oriented basis of $T_xN_0$. This definition is independent of the choices of $u_i$ and $v_i$. We denote the resulting orientation on $N_0[c]$ by $\tau_c$.
\end{remark}

\subsubsection*{The coarea formula and minimality of slices}

Our first general result shows that if $N_0$ is a minimal submanifold of $(\mathcal{V}_0,G)$, then for every $c\in \Sigma$, the slice $N_0[c]$ is a minimal submanifold of $(\mathcal{V}_0[c],\tilde{G}_c)$, where $\tilde{G}_c$ is a suitable rescaling of $G|_{\mathcal{V}_0[c]}$.
The key to the proof is an application of the \emph{coarea formula}.

Let $f:\mathcal{V}_0\rightarrow \Sigma$ be the slicing function defined in (\ref{eq:slicing_function}), and consider its restriction
\[
f|_{N_0}=P_{\Sigma}:N_0\rightarrow \Sigma.
\]
As explained above, the $k$-dimensional Jacobian of $f|_{N_0}$ is positive. The coarea formula (Theorem \ref{thm:rectifiable_coarea_formula}) gives
\begin{equation}\label{eq:coarea_f1}
    \mathrm{vol}^n_G (N_0)=\int_{\Sigma}\left(\int_{N_0[c]}
    \frac{1}{J^k_x\left(f|_{N_0}\right)}
    d\mathcal{H}^{n-k}_G(x)\right) d\mathrm{vol}_{\Sigma}^k(c).
\end{equation}
Here $\mathcal{H}^{n-k}_G$ denotes the $(n-k)$-dimensional Hausdorff measure in $(\mathcal{U},G)$.

\begin{lemma}\label{lem:restircted_Jacobian}
    For every $x\in N_0$, we have $J_x^k(f|_{N_0})=J_x^kf$.
\end{lemma}
\begin{proof}
    Fix $x\in N_0$ and write $A=D_x(f|_{N_0})$ and $\Pi_x=D_xP_N$. Since $\Pi_x$ is the orthogonal projection onto $T_xN_0$, we have $\Pi_x\Pi_x^*=\mathrm{Id}_{T_xN_0}$. Moreover, by the chain rule, $D_xf=A\Pi_x$. Hence
    \[
        J_x^kf=\sqrt{\det(A\Pi_x\Pi_x^*A^*)}
        =\sqrt{\det(AA^*)}
        =J_x^k(f|_{N_0}).
    \]
    This completes the proof. 
\end{proof}

Following the lemma, we can rewrite Equation (\ref{eq:coarea_f1}) as
\begin{equation}\label{eq:coarea_f2}
    \mathrm{vol}^n_G (N_0)=\int_{\Sigma}\left(\int_{N_0[c]}
    \frac{1}{J^k_x(f)}
    d\mathcal{H}^{n-k}_G(x)\right) d\mathrm{vol}_{\Sigma}^k(c).
\end{equation}

We now observe that the inner integrals in (\ref{eq:coarea_f2}) can be interpreted as the \emph{volumes} of the slices $N_0[c]$ with respect to a new, suitably rescaled metric $\tilde{G}$. Indeed, define the following metric on $\mathcal{V}_0$:
\begin{equation}\label{eq:tilde_G}
    \tilde{G} =\left( \frac{1}{J^kf} \right)^{2/(n-k)} G.
\end{equation}
With this choice of conformal factor, the $(n-k)$-dimensional volume element at $\varphi$ is scaled by $1/J_\varphi^k(f)$. We can therefore rewrite (\ref{eq:coarea_f2}) as
\begin{equation}\label{eq:coarea_f3}
    \mathrm{vol}^n_G (N_0)=\int_{\Sigma} \mathrm{vol}_{\tilde{G}}^{n-k}(N_0[c]) d\mathrm{vol}_{\Sigma}^k(c).
\end{equation}
For every $c\in \Sigma$, denote $\tilde{G}_c=\tilde{G}|_{\mathcal{V}_0[c]}$.
\begin{remark}
    Recall that $k\leq n-1$, so $\frac{2}{n-k}\leq 2$. 
    From (\ref{eq:Jf_bounds}), we get that for every $c\in\Sigma$, \begin{equation}\label{eq:G_tilde_bounds}
      \frac{1}{16}G|_{V_0[c]}\leq \tilde{G}_c \leq 16 G|_{V_0[c]}.  
    \end{equation}
    Consequently, for every $\varphi\in \mathcal{V}_0$, letting $x=P_N(\varphi)$, we have
    \begin{equation}\label{eq:distance_G_tilde_comatibility}
        d_{\tilde{G}_c}(\varphi, x)\leq 4 d_G(\varphi, x).
    \end{equation}
    This follows from (\ref{eq:G_tilde_bounds}) combined with the fact that the $G$-shortest path between $\varphi$ and $x$ is contained in $\mathcal{V}_0[c]$. We will use this fact in the proof of Theorem \ref{thm:locally_volume_minimizing}. 
\end{remark}

We now prove the following theorem.

\begin{theorem}\label{thm:general_minimal_submanifold_slicing}
    Assume that $N_0$ is a minimal submanifold of $(\mathcal{V}_0,G)$. Then, for every $c\in \Sigma$, the slice $N_0[c]$ is a minimal submanifold of $(\mathcal{V}_0[c],\tilde{G}_c)$. 
\end{theorem}
\begin{proof}
Recall that a submanifold is minimal if and only if it is a critical point of the volume functional under normal variations fixing its boundary (see Remark \ref{rem:equivalent_def_minimal_embedding}). The idea is to relate the variation of the $G$-volume of $N_0$ to the variations of the $\tilde{G}$-volumes of the slices $N_0[c]$ by differentiating Equation (\ref{eq:coarea_f3}).

More formally, let $X$ be a smooth normal vector field on $N_0$ vanishing on $\partial N_0$, and consider the variation
\[
    \Phi_t^X:N_0\rightarrow \mathcal{V}_0, \qquad \Phi_t^X(x)=\exp_x^G(tX(x)),\qquad t\in(-\varepsilon,\varepsilon).
\]
By construction of the slicing function $f$, this variation preserves the slices. Thus, writing $N_t=\Phi_t^X(N_0)$, we have
\[
    N_t[c]=\Phi_t^X(N_0[c])\qquad\forall c\in\Sigma.
\]
Applying the coarea formula to $f|_{N_t}$ and using the inequality $J_x^k(f|_{N_t})\leq J_x^kf$, we obtain
\begin{align*}
    \mathrm{vol}_G(N_t)
    &\geq \int_\Sigma\left(\int_{N_t[c]}\frac{1}{J_x^kf}\,d\mathcal{H}_G^{n-k}(x)\right)d\mathrm{vol}_\Sigma(c)\\
    &=\int_\Sigma\mathrm{vol}_{\tilde{G}}(N_t[c])\,d\mathrm{vol}_\Sigma(c).
\end{align*}
By the coarea identity \eqref{eq:coarea_f3}, equality holds at $t=0$. Hence the derivatives of both sides at $t=0$ coincide, yielding
\begin{equation}\label{coarea_variation}
    \delta_X\mathrm{vol}_G(N_0)=\int_\Sigma\delta_X\mathrm{vol}_{\tilde{G}}(N_0[c])\,d\mathrm{vol}_\Sigma(c).
\end{equation}

Now fix $c_0\in\mathrm{Int}(\Sigma)$ and a smooth normal vector field $X$ on $N_0[c_0]$, supported in the interior of $N_0[c_0]$. Extend $X$ to a smooth normal vector field on $N_0$ vanishing on $\partial N_0$. For any smooth function $\psi:\Sigma\rightarrow\mathbb{R}$, applying \eqref{coarea_variation} to the vector field $Y=(\psi\circ f)X$ and using the minimality of $N_0$, we obtain
\begin{align*}
    0=\delta_Y\mathrm{vol}_G(N_0)
=\int_\Sigma\psi(c)\,\delta_X\mathrm{vol}_{\tilde{G}}(N_0[c])\,d\mathrm{vol}_\Sigma(c).
\end{align*}
Since $\psi$ is arbitrary and the first variation of the slices depends continuously on $c$, it follows that
\[
    \delta_X\mathrm{vol}_{\tilde{G}}(N_0[c_0])=0.
\]
This proves minimality of $N_0[c_0]$ for every $c_0\in\mathrm{Int}(\Sigma)$. By smooth dependence of the slices and their ambient metrics on $c$, minimality extends to the slices over $\partial\Sigma$ as well.
\end{proof}

\subsubsection*{Strict mass-minimality by slicing}

Our second general result shows that if each slice $N_0[c]$ is strictly volume-minimizing in $(\mathcal{V}_0[c],\tilde{G}_c)$, then $N_0$ is strictly volume-minimizing in $(\mathcal{V}_0,G)$. We formulate this result in the language of integral currents.

\begin{theorem}\label{thm:general_strict_minimality_slicing}
    Assume that, for every $c\in \Sigma$, the integral $(n-k)$-current induced by $N_0[c]$ is strictly mass-minimizing in $(\mathcal{V}_0[c], \tilde{G}_c)$. Then the integral $n$-current induced by $N_0$ is strictly mass-minimizing in $(\mathcal{V}_0,G)$. 
\end{theorem}

Recall that strict mass-minimality for integral currents is defined in Definition \ref{def:mass_minimizing_current}.  

\begin{proof}
    First, note that $N_0[c],N_0$ indeed induce well-defined currents in $(\mathcal{V}_0,G)$, since they are oriented submanifolds (see Remark \ref{rem:slices_orientation}).   
    Let $S=\llbracket N_0, 1, \tau_N \rrbracket$ denote the integral current  induced by $N_0$. Let $T$ be an integral current in $(\mathcal{V}_0,G)$ satisfying $\partial T =\partial S$. We first prove the inequality $\mathbf{M}_G(T)\geq \mathbf{M}_G(S)$
    and then analyze the equality case. 

    Recall the slicing operator for integral currents introduced in Section \ref{subsec:slicing_currents}. Applying it with respect to the slicing function $f:\mathcal{V}_0\rightarrow \Sigma$ gives the well-defined integral $(n-k)$-currents
    \[
    S_c:=\left\langle S,f,c \right\rangle, \quad T_c:=\left\langle T,f,c \right\rangle.
    \]
    From Proposition \ref{prop:slicing_integral_currents} and the remark following it, $S_c$ is the integral current induced by $N_0[c]$ for almost every $c\in \Sigma$. Therefore $S_c$ is mass-minimizing in $(\mathcal{V}_0[c],\tilde{G}_c)$ for almost every $c\in \Sigma$. 
    
    As for the slices $T_c$, from Proposition \ref{prop:slicing_currents} it follows that for almost every $c\in \Sigma$, 
    \[
    \partial T_c=(-1)^k \left\langle \partial T,f,c \right\rangle = (-1)^k \left\langle \partial S,f,c \right\rangle=\partial S_c
    \]
    and $\mathrm{spt}(T_c)\subseteq \mathcal{V}_0[c]$. Therefore minimality of $S_c$ applies and we get
    \begin{equation}\label{eq:M(T_c)>M(S_c)}
        \mathbf{M}_{\tilde{G}}(T_c)\geq \mathbf{M}_{\tilde{G}}(S_c)
    \end{equation}
    for almost every $c\in \Sigma$.

    We now apply the coarea formula to integrate the slice-by-slice inequality (\ref{eq:M(T_c)>M(S_c)}) and obtain the desired inequality $\mathbf{M}_G(T)\geq\mathbf{M}_G(S)$.

    By Theorem \ref{thm:integer-rectifiable_currents_in_Hilbert_manifolds}, we can write $T=\llbracket X,\theta,\tau\rrbracket$, where $X\subseteq\mathcal{V}_0$ is countably $\mathcal{H}_G^n$-rectifiable and $\theta\in L^1(X,\mathbb{N})$ is positive. Write $X[c]:=X\cap f^{-1}(c)$. By Proposition \ref{prop:slicing_integral_currents} and the remark following it, for almost every $c\in\Sigma$, we have $T_c=\llbracket X[c],\theta,\tau_c\rrbracket$. By definition of $\tilde{G}$, we get that for almost every $c\in\Sigma$, 
\begin{align*}
    \mathbf{M}_{\tilde{G}}(T_c)=\int_{X[c]}\theta(x)\,d\mathcal{H}_{\tilde{G}}^{n-k}(x) 
    =\int_{X[c]}\frac{\theta(x)}{J_x^kf}\,d\mathcal{H}_G^{n-k}(x).
\end{align*}
Using the inequality $J_x^k(f|_X)\leq J_x^kf$ and applying the coarea formula (Theorem \ref{thm:rectifiable_coarea_formula}), we obtain
\begin{align*}
    \mathbf{M}_G(T)
    &=\int_X\theta(x)\,d\mathcal{H}_G^n(x)
    \overset{(*)}{\geq}\int_X\theta(x)\frac{J_x^k(f|_X)}{J_x^kf}\,d\mathcal{H}_G^n(x)\\
    &=\int_\Sigma\left(\int_{X[c]}\frac{\theta(x)}{J_x^kf}\,d\mathcal{H}_G^{n-k}(x)\right)d\mathrm{vol}_\Sigma(c)\\
    &=\int_\Sigma\mathbf{M}_{\tilde{G}}(T_c)\,d\mathrm{vol}_\Sigma(c)
    \overset{(**)}{\geq}\int_\Sigma\mathbf{M}_{\tilde{G}}(S_c)\,d\mathrm{vol}_\Sigma(c)=\mathbf{M}_G(S),
\end{align*}
where the last equality is Equation \eqref{eq:coarea_f2}, rewritten in current notation. This proves that $S$ is mass-minimizing in $(\mathcal{V}_0,G)$.

Finally, we prove that $S$ is \emph{strictly} mass-minimizing. That is, we assume $\mathbf{M}_G(T)=\mathbf{M}_G(S)$ and prove $T=S$. Equality of the masses means that all inequalities above become equalities. In particular,
\begin{itemize}
    \item Equality in $(*)$ implies $J_x^k\left(f|_X\right)=J^k_x(f)$ for $\mathcal{H}^n_G$-almost every $x\in X$. 
    \item Equality in $(**)$ implies $\mathbf{M}_{\tilde{G}}\left(S_c\right)=\mathbf{M}_{\tilde{G}}\left(T_c \right)$
    for almost every $c\in \Sigma$. Combining this with strict mass-minimality of $S_c$, we get $T_c=S_c$
    for almost every $c\in \Sigma$.
\end{itemize}
The desired equality $T=S$ then follows from Corollary \ref{cor:coarea_equailty_rectifiable}.
\end{proof}

\subsection{Slicing the special embedding}\label{subsec:slicing_the_special_embedding}

We now apply the results from Section \ref{subsec:general_slicing} to prove Theorem \ref{thm:locally_volume_minimizing}. Recall the setting of the theorem: $(\mathbb{D}^n,g)$ is a simple manifold, $\Sigma \subseteq \mathrm{Int}(\mathbb{D}^n)$ is a  connected, orientable compact submanifold of dimension $0\leq k<n$, and $N_\varepsilon(\Sigma)$ denotes its closed tubular neighborhood of radius $\varepsilon$.

\begin{proof}[Proof of Theorem~\ref{thm:locally_volume_minimizing}]
Let $N_0=N_{\varepsilon_0}(\Sigma)$
be the tubular neighborhood of $\Sigma$ in $(\mathbb{D}^n,g)$ provided by Lemma \ref{lem:N_epsilon(Sigma)}. Let $\Phi:N_0\rightarrow \mathcal{L}$ be the special embedding from Definition \ref{def:constructing_special_embedding} and let $G$ be the special Riemannian metric from Definition \ref{def:constructing_special_metric}, defined on an open neighborhood $\mathcal{U}$ of $\Phi(N_0)$. 
For notational convenience, we identify $N_0$ with its isometric image $\Phi(N_0)$. That is, we regard $N_0$ as a submanifold of $(\mathcal{U},G)$.

Let $\mathcal{V}_0=\mathcal{V}_{\delta_0}(N_0)\subseteq \mathcal{U}$
be the tubular neighborhood of $N_0$ in $(\mathcal{U},G)$ provided by Lemma \ref{lem:V_delta(N)}. Let $f=P_\Sigma\circ P_N:\mathcal{V}_0\rightarrow\Sigma$ be the slicing function. From Corollary \ref{cor:minimal_embedding}, $N_0$ is a minimal submanifold of $(\mathcal{V}_0,G)$. It then follows from Theorem \ref{thm:general_minimal_submanifold_slicing} that $N_0[c]$ is a minimal submanifold of $(\mathcal{V}_0[c],\tilde{G}_c)$ for every $c\in \Sigma$.  

Now, the idea is to use the fact that every minimal submanifold is locally a strict volume-minimizer, a fact that remains true for finite-dimensional submanifolds of Riemannian Hilbert domains by Theorem \ref{thm:quantitative_volume_minimization_radius}. For each $c\in \Sigma$, let $r(c)$ be the positive radius provided by Theorem \ref{thm:quantitative_volume_minimization_radius}, applied to $(\mathcal{V}_0[c],\tilde{G}_c)$ at the point $c$. (Strictly speaking, Theorem \ref{thm:quantitative_volume_minimization_radius} does not apply directly to $(\mathcal{V}_0[c],\tilde{G}_c)$, since it is not a Riemannian Hilbert domain; however, it can be identified with a Hilbert domain through uniformly bounded local trivializations). 

Moreover, we claim that there exists a positive $\delta_1$ such that $r(c)\geq \delta_1$ for every $c\in \Sigma$. Indeed, as in the quantitative assertion of Theorem \ref{thm:main_theorem}, assume uniform bounds on $\|g\|_{C^m}$ and $\|\mathrm{II}_\Sigma\|_{C^m}$ for some sufficiently large integer $m$, as well as a uniform ellipticity bound on $g$ and a positive lower bound on the normal injectivity radius of $\Sigma$. Then standard estimates for the exponential map, together with the defining formulas for $G$ and $N$, yield the uniform bounds required in the quantitative assertion of Theorem \ref{thm:quantitative_volume_minimization_radius} and therefore imply a uniform positive lower bound on $r(c)$. The details involve standard but somewhat technical estimates, and we omit them here.

Let $\mathcal{B}_c$ denote the closed geodesic ball of radius $\delta_1$ centered at $c$ in $(\mathcal{V}_0[c],\tilde{G}_c)$. We get that the integral current induced by $N_0[c]\cap\mathcal{B}_c$ is strictly mass-minimizing in $(\mathcal{B}_c,\tilde{G}_c)$. 

We can now complete the proof of Theorem \ref{thm:locally_volume_minimizing}.
Define
\[
\varepsilon_1 = \min \left\{ \varepsilon_0, \delta_0, \frac{1}{8}\delta_1 \right\}
\]
and let
\[
N_1:= N_{\varepsilon_1}(\Sigma)\subseteq N_0, \quad \mathcal{V}_1:=\mathcal{V}_{\varepsilon_1}(N_1)\subseteq \mathcal{V}_0\subseteq \mathcal{U}.
\]
By definition, $\mathcal{V}_1$ is a closed, piecewise smooth subdomain of $\mathcal{U}$. Also see illustration in Figure \ref{fig:V_1_slices_V_0}.

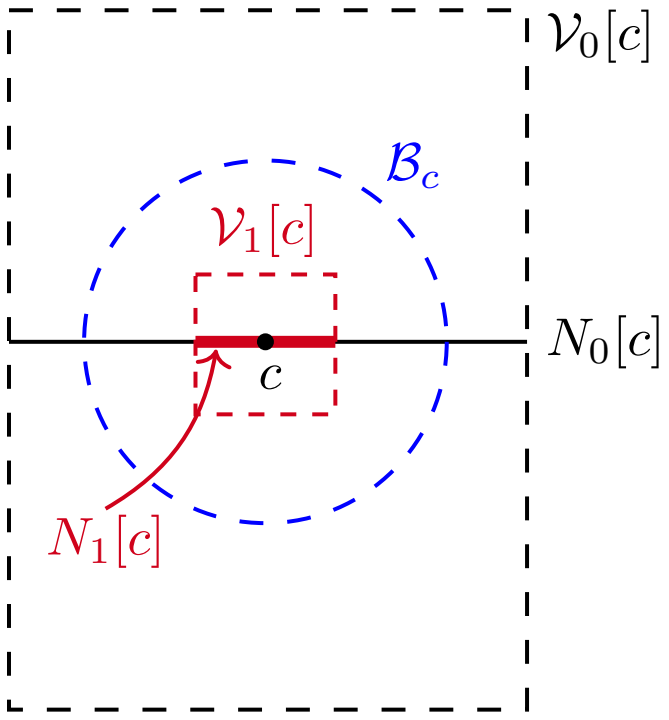
\begin{figure}[ht]
\centering
\begin{tikzpicture}[x=0.75pt,y=0.75pt,yscale=-1,xscale=1,line width=0.75pt, scale=0.65]
  \definecolor{myBlue}{RGB}{0,0,255}
  \definecolor{myRed}{RGB}{208,2,27}

  \draw [dash pattern={on 4.5pt off 4.5pt}] (100,20) -- (300,20) -- (300,290) -- (100,290) -- cycle ;

  \draw (100,148) -- (300,148) ;

  \draw [color=myBlue, dash pattern={on 4.5pt off 4.5pt}] (199,148) circle [radius=70] ;

  \draw [color=myRed, dash pattern={on 3pt off 3pt}] (172,122) -- (226,122) -- (226,176) -- (172,176) -- cycle ;

  \draw [color=myRed, line width=2.25pt] (172,148) -- (226,148) ;

  \draw [fill=black] (199,148) circle [radius=2.5] ;

  \node [anchor=west, inner sep=0.75pt] (V0) at (305,30) {$\mathcal{V}_{0}[c]$};

  \node [anchor=west, inner sep=0.75pt] (N0) at (305,148) {$N_{0}[c]$};

  \node [anchor=west, inner sep=0.75pt, color=myBlue] (Bc) at (243,80) {$\mathcal{B}_{c}$};

  \node [anchor=west, inner sep=0.75pt, color=myRed] (V1) at (175,105) {$\mathcal{V}_{1}[c]$};

  \node [anchor=west, inner sep=0.75pt, color=myRed] (N1) at (112,225) {$N_{1}[c]$};
  \draw [->, color=myRed] (N1.north) to [bend left=25] (180,151) ;

  \node [anchor=north west, inner sep=0.75pt] at (194,155) {$c$};

\end{tikzpicture}
\caption{Slices in $\mathcal{V}_0[c]$.}
\label{fig:V_1_slices_V_0}
\end{figure}

\begin{lemma}
    For every $c\in \Sigma$ we have $\mathcal{V}_1[c]\subseteq \mathcal{B}_c$. 
\end{lemma}
\begin{proof}
Let $\varphi\in \mathcal{V}_1[c]$ and $x=P_N(\varphi)\in N_1[c]$. From (\ref{eq:distance_G_tilde_comatibility}) we have 
\[
d_{\tilde{G}_{c}}(\varphi,x) \leq4d_{G}(\varphi,x)\leq4\varepsilon_{1}\leq \frac{1}{2}\delta_{1}.
\]
Similarly, letting $h=g|_N$ be the induced metric on $N$, we have
\[
d_{\tilde{G}_{c}}(x,c)\leq 4d_{h}(x,c)\leq 4\varepsilon_{1}\leq \frac{1}{2}\delta_{1}.
\]
Overall we get $d_{\tilde{G}_c}(\varphi,c)\leq \delta_1$, so $\varphi \in \mathcal{B}_c$ as desired.     
\end{proof}

Finally, fix $c\in \Sigma$ and consider the slice $N_1[c]$. From the previous lemma we have $N_1[c]\subseteq N_0[c]\cap \mathcal{B}_c$. Strict mass-minimization is a hereditary property (Lemma \ref{lem:mass_minimizing}), thus the integral current induced by $N_1[c]$ is also strictly mass-minimizing in $(\mathcal{B}_c,\tilde{G}_c)$. Applying the previous lemma again, $N_1[c]$ is also strictly mass-minimizing in $(\mathcal{V}_1[c], \tilde{G}_c)$. It now follows from Theorem \ref{thm:general_strict_minimality_slicing} that $N_1$ is strictly mass-minimizing in $(\mathcal{V}_1,G)$. This completes the proof. 
\end{proof}

\section{Global volume-minimality}\label{sec:global_minimality}

In the previous section, we proved that the image of the special embedding $\Phi(N_1)$ is volume-minimizing in a sufficiently small domain $\mathcal{V}_1$. However, to prove filling minimality and boundary rigidity, we must also compare $\Phi(N_1)$ with embeddings of competitor manifolds into $\mathcal{L}$ whose images need not be contained in $\mathcal{V}_1$.

\begin{figure}[htbp]
  \centering

\tikzset{every picture/.style={line width=0.75pt}} 
\begin{tikzpicture}[x=0.75pt,y=0.75pt,yscale=-1,xscale=1,scale=0.6]

\definecolor{myRed}{RGB}{208,2,27}
\definecolor{myBlue}{RGB}{0,0,255}

\draw[dash pattern={on 4.5pt off 4.5pt}]
    (222,69) rectangle (377,264);

\draw[myRed,line width=2.25pt]
    (252,166.5) -- (347,166.5);

\draw[myBlue] (222,166.5) -- (252,166.5);

\draw[myBlue] (347,166.5) -- (377,166.5);

\fill[black] (252,166.5) circle[radius=4];
\fill[black] (347,166.5) circle[radius=4];

\draw[myBlue]
    (222,166.5)
    .. controls (169,151.5) and (173,38) .. (258,20)
    .. controls (343,2) and (359.97,13.53) .. (392,34)
    .. controls (424.03,54.47) and (422.51,117.82) .. (377,166.5);

\node[anchor=north west,inner sep=0.75pt]
    at (340,40) {$\mathcal{V}_{1}$};

\node[anchor=north,inner sep=0.75pt,myRed]
    at (299.5,135) {$\Phi(N_{1})$};

\node[anchor=north west,inner sep=0.75pt,myBlue]
    at (417,44.4) {$\tilde{\Phi}(\tilde{N})$};

\end{tikzpicture}
  \caption{$\Phi(N_1)$ is minimizing among competitors in $\mathcal{V}_1$ with the same boundary, but is not minimizing compared to $\tilde{\Phi}(\tilde{N})\cap\mathcal{V}_1$.}
  \label{fig:minimizing_in_V_1}
\end{figure}
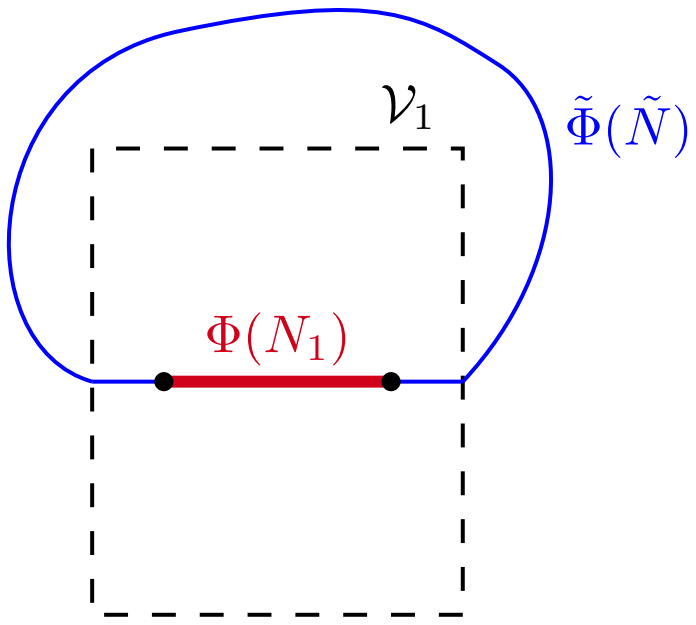

Our approach to resolving this issue is as follows. Let $\tilde{N}$ be a competitor manifold with $\partial \tilde{N}=\partial N_1$ and let $\tilde{\Phi}:\tilde{N}\rightarrow\mathcal{L}$ be an embedding satisfying $$\tilde{\Phi}\big|_{\partial\tilde{N}}
=
\Phi\big|_{\partial N_1}.$$ 
Instead of comparing $\Phi(N_1)$ directly to $\tilde{\Phi}(\tilde{N})$, we restrict to the portion of the competitor contained in $\mathcal{V}_1$. Ideally, we would therefore like to prove
$$
\mathrm{vol}_G(\Phi(N_1))
\leq
\mathrm{vol}_G\big(\tilde{\Phi}(\tilde{N})\cap\mathcal{V}_1\big).
$$
However, as demonstrated in Figure \ref{fig:minimizing_in_V_1}, this cannot be guaranteed in general. The issue is that $\tilde{\Phi}(\tilde{N})\cap\mathcal{V}_1$ may have additional boundary along $\partial\mathcal{V}_1$, which means we cannot directly apply the volume-minimality result from the previous section. To deal with this additional boundary, we will need to restrict from $N_1$ to a smaller submanifold $N_2\subseteq N_1$.

The following theorem is the main result of this section. Here $\varepsilon_1$ is the constant provided by Theorem \ref{thm:locally_volume_minimizing}, and we continue the convention from Section \ref{sec:slicing_method} of identifying $N_1$ with its isometrically embedded image $\Phi(N_1)$. 

\begin{theorem}\label{thm:global_minimality_N2}
    There exists $0<\varepsilon_2<\varepsilon_1$ such that the following holds. Let  $N_2=N_{\varepsilon_2}(\Sigma)$, and let $S$ denote the integral $n$-current induced by $N_2$. 
    Let $T$ be an integral $n$-current in $(\mathcal{V}_1,G)$ satisfying
    \begin{equation}\label{eq:global_boundary_condition}
        \partial T = \partial S + Q
    \end{equation}
    
    for some current $Q$ supported on $\partial\mathcal{V}_1$.
    Then 
    \[
    \mathbf{M}_G(T)\geq \mathbf{M}_G(S)=\mathrm{vol}_g(N_2),
    \]
    and equality holds if and only if $T=S$.
\end{theorem}

\subsection{Reduction to the slice-by-slice statement}

We prove Theorem \ref{thm:global_minimality_N2} from the following slice-by-slice version. 

\begin{proposition}\label{prop:slicewise_global_minimality}
    There exists $0<\varepsilon_2<\varepsilon_1$ such that the following holds for every $c\in \Sigma$. Let  $N_2=N_{\varepsilon_2}(\Sigma)$, and let $S_c$ denote the $(n-k)$-integral current in $(\mathcal{V}_1[c],\tilde{G}_c)$ induced by $N_2[c]$. Let $T_c$ be an integral $(n-k)$-current in $(\mathcal{V}_1[c],\tilde{G}_c)$ satisfying
    \[
    \partial T_c=\partial S_c + Q_c
    \]
    for some current $Q_c$ supported on $\partial (\mathcal{V}_1[c])$.
    Then 
    \[
    \mathbf{M}_{\tilde{G}}(T_c)\geq \mathbf{M}_{\tilde{G}}(S_c)=\mathrm{vol}_{\tilde{G}}(N_2[c]),
    \]
    and equality holds if and only if $T_c=S_c$. 
\end{proposition}

Before proving the proposition, we explain how it implies Theorem \ref{thm:global_minimality_N2}. The argument is analogous to the proof of Theorem \ref{thm:general_strict_minimality_slicing}.

\begin{proof}[Proof of Theorem~\ref{thm:global_minimality_N2}]
    Let $\varepsilon_2$ be the constant from Proposition \ref{prop:slicewise_global_minimality}. Let $ N_2=N_{\varepsilon_2}(\Sigma)$, and let $S$ be the integral $n$-current induced by $N_2$.  
    Let $T$ be an integral $n$-current in $(\mathcal{V}_1,G)$ satisfying
    \[
    \partial T =\partial S +Q, \quad \mathrm{spt}(Q)\subseteq \partial \mathcal{V}_1.
    \]
    We first prove the inequality $\mathbf{M}_G(T)\geq \mathbf{M}_G(S)$ and then analyze the equality case. 
    
     Slicing the integral $n$-currents $S,T$ with respect to the slicing function $f:\mathcal{V}_1\rightarrow \Sigma$, we get that for almost every $c\in \Sigma$, there are well-defined integral $(n-k)$-currents
     \[
     S_c:=\left\langle S,f,c \right\rangle, \quad T_c:=\left\langle T,f,c \right\rangle.
     \]
     We now make two observations. First, from Proposition \ref{prop:slicing_integral_currents} and the remark following it, $S_c$ is the integral $(n-k)$-current induced by $N_2[c]$
     for almost every $c\in \Sigma$. 
     Second, it follows from Proposition \ref{prop:slicing_currents} that for almost every $c\in \Sigma$,
     \[
     \partial T_c =\partial S_c + Q_c, \quad \mathrm{spt}(Q_c)\subseteq \partial \mathcal{V}_1\cap f^{-1}(c)=\partial (\mathcal{V}_1[c]). 
     \]
     We can therefore apply Proposition \ref{prop:slicewise_global_minimality} and deduce 
     \[
     \mathbf{M}_{\tilde{G}}(T_c)\geq \mathbf{M}_{\tilde{G}}(S_c)
     \]
     for almost every $c\in \Sigma$. 

    The next step is to apply the coarea formula to $S$ and $T$ to integrate the above inequality and deduce $\mathbf{M}_G(T)\geq \mathbf{M}_G(S)$. This is exactly the same argument as in the proof of Theorem \ref{thm:general_strict_minimality_slicing}; we avoid repeating the details here. 

    Finally, we need to prove that the equality $\mathbf{M}_G(T)=\mathbf{M}_G(S)$ implies $T=S$. This is again the same argument as in the proof of Theorem \ref{thm:general_strict_minimality_slicing}, using strict mass-minimization of $S_c$ and Corollary \ref{cor:coarea_equailty_rectifiable}.
\end{proof}

It therefore remains to prove Proposition \ref{prop:slicewise_global_minimality}.

\subsection{Idea of the proof}

Before getting into the details, let us give an intuitive explanation of the proof of Proposition \ref{prop:slicewise_global_minimality}. 

Recall from Section \ref{sec:slicing_method} that each slice $N_1[c]$ induces a strictly mass-minimizing integral current in $(\mathcal{V}_1[c], \tilde{G}_c)$. For simplicity, let us imagine that $(\mathcal{V}_1[c],\tilde{G}_c)$ is a $\tilde{G}_c$-geodesic ball of radius $\varepsilon_1$ centered at $c$. In reality, its shape is slightly more complicated, but we will address this technicality later.

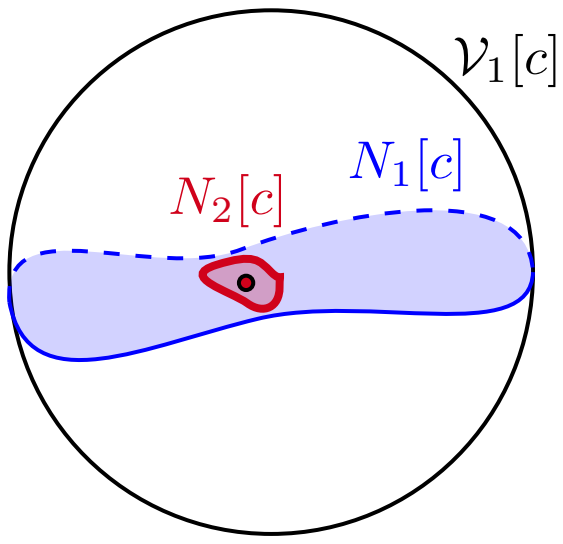
\begin{figure}[ht]
\centering
\begin{tikzpicture}[x=0.75pt,y=0.75pt,yscale=-1,xscale=1,line width=0.75pt, scale=0.6]
  \definecolor{myPurple}{RGB}{0,0,255}
  \definecolor{myRed}{RGB}{208,2,27}

  \draw (330.5,128.5) circle [radius=109.5];

  \fill[fill=myPurple, fill opacity=0.18]
    (221,141) .. controls (229,184) and (279,159) .. (325,148)
              .. controls (371,137) and (439,160) .. (440,128.5)
              .. controls (438,86.5) and (355,105) .. (318,119)
              .. controls (281,133) and (218,100) .. (221,141) -- cycle;

  \draw[myPurple]
    (221,141) .. controls (229,184) and (279,159) .. (325,148)
              .. controls (371,137) and (439,160) .. (440,128.5);

  \draw[myPurple,dashed]
    (221,141) .. controls (218,100) and (281,133) .. (318,119)
              .. controls (355,105) and (438,86.5) .. (440,128.5);

  \filldraw[draw=myRed,line width=1.5pt,fill=myRed,fill opacity=0.25]
    (307.5,125.5) .. controls (323.5,120.5) and (325.5,123.5) .. (330.5,128.5)
                  .. controls (335.5,133.5) and (334,127) .. (334,135)
                  .. controls (334,143) and (327.5,146.5) .. (320.5,141.5)
                  .. controls (313.5,136.5) and (291.5,130.5) .. (307.5,125.5) -- cycle;

  \draw[fill=myRed] (320,133) circle [radius=3];

  \node[anchor=north west,inner sep=0.75pt] at (404,26.4) {$\mathcal{V}_{1}[c]$};
  \node[anchor=north west,inner sep=0.75pt,text=myRed] at (285,85) {$N_{2}[c]$};
  \node[anchor=north west,inner sep=0.75pt,text=myPurple] at (360,70) {$N_{1}[c]$};
\end{tikzpicture}
  \caption{The slices $N_2[c]$ and $N_1[c]$ in the level set $\mathcal{V}_1[c]$.}
  \label{fig:N_2[c]}
\end{figure}

Let $N_2=N_{\varepsilon_2}(\Sigma)$, where we think of $\varepsilon_2$ as being very small compared to $\varepsilon_1$. Then $N_2[c]$ is a small neighborhood of $c$ in $N_1[c]$. See illustration in Figure \ref{fig:N_2[c]}.

Let $S_c$ be the integral current induced by $N_2[c]$. As a restriction of a strictly mass-minimizing current, $S_c$ is also strictly mass-minimizing in $(\mathcal{V}_1[c],\tilde{G})$ (see Lemma \ref{lem:mass_minimizing}). Now let $T_c$ be an integral current in $(\mathcal{V}_1[c],\tilde{G})$ satisfying
\[
\partial T_c=\partial S_c+Q_c,\quad \mathrm{spt}(Q_c)\subseteq \partial (\mathcal{V}_1[c]). 
\]
We need to show $\mathbf{M}_{\tilde{G}}(T_c)\geq \mathbf{M}_{\tilde{G}}(S_c)$.
Using a decomposition theorem for integral currents in complete metric spaces \cite{BonicattoDelNinPasqualetto2022}, we write $T_c$ as a sum of countably many \emph{indecomposable currents} $T_c = \sum_{i}C_i$.
We think of the indecomposable currents $C_i$ as generalized connected components.

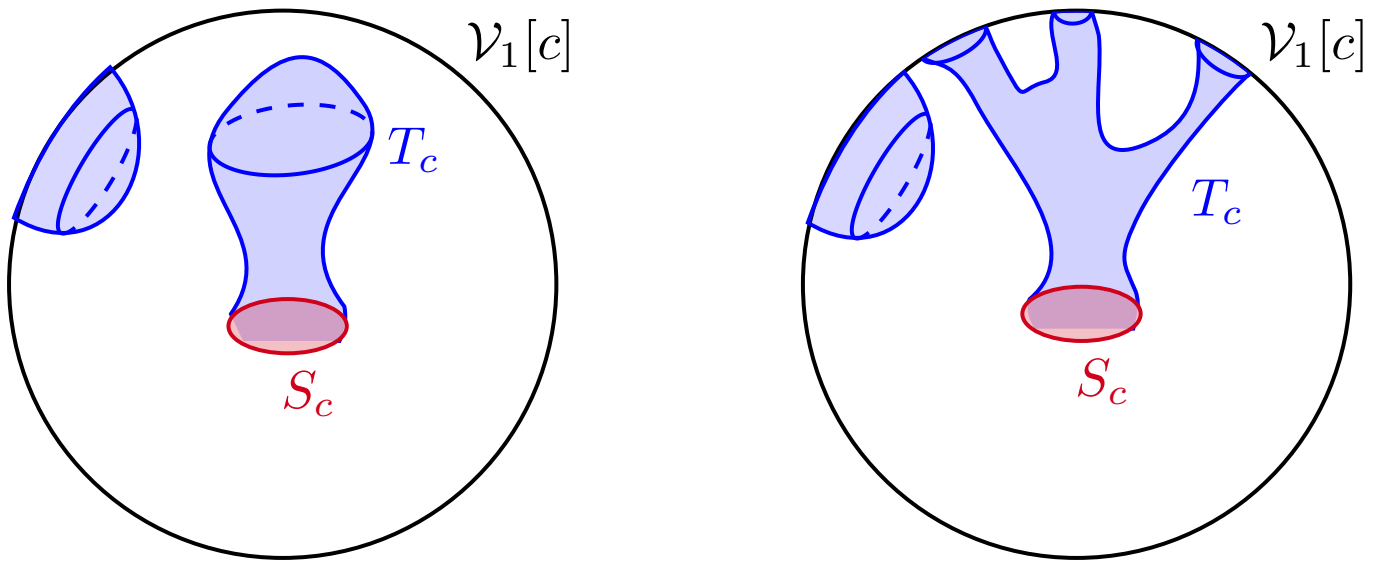
\begin{figure}[ht]
\centering
\setlength{\abovecaptionskip}{7pt}

\begin{tikzpicture}[x=0.58pt,y=0.58pt,yscale=-1,xscale=1,
                    line width=0.75pt,scale=0.8]

  \definecolor{myBlue}{RGB}{0,0,255}
  \definecolor{myRed}{RGB}{208,2,27}

  \def\RedBlobXRad{24}
  \def\RedBlobYRad{11}

  \def\HalfEllipse#1#2#3#4#5#6{
    \begingroup
    \pgfmathsetmacro{\ellmx}{((#2)+(#4))/2}
    \pgfmathsetmacro{\ellmy}{((#3)+(#5))/2}
    \pgfmathsetmacro{\ellux}{((#4)-(#2))/2}
    \pgfmathsetmacro{\elluy}{((#5)-(#3))/2}
    \pgfmathsetmacro{\elllength}{
      sqrt((\ellux)*(\ellux)+(\elluy)*(\elluy))
    }
    \pgfmathsetmacro{\ellnx}{-(#6)*(\elluy)/\elllength}
    \pgfmathsetmacro{\ellny}{ (#6)*(\ellux)/\elllength}
    \draw[#1]
      plot[domain=0:180,samples=33,smooth,variable=\ang]
      ({\ellmx-(\ellux)*cos(\ang)+(\ellnx)*sin(\ang)},
       {\ellmy-(\elluy)*cos(\ang)+(\ellny)*sin(\ang)});
    \endgroup
  }


  \draw (158,128) circle[radius=111];

  \filldraw[draw=myBlue,fill=myBlue,fill opacity=0.16]
    (49,101)
    .. controls (88,125) and (117,74) .. (88,40)
    .. controls (71,55) and (58,76) .. (49,101)
    -- cycle;

  \HalfEllipse{myBlue}{67.995}{107.196}{97.622}{57.120}{-7}
  \HalfEllipse{myBlue,dashed}{67.995}{107.196}{97.622}{57.120}{7}

  \def\LeftRedBlob{
    (160,145) ellipse
    [x radius=\RedBlobXRad,y radius=\RedBlobYRad]
  }

  \def\LeftBlueBlob{
    (137,140)
    .. controls (160,107) and (111,88) .. (135,58)
    .. controls (159,28) and (174,30) .. (191,55)
    .. controls (208,80) and (154,99) .. (183,137)
    .. controls (184,142) and (183,147) .. (181,151)
    -- (142,151)
    .. controls (140,147) and (138,143) .. (137,140)
    -- cycle
  }

  \fill[myBlue,fill opacity=0.18] \LeftBlueBlob;

  \begin{scope}[even odd rule]
    \clip
      (47,17) rectangle (269,239)
      \LeftRedBlob;
    \draw[myBlue] \LeftBlueBlob;
  \end{scope}

  \HalfEllipse{myBlue}{128.324}{72.929}{194.374}{66.015}{14}
  \HalfEllipse{myBlue,dashed}{128.324}{72.929}{194.374}{66.015}{-14}

  \filldraw[draw=myRed,fill=myRed,fill opacity=0.25]
    \LeftRedBlob;

  \node[anchor=north west,inner sep=0.75pt]
    at (230,18) {$\mathcal{V}_{1}[c]$};

  \node[anchor=north west,inner sep=0.75pt,text=myRed]
    at (155,161) {$S_c$};

  \node[anchor=north west,inner sep=0.75pt,text=myBlue]
    at (198,62) {$T_c$};


  \begin{scope}[shift={(0,1)}]

  \draw (480,127) circle[radius=111];

  \filldraw[draw=myBlue,fill=myBlue,fill opacity=0.16]
    (371,102)
    .. controls (410,126) and (439,75) .. (410,41)
    .. controls (393,56) and (380,77) .. (371,102)
    -- cycle;

  \HalfEllipse{myBlue}{389.995}{108.196}{419.622}{58.120}{-7}
  \HalfEllipse{myBlue,dashed}{389.995}{108.196}{419.622}{58.120}{7}

  \coordinate (tipA) at
    ({480+111*cos(-124.3)},{127+111*sin(-124.3)});

  \coordinate (tipB) at
    ({480+111*cos(-94.7)},{127+111*sin(-94.7)});

  \coordinate (tipC) at
    ({480+111*cos(-63.7)},{127+111*sin(-63.7)});

  \def\RightRedBlob{
    (482,139) ellipse
    [x radius=\RedBlobXRad,y radius=\RedBlobYRad]
  }

  \def\RightBlueBlob{
    (461,133)
    .. controls (485.21,112.57) and (453.33,79.56)
       .. (439.4,53.87)

    .. controls (430,36) and (425,39) .. (tipA)
    arc[start angle=-124.3,end angle=-109.5,radius=111]
    .. controls (445,26) and (445,28) .. (448.17,33.68)
    .. controls (460.34,56.36) and (455.33,47.92) .. (467,45)

    .. controls (478.67,42.08) and (466,25) .. (tipB)
    arc[start angle=-94.7,end angle=-86.9,radius=111]
    .. controls (487,19) and (488,22) .. (489,26)
    .. controls (491.27,46.15) and (480.74,80.19) .. (506,71)

    .. controls (531.26,61.81) and (530,40) .. (tipC)
    arc[start angle=-63.7,end angle=-50.5,radius=111]
    .. controls (543.49,46.56) and (515.18,79.16)
       .. (505.65,97.94)

    .. controls (496.13,116.72) and (499.06,118.31)
       .. (504,130)
    .. controls (506,136) and (504,141) .. (503,145)
    -- (463,145)
    .. controls (461,142) and (459,137) .. (461,133)
    -- cycle
  }

  \begin{scope}
    \clip (480,127) circle[radius=111];

    \fill[myBlue,fill opacity=0.18] \RightBlueBlob;

    \begin{scope}[even odd rule]
      \clip
        (369,16) rectangle (591,238)
        \RightRedBlob;
      \draw[myBlue] \RightBlueBlob;
    \end{scope}

  \end{scope}

  \foreach \startangle/\endangle/\depth in {
      -124.3/-109.5/6,
      -94.7/-86.9/5,
      -63.7/-50.5/6
  }{
    \pgfmathsetmacro{\ax}{480+111*cos(\startangle)}
    \pgfmathsetmacro{\ay}{127+111*sin(\startangle)}
    \pgfmathsetmacro{\bx}{480+111*cos(\endangle)}
    \pgfmathsetmacro{\by}{127+111*sin(\endangle)}

    \HalfEllipse{myBlue}{\ax}{\ay}{\bx}{\by}{\depth}
  }

  \filldraw[draw=myRed,fill=myRed,fill opacity=0.25]
    \RightRedBlob;

  \node[anchor=north west,inner sep=0.75pt]
    at (552,17) {$\mathcal{V}_{1}[c]$};

  \node[anchor=north west,inner sep=0.75pt,text=myRed]
    at (477,155) {$S_c$};

  \node[anchor=north west,inner sep=0.75pt,text=myBlue]
    at (524,82) {$T_c$};

  \end{scope}

\end{tikzpicture}
\caption{Two possible cases for $T_c$.}
\label{fig:T_c}
\end{figure}

We now have two possible cases, illustrated in Figure \ref{fig:T_c}.

\textbf{Case 1.} One of the components $C_i$ satisfies $\partial C_i = \partial S_c$. In this case, minimality of $S_c$ implies
\[
\mathbf{M}_{\tilde{G}}(T_c)\geq \mathbf{M}_{\tilde{G}}(C_i)\geq \mathbf{M}_{\tilde{G}}(S_c). 
\]

\textbf{Case 2.} There exists a component $C_i$ such that $\mathrm{spt}(\partial C_i)$ intersects non-trivially both $\mathrm{spt}(\partial S_c)$ and $\partial (\mathcal{V}_1[c])$. In this case, $\mathrm{spt}(C_i)$ connects the boundary of the $\varepsilon_1$-ball around $c$ to $\mathrm{spt}(\partial S_c)$, which remains very close to $c$. Intuitively, since $\varepsilon_2 \ll \varepsilon_1$, this should imply a strict inequality 
\[
\mathbf{M}_{\tilde{G}}(T_c)\geq \mathbf{M}_{\tilde{G}}(C_i)> \mathbf{M}_{\tilde{G}}(S_c). 
\]
To make the last step precise, we would have liked to make the following argument, using the monotonicity formula for currents. Assume that Plateau's problem for the boundary $\partial T_c$ admits a solution. That is, there exists a mass-minimizing integral current $T'$ with $\partial T'=\partial T_c$. Then $\mathbf{M}_{\tilde{G}}(T')\leq \mathbf{M}_{\tilde{G}}(T_c)$, so it suffices to prove $$\mathbf{M}_{\tilde{G}}(T')\geq \mathbf{M}_{\tilde{G}}(S_c).$$ 
Apply the decomposition argument above to $T'$ and consider Case 2. Since $T'$ is mass-minimizing, we can apply the monotonicity formula \cite[(2.19)]{AmbrosioDeLellisSchmidt2018} around a point $x\in \mathrm{spt}(T')$ at distance $\varepsilon_1/2$ from $c$. The formula says that the mass contained in a ball centered at $x$ grows at least as fast as the $(n-k)$-dimensional volume of the ball, which in this case implies
\[
\mathbf{M}_{\tilde{G}}(T')\geq \mathrm{const}\cdot \varepsilon_1^{n-k}. 
\]
Then, by choosing $\varepsilon_2$ sufficiently small with respect to $\varepsilon_1$, we obtain the desired strict inequality $\mathbf{M}_{\tilde{G}}(T') > \mathbf{M}_{\tilde{G}}(S_c)$.

The issue with the above argument is that Plateau's problem in infinite dimensional Riemannian Hilbert domains is not guaranteed to have a solution. To bypass this issue, we invoke Ekeland's principle \cite{Ekeland1974}. It allows us to replace an actual mass minimizer with an almost minimizing current, for which a suitable monotonicity estimate can still be obtained. This part of the argument follows a similar application of Ekeland's principle in \cite[Proof of Theorem 10.6]{ambrosio2000currents}.

\subsection{Proof of Proposition \ref{prop:slicewise_global_minimality}}

To formalize the proof of Proposition \ref{prop:slicewise_global_minimality}, we begin with some preliminary lemmas. We begin by describing the approximate shape of the slices $(\mathcal{V}_1[c],\tilde{G}_c)$. Recall that $N_1=N_{\varepsilon_1}(\Sigma)$ is the closed $\varepsilon_1$-tubular neighborhood of $\Sigma$ in $(\mathbb{D}^n,g)$, and that $\mathcal{V}_1=\mathcal{V}_{\varepsilon_1}(N_1)$ is the closed $\varepsilon_1$-tubular neighborhood of $N_1$ in $(\mathcal{U},G)$, where $\varepsilon_1$ is the constant from Theorem \ref{thm:locally_volume_minimizing}. We therefore expect each slice $\mathcal{V}_1[c]$ to resemble a product of two closed balls of radius $\varepsilon_1$ in Hilbert spaces of the appropriate dimensions. The following lemma makes this observation precise.

\begin{lemma}\label{lem:shape_of_V1[c]}
    Fix an $(n-k)$-dimensional subspace $\mathcal{L}_1\subseteq \mathcal{L}$, and let $\mathcal{L}_2$ be its orthogonal complement in $\mathcal{L}$ with respect to $\left\langle \cdot,\cdot \right\rangle
    _{\mathcal{L}}$. Let
    \begin{equation}\label{eq:D_domain}
        \mathcal{D}:=\overline{B}_{\mathcal{L}_1}\left( 0,\varepsilon_1 \right) \times \overline{B}_{\mathcal{L}_2}\left( 0,\varepsilon_1 \right).
    \end{equation}
    Then, for every $c\in \Sigma$, there exists a bi-Lipschitz diffeomorphism
    \[
    \psi_c: (\mathcal{D}, \left\langle \cdot, \cdot \right\rangle_{\mathcal{L}}) \rightarrow (\mathcal{V}_{1}[c],\tilde{G}_c)
    \]
    with bi-Lipschitz constants uniformly bounded in $c\in\Sigma$.
\end{lemma}

\begin{proof}
Fix $c\in\Sigma$, and let
\[
\mathcal{L}_{1,c}=(T_c\Sigma)^{\perp_g}
\subseteq T_cN_1,\qquad
\mathcal{L}_{2,c}=(T_cN_1)^{\perp_G}
\subseteq T_c\mathcal{U}.
\]
Choose linear isometries identifying $\mathcal{L}_{1,c}$ and
$\mathcal{L}_{2,c}$ with $\mathcal{L}_1$ and $\mathcal{L}_2$,
respectively, and set
\[
\mathcal{D}_c=
\overline{B}_{\mathcal{L}_{1,c}}(0,\varepsilon_1)
\times
\overline{B}_{\mathcal{L}_{2,c}}(0,\varepsilon_1).
\]

We construct a diffeomorphism
$\psi_c:\mathcal{D}_c\rightarrow\mathcal{V}_1[c]$.
For $v\in\mathcal{L}_{1,c}$, let
\[
\gamma_v(t)=\exp_c^h(tv),\qquad 0\leq t\leq 1,
\]
where $h=g|_{N_1}$ is the induced metric on $N_1$. Denote by $P_v^\perp$ the parallel transport along
$\gamma_v$ with respect to the normal connection of
$N_1\subseteq(\mathcal{U},G)$. Define
\[
\psi_c(v,w)
=\exp_{\exp_c^h(v)}^G(P_v^\perp w).
\]
In words, $v$ determines a point in $N_1[c]$ through the exponential map in $(N_1,h)$, and $w$ controls the direction orthogonal to $N_1[c]$ through the exponential map in $(\mathcal{V}_1,G)$.

From the definitions of $N_1[c]$ and $\mathcal{V}_1[c]$ it follows that $\psi_c$ is a diffeomorphism. Moreover, for every
$0<\varepsilon<\varepsilon_1$, letting $N=N_{\varepsilon}(\Sigma)$, we have
\begin{equation}\label{eq:psi_c}
    \psi_c^{-1}(N[c])
=\overline{B}_{\mathcal{L}_{1,c}}(0,\varepsilon)
\times\{0\}.
\end{equation}

It remains to establish the uniform bi-Lipschitz bounds.
From Lemmas \ref{lem:N_epsilon(Sigma)} and \ref{lem:V_delta(N)}, the exponential maps $\exp^h$ and $\exp^G$, restricted to the normal bundles $\nu_{\leq\varepsilon_0}\Sigma$ and $\nu_{\leq\delta_0}N_0$ respectively, are diffeomorphisms with uniformly bounded derivatives and derivatives of their inverses. Moreover, parallel transport in the normal bundle
of $N_0$ depends smoothly on the base point and
the path. Compactness of $\Sigma$ allows us to uniformly bound the differentials
of the parallel transport maps and their inverses. It follows that the
differentials of $\psi_c$ and $\psi_c^{-1}$ are
uniformly bounded, independently of $c\in\Sigma$.
This proves that the maps $\psi_c$ are uniformly bi-Lipschitz
with respect to $G$.

Finally, from compatibility of $\tilde{G}_c$ with respect to $G$ (see (\ref{eq:G_tilde_bounds})), the same conclusion holds with respect to
$\tilde G_c$.
\end{proof}

\begin{corollary}\label{cor:V1[c]_radius_lower_bound}
    There exists a positive constant $c_1$ such that
    \[
    d_{\tilde{G}_c}(x,c)\geq c_1\varepsilon_1
    \]
    for every $c\in \Sigma$ and $x\in \partial \mathcal{V}_1[c].$
\end{corollary}

The following corollary follows by combining the last lemma with (\ref{eq:psi_c}). 

\begin{corollary}\label{cor:V1[c]_volume_bound}
    There exists a positive constant $\omega$ such that for every $0<\varepsilon<\varepsilon_1$, letting $N=N_{\varepsilon}(\Sigma)$, we have
    \[
    \mathrm{vol}_{\tilde{G}}(N[c])\leq \omega \varepsilon^{n-k}.
    \]
\end{corollary}

Another consequence of the lemma is that $(\mathcal{V}_1[c],\tilde{G}_c)$ is an \emph{isoperimetric space}. This fact will be used to prove a monotonicity formula for almost-minimizing currents. In what follows, we let $\mathbf{I}_\ell(E_c)$ denote the space of integral $\ell$-currents in a complete metric space $E$.

\begin{corollary}\label{cor:V1[c]_isoperimetric}
   Let $\ell \geq 1$ be an integer. Then there exists a constant $\gamma_\ell$ such that for every $c\in \Sigma$, the space $E_c:=(\mathcal{V}_1[c],\tilde{G}_c)$ satisfies the following isoperimetric property. For every $S\in \mathbf{I}_{\ell}(E_c)$ with $\partial S=0$ there exists $T\in \mathbf{I}_{\ell+1}(E_c)$ with $\partial T =S$ such that
   \[
   \mathbf{M}_{\tilde{G}}(T)\leq \gamma_\ell \big( \mathbf{M}_{\tilde{G}}(S) \big)^{(\ell+1)/\ell}.
   \]
\end{corollary}
\begin{proof}
    Fix $\ell \geq 1$. As proved in \cite[Appendix B]{ambrosio2000currents}, the separable Hilbert space $\mathcal{L}$ satisfies the isoperimetric property for currents of bounded support, with some absolute isoperimetric constant $\gamma_{\mathcal{L},\ell}$.
    Now consider the closed subdomain $\mathcal{D}\subseteq \mathcal{L}$ defined in (\ref{eq:D_domain}). $\mathcal{D}$ is convex, thus the nearest-point projection $\mathcal{L}\rightarrow \mathcal{D}$ is $1$-Lipschitz. It follows that $(\mathcal{D},\left\langle \cdot, \cdot \right\rangle_{\mathcal{L}})$ also satisfies the isoperimetric inequality with the same constant $\gamma_{\mathcal{L},\ell}$. 

    Finally, the isoperimetric inequality for $E_c=(\mathcal{V}_1[c],\tilde{G}_c)$ follows from Lemma \ref{lem:shape_of_V1[c]} by pulling back through the bi-Lipschitz diffeomorphisms $\psi_c$. 
\end{proof}

The last ingredient we need for the proof is Ekeland's principle \cite{Ekeland1974}. Let $\mathcal{X}$ be a complete metric space and let $f:\mathcal{X}\rightarrow \mathbb{R}$ a continuous function that is bounded from below. Fix $\tau>0$ and
$x_0\in \mathcal{X}$ such that
\[
f(x_0)\leq \tau+ \inf_{x\in \mathcal X}f(x).
\]
Ekeland's principle states that there exists $y\in \mathcal{X}$ such that $f(y)\leq f(x_0)$ and $y$ is an absolute minimum point of 
\[
x\mapsto f(x)+\tau d_\mathcal{X}(x,y).
\]
We think of $y$ as an “almost minimizer” of $f$. In the proof below, we apply this principle with $f=\mathbf{M}_{\tilde{G}}$ and $\mathcal{X}$ the space of integral currents with a prescribed boundary, which is complete under the mass distance. 

\begin{proof}[Proof of Proposition~\ref{prop:slicewise_global_minimality}]
    Fix $0<\varepsilon_2<\varepsilon_1$; we will impose additional smallness conditions on $\varepsilon_2$ later in the proof. Fix $c\in \Sigma$, denote $E_c=(\mathcal{V}_1[c],\tilde{G}_c)$ as above, and let $S_c \in \mathbf{I}_{n-k}(E_c)$ be the current induced by $N_2[c]$, where $N_2=N_{\varepsilon_2}(\Sigma)$. 
    Let $T_c\in \mathbf{I}_{n-k}(E_c)$ with 
    \[
    \partial T_c =\partial S_c+Q_c,\quad \mathrm{spt}(Q_c)\subseteq \partial(\mathcal{V}_1[c]).
    \]
    We need to show $\mathbf{M}_{\tilde{G}}(T_c)\geq \mathbf{M}_{\tilde{G}}(S_c)$, with equality if and only if $T_c=S_c$.

    We begin by replacing $T_c$ with an “almost minimizer” $T'\in \mathbf{I}_{n-k}(E_c)$ as follows. Let $\mathcal{X}$ be the space of all $T\in \mathbf{I}_{n-k}(E_c)$ such that $\partial T =\partial T_c$; crucially, this space is complete with respect to the mass norm \cite[Theorem 8.5]{ambrosio2000currents}. Let
\[
m:=\inf\left\{\mathbf{M}_{\tilde{G}}(T):T\in\mathcal{X}\right\}.
\]
If $\mathbf{M}_{\tilde{G}}(T_c)=m$, set $T'=T_c$.
Otherwise, choose $0<\tau<1/2$ such that
$\mathbf{M}_{\tilde{G}}(T_c)>m+\tau$.
Applying Ekeland's principle to
$\mathcal{X}$ equipped with the mass norm and $T_0$ such that $\mathbf{M}_{\tilde{G}}(T_0) < m+\tau$,
there exists $T'\in\mathcal{X}$ such that $\mathbf{M}_{\tilde{G}}(T')<\mathbf{M}_{\tilde{G}}(T_0)$
and the function
\[
T\mapsto \mathbf{M}_{\tilde{G}}(T)
+\tau \mathbf{M}_{\tilde{G}}(T'-T),
\qquad T\in\mathcal{X},
\]
attains its minimum at $T'$.

    Note that $\mathbf{M}_{\tilde{G}}(T')\leq\mathbf{M}_{\tilde{G}}(T_c)$. Therefore, it suffices to prove
    \[
    \mathbf{M}_{\tilde{G}}(T')\geq\mathbf{M}_{\tilde{G}}(S_c)
    \]
    with equality if and only if $S_c=T'=T_c$.  
    
    We apply the decomposition theorem for integral currents in complete metric spaces, given in \cite{BonicattoDelNinPasqualetto2022}. The theorem provides a decomposition of $T'$ into countably many components $T'=\sum_i C_i$ such that
    \[
    \mathbf{M}_{\tilde{G}}(T')=\sum_i \mathbf{M}_{\tilde{G}}(C_i), \quad \mathbf{M}_{\tilde{G}}(\partial T')=\sum_i \mathbf{M}_{\tilde{G}}(\partial C_i)
    \]
and $C_i\in \mathbf{I}_{n-k}(E_c)$ is indecomposable for every 
$i$. Moreover, if $k=n-1$, meaning that $T'$ is $1$-dimensional, each of these components is induced by a Lipschitz curve.
Recall that an integral current $C$ is \emph{indecomposable} if it cannot be written as $C=A+B$ where $A,B$ are non-zero integral currents and 
\[
\mathbf{M}(C)=\mathbf{M}(A)+\mathbf{M}(B), \quad \mathbf{M}(\partial C)=\mathbf{M}(\partial A)+\mathbf{M}(\partial B). 
\]

Recall that $\partial S_c$ is the current induced by $\partial (N_2[c])$, which is an embedded sphere of dimension $n-k-1$. Using the constancy theorem for integral currents, we therefore have two possible cases. 

\textbf{Case 1.} One of the components $C_i$ satisfies $\partial C_i =\partial S_c$. In this case, minimality of $S_c$ implies
\[
\mathbf{M}_{\tilde{G}}(T')\geq \mathbf{M}_{\tilde{G}}(C_i)\geq \mathbf{M}_{\tilde{G}}(S_c). 
\]

\textbf{Case 2.} There exists a component $C_i$ such that $\mathrm{spt}(\partial C_i)$ intersects non-trivially both $\mathrm{spt}(\partial S_c)$ and $\partial (\mathcal{V}_1[c])$. In this case, we must separately handle the cases $k=n-1$ and $k<n-1$. 

First, assume $k=n-1$. In this case, $N_2[c]$ is a geodesic segment in $E_c$. Its length with respect to $G$ is exactly $2\varepsilon_2$. From (\ref{eq:G_tilde_bounds}), its length with respect to $\tilde{G}_c$ satisfies
\[
\mathbf{M}_{\tilde{G}}(S_c)\leq 8\varepsilon_2.
\]
Recall that $C_i$ is induced by some Lipschitz curve. From Corollary \ref{cor:V1[c]_radius_lower_bound}, this curve connects a point at distance at least $c_1\varepsilon_1$ from $c$, to a point at distance at most $8\varepsilon_2$ from $c$. Thus its length satisfies
\[
\mathbf{M}_{\tilde{G}}(C_i)\geq c_1\varepsilon_1-8\varepsilon_2.
\]
By letting $\varepsilon_2<\frac{1}{16}c_1\varepsilon_1$ we obtain the desired inequality
\[
\mathbf{M}_{\tilde{G}}(T')\geq \mathbf{M}_{\tilde{G}}(C_i)>\mathbf{M}_{\tilde{G}}(S_c). 
\]

Now consider the case $k<n-1$. By letting $\varepsilon_2<\frac{1}{16}c_1\varepsilon_1$ again, we have 
    \[
    d_{\tilde{G}_c}(x,c)\leq \frac{1}{4}c_1\varepsilon_1 \quad \
    \forall x\in \mathrm{spt}(\partial S_c).
    \]
From Corollary \ref{cor:V1[c]_radius_lower_bound}, 
    \[
    d_{\tilde{G}_c}(x,c)\geq c_1\varepsilon_1 \quad \
    \forall x\in \partial (\mathcal{V}_1[c]).
    \] 
Since $C_i$ is indecomposable, there exists $x\in \mathrm{spt}(C_i)\subseteq \mathrm{spt}(T')$ such that $$d_{\tilde{G}_c}(x,c)\in \left[\frac{1}{2}c_1\varepsilon_1, \frac{3}{4}c_1\varepsilon_1\right].$$ In particular, $B_{\tilde{G}_c}(x,\frac{1}{4}c_1\varepsilon_1)$ does not intersect $\mathrm{spt}(\partial T')$. 

We now have all the necessary ingredients to apply the monotonicity argument of Ambrosio–Kirchheim \cite[Proof of (10.10)]{ambrosio2000currents}. Indeed, $T'$ is either mass-minimizing or almost minimizing in the sense of Ekeland's principle. Moreover, since $\ell:= n-k-1\geq 1$, Corollary \ref{cor:V1[c]_isoperimetric} provides an isoperimetric inequality in $(\mathcal{V}_1[c],\tilde{G}_c)$. Overall, we conclude
\[
\left\| T' \right\|\left( B_{\tilde{G}_c}\left(x,\frac{1}{4}c_1\varepsilon_1\right) \right) \geq \frac{(3\gamma_\ell)^{-\ell} }{(\ell+1)^{\ell+1}}\left( \frac{1}{4}c_1\varepsilon_1\right)^{\ell+1}.
\]
On the other hand, Corollary \ref{cor:V1[c]_volume_bound} gives $\mathbf{M}_{\tilde{G}}(S_c) \leq \omega \varepsilon_2^{\ell+1}$.
Therefore, by choosing $\varepsilon_2$ sufficiently small (as a function of $\varepsilon_1,c_1,\omega,\gamma_\ell$), we get the desired inequality
\[
\mathbf{M}_{\tilde{G}}(T')>\mathbf{M}_{\tilde{G}}(S_c). 
\]

Finally, consider the equality case $\mathbf{M}_{\tilde{G}}(T_c)=\mathbf{M}_{\tilde{G}}(S_c)$. In this case we have
\[
\mathbf{M}_{\tilde{G}}(T_c)= \mathbf{M}_{\tilde{G}}(T')= \mathbf{M}_{\tilde{G}}(S_c).
\]
The first equality implies $T_c=T'$ by definition of $T'$. The second equality rules out Case 2 above, so the decomposition $T'=\sum_i C_i$ must have a component $C_i$ with $\partial C_i=\partial S_c$. From mass-minimality of $S_c$, we get
\[
\mathbf{M}_{\tilde{G}}(S_c)\leq \mathbf{M}_{\tilde{G}}(C_i)\leq \mathbf{M}_{\tilde{G}}(T')=\mathbf{M}_{\tilde{G}}(S_c).
\]
We see that both inequalities are actually equalities. Since $S_c$ is strictly minimizing, it follows that $C_i=S_c$ and that $C_i$ is the only component of $T'$. In conclusion, $T'=S_c$ as desired.  
\end{proof}

\section{Proof of the main theorem}\label{sec:proof_of_main_thm}

In this section we complete the proof of Theorem \ref{thm:main_theorem}.

Let $(\mathbb{D}^n,g)$ be a simple manifold. Let $\Sigma \subseteq \mathrm{Int}(\mathbb{D}^n)$ be a connected,
orientable, compact submanifold of dimension $0\leq k<n$. Let $\varepsilon=\varepsilon_2$ be the constant provided by
Theorem \ref{thm:global_minimality_N2}, and let $N\subseteq N_{\varepsilon}(\Sigma)$ be a compact smooth domain. We need to prove that $N$ is a strict orientable minimal filling and is boundary rigid. 

Our first step is the following proposition, showing that it suffices to prove strict orientable filling minimality of $N$.

\begin{proposition}\label{prop:fillimg_minimality_implies_boundary_rigidity}
    Let $(\mathbb{D}^n,g)$ be a simple manifold and let $N\subseteq \mathrm{Int}(\mathbb{D}^n)$ be a compact smooth domain. Assume that $N$ is a strict orientable minimal filling. Then $N$ is boundary rigid.
\end{proposition}

\begin{proof}
   Assume that $N$ is a strict orientable minimal filling. Denote $h=g|_N$, and let $(\tilde{N},\tilde{h})$ be a compact Riemannian manifold satisfying $\partial \tilde{N} = \partial N$ and 
    \[
    d_{\tilde{h}}(x,y)= d_h(x,y) \qquad \forall x,y\in\partial N. 
    \]
    We need to prove that $(\tilde{N},\tilde{h})$ is isometric to $(N,h)$ via a boundary-preserving isometry. 
    
    First, we prove that the two manifolds have the same volume. If $N$ is simple, this follows immediately from Santal\'{o}'s formula. However, $N$ need not be simple, because its boundary may not be convex. Instead, it is easy to check that $(N,g)$ satisfies the \emph{strong geodesic minimizing} (SGM) condition introduced by Croke \cite{Croke1991}. Then \cite[Lemma 5.1]{Croke1991} implies the desired equality $\mathrm{vol}_{\tilde{h}}(\tilde{N})=\mathrm{vol}_h(N).$
    
    Second, we prove that $\tilde{N}$ is orientable. We use \cite[Remark 5.2] {Croke1991}, which applies in the case of subdomains of simple manifolds, to deduce that $\tilde{N}$ is homeomorphic to $N$. But $N$ is orientable, as a subdomain of $\mathbb{D}^n$. Therefore $\tilde{N}$ is also orientable. 
     
    In conclusion, $(\tilde{N},\tilde{h})$ is a compact orientable manifold with the same boundary distance function and the same volume as $(N,h)$. Strict orientable filling minimality of $(N,h)$ implies that $(\tilde{N},\tilde{h})$ and $(N,h)$ are isometric via a boundary-preserving isometry, thus completing the proof. 
\end{proof}

We now prove that $N$ is a strict orientable minimal filling. 
Let $(\tilde{N},\tilde{h})$ be a compact, orientable Riemannian manifold, satisfying $\partial\tilde{N}=\partial N$ and
\begin{equation}\label{eq:boundary_distance_assumption}
    d_{\tilde{h}}(x,y)\geq d_h(x,y)\qquad \forall x,y\in \partial N.
\end{equation}
We need to prove
\begin{equation}\label{eq:vol(N)_inequality}
    \mathrm{vol}_{\tilde{h}}(\tilde{N})\geq \mathrm{vol}_h(N),
\end{equation}
with equality if and only if $(\tilde{N},\tilde{h})$ is isometric to $(N,h)$ via a boundary-preserving isometry. 

We begin by recalling the following setup:
\begin{itemize}
    \item Let $\Phi:N_\varepsilon(\Sigma)\rightarrow \mathcal{L}$ be the special embedding from Definition \ref{def:constructing_special_embedding}. 
    \item Let $G$ be the special Riemannian metric from Definition \ref{def:constructing_special_metric}, defined on an open neighborhood $\mathcal{U}$ of $\Phi(N_{\varepsilon}(\Sigma))$.
    \item From Theorem \ref{thm:global_minimality_N2}, there exists a closed domain $\mathcal{V}_1\subseteq \mathcal{U}$ containing $\Phi(N_{\varepsilon}(\Sigma))$ such that the induced integral current $\llbracket \Phi(N_{\varepsilon}(\Sigma)) \rrbracket$ is strictly minimizing in $(\mathcal{V}_1,G)$ among all integral currents satisfying (\ref{eq:global_boundary_condition}).
\end{itemize}

Next, we construct a map $\tilde{\Phi}:\tilde{N}\rightarrow \mathcal{L}=L^2(\mathbb{S}^{n-1})$ by specifying its coordinate functions $\tilde{\Phi}_s:\tilde{N}\rightarrow \mathbb{R}$ for $s\in \mathbb{S}^{n-1}$
as follows:
\[
\tilde{\Phi}_s(x):=\inf_{y\in \partial \tilde{N}}\left( \Phi_s(y)+d_{\tilde{h}}(x,y) \right)
.
\]

\begin{lemma}\label{tilde_Phi_properties}
    The map $\tilde{\Phi}:\tilde{N}\rightarrow \mathcal{L}$ satisfies the following properties:
    \begin{enumerate}
        \item $\Phi\big|_{\partial N}=\tilde{\Phi}\big|_{\partial \tilde{N}}$. 
        \item $\tilde{\Phi}_s:(\tilde{N},\tilde{h})\rightarrow \mathbb{R}$ is $1$-Lipschitz for every $s\in \mathbb{S}^{n-1}$. 
        \item $\tilde{\Phi}$ is Fr\'{e}chet differentiable at almost every $x\in \tilde{N}$. 
    \end{enumerate}
\end{lemma}

\begin{proof}
For part 1, fix $s\in \mathbb{S}^{n-1}$ and $x\in \partial \tilde{N}=\partial N$. By taking $y=x$ we get $\tilde{\Phi}_s(x)\leq \Phi_s(x)$. In the other direction, note that for every $y\in \partial N$,
\[
 \Phi_s(x)\leq \Phi_s(y)+d_h(x,y)\leq \Phi_s(y)+d_{\tilde{h}}(x,y).
\]
Here we use the fact that $\Phi_s$ is $1$-Lipschitz with respect to $h$ and the key assumption (\ref{eq:boundary_distance_assumption}).

For part 2, note that every $\tilde{\Phi}_s$ is defined as an infimum over a family of $1$-Lipschitz functions, and therefore it is itself $1$-Lipschitz. 

For part 3, note that $\tilde{\Phi}$ is $1$-Lipschitz as a map into the Hilbert space $\mathcal{L}$, and recall that Lipschitz maps from a finite-dimensional manifolds into Hilbert spaces are Fr\'{e}chet differentiable almost everywhere (see Corollary \ref{cor:Lipschitz_differentiability}).
\end{proof}

Now, we would ideally like to compare the volumes of $\Phi(N)$ and $\tilde{\Phi}(\tilde{N})$. However, $\tilde{\Phi}(\tilde{N})$ need not be contained in $\mathcal{V}_1$, or even in $\mathcal{U}$, so such a comparison may not be possible with respect to $G$. As explained in Section \ref{sec:global_minimality}, the solution is to compare the volumes of $\Phi(N)$ and $\tilde{\Phi}(\tilde{N})\cap \mathcal{V}_1$. 

Formally, let 
\[
\tilde{V}_1:=\tilde\Phi^{-1}(\mathcal V_1)\subseteq \tilde{N},
\qquad
\tilde U:=\tilde\Phi^{-1}(\mathcal U)\subseteq \tilde{N}.
\]
Since $\mathcal{V}_1$ is closed and $\mathcal{U}$ is open, $\tilde{V}_1$ is closed and $\tilde{U}$ is open in $\tilde{N}$. We work with $\tilde{U}$ in the following lemma, since its openness allows us to differentiate $\tilde{\Phi}$. 

\begin{lemma}\label{lem:volume_non-increasing}
    Consider the restriction of $\tilde{\Phi}$ to $\tilde{U}$ as a map between Riemannian manifolds:
    \[
    \tilde\Phi \big|_{\tilde{U}}:(\tilde U,\tilde h|_{\tilde{U}})\rightarrow(\mathcal U,G).
    \]
    For almost every $x\in \tilde{U}$, the Jacobian of $\tilde{\Phi}$ satisfies $J_x^n(\tilde{\Phi})\leq 1$, and equality holds if and only if $D_x\tilde{\Phi}$ is a linear isometry onto its image. In particular, $\tilde{\Phi}$ is volume non-increasing.
\end{lemma}

\begin{proof}
    From Lemma \ref{tilde_Phi_properties},  $\tilde{\Phi}$ is Fr\'{e}chet differentiable at almost every $x\in \tilde{N}$. Fix such a point $x$ and consider the differential as a map between Hilbert spaces:
    \[
       D_x\tilde{\Phi}:(T_x\tilde{N},h_x)\rightarrow (\mathcal{L},G_{\Phi(x)}) 
    \]
    where we identified $T_x\mathcal{U} \cong \mathcal{L}$. Fix an orthonormal basis $e_1,\dots,e_n\in T_x\tilde{N}$
    and let
    \[
    f_i=D_x\tilde{\Phi}[e_i]\in \mathcal{L} \quad \text{for every}\quad 1\leq i\leq n.
    \]
    By definition, $J_x\tilde{\Phi}=\sqrt{\det(A)}$ where $A=\left( G_{\Phi(x)}(f_i,f_j) \right)_{i,j}$.

    From the AM-GM inequality,
    \[
    \det A\leq \left(\frac{1}{n}\mathrm{trace}(A) \right)^{n}.
    \]
    Therefore, to prove $\det(A)\leq 1$, it suffices to show that $\mathrm{trace}(A)\leq n$. By definition,
    \[
    \mathrm{trace}(A)=\sum_{i=1}^n G_{\tilde{\Phi}(x)}(f_i,f_i)=n\int_{\mathbb{S}^{n-1}}\left(\sum_{i=1}^n f_i(s)^2 \right) d\mu_{x}(s)
    \]
    where $\mu_x$ is a probability measure on $\mathbb{S}^{n-1}$.

    From Lemma \ref{tilde_Phi_properties} we know that for almost every $s\in \mathbb{S}^{n-1}$, the linear functional $D_x\tilde{\Phi}_s:T_x\tilde{N}\rightarrow \mathbb{R}$ has $\|D_x\tilde{\Phi}_s\|\leq 1$. Therefore
    \[
    \sum_{i=1}^n f_i(s)^2=\sum_{i=1}^n (D_x\tilde{\Phi}_s[e_i])^2=\|D_x\tilde{\Phi}_s\|^2\leq 1.
    \]
   This proves the desired inequality $\mathrm{trace}(A)\leq n$. 

   Finally, consider the equality case $J_x^n(\tilde{\Phi})=1$. Equality in the AM-GM inequality implies that $A$ is the identity matrix. This proves that $D_x\tilde{\Phi}$ is a linear isometry onto its image.
\end{proof}

We are now ready to prove the desired inequality (\ref{eq:vol(N)_inequality}). First, applying Lemma \ref{lem:volume_non-increasing} with $\tilde{V_1}\subseteq \tilde{U}$ gives
\begin{equation}\label{eq:final_inequalities1}
    \mathrm{vol}_{\tilde{h}}(\tilde{N})\geq\mathrm{vol}_{\tilde{h}}(\tilde{V}_1)\geq \int_{\tilde{V}_1}(J_x^n\tilde{\Phi})d\mathrm{vol}_{\tilde{h}}(x).
\end{equation}
Second, we show the right hand side of (\ref{eq:final_inequalities1}) is bounded below by $\mathrm{vol}_G(\Phi(N))$. To this end, consider the induced current $S=\llbracket \Phi(N) \rrbracket$. Since it is a restriction of $\llbracket \Phi(N_{\varepsilon}(\Sigma)) \rrbracket$, the same argument as in 
Lemma \ref{lem:mass_minimizing} shows that $S$ is strictly minimizing in $(\mathcal{V}_1,G)$ among all integral currents $T$ satisfying
\[
\partial T=\partial S+Q,\quad \mathrm{spt}(Q)\subseteq \partial \mathcal{V}_1.
\]
Define 
\[
T:=\tilde{\Phi}_{\sharp}\llbracket \tilde{V}_1 \rrbracket =\tilde{\Phi}_{\sharp}\llbracket \tilde{N} \rrbracket \llcorner \mathcal{V}_1,
\]
where the induced currents are defined with respect to the assumed orientation on $\tilde{N}$. Since $\Phi$ and $\tilde{\Phi}$ agree on $\partial\tilde{N}=\partial N$, 
this current satisfies the above boundary condition. From minimality of $S$ we have
\begin{equation}\label{eq:final_inequalities2}
  \int_{\tilde{V}_1}(J_x^n\tilde{\Phi})d\mathrm{vol}_{\tilde{h}}(x)\geq \mathbf{M}_G(T)\geq \mathbf{M}_G(S)=\mathrm{vol}_G(\Phi(N)).  
\end{equation}
 (In fact, strictly speaking, $T$ may fail to be an integral current, since the restriction 
to $\mathcal{V}_1$ may introduce a boundary component of infinite mass. 
To overcome this technical issue, we can use a standard slicing argument: 
the restriction of $T$ to almost every slightly smaller tubular neighborhood is an integral current. Then, the same minimality argument applies with those restrictions, and since restriction does not increase mass, the above inequalities remain valid for $T$.) 

Third, recall that $\Phi:(N,h)\rightarrow (\mathcal{U
},G)$ is an isometric embedding (Corollary \ref{cor:minimal_embedding}). Therefore 
\begin{equation}\label{eq:final_inequalities3}
  \mathrm{vol}_G(\Phi(N))=\mathrm{vol}_h(N).  
\end{equation}
Putting (\ref{eq:final_inequalities1}), (\ref{eq:final_inequalities2}) and (\ref{eq:final_inequalities3}) together, we conclude the desired inequality
\[
\mathrm{vol}_{\tilde{h}}(\tilde{N})\geq \mathrm{vol}_h(N).
\]

Finally, we assume $\mathrm{vol}_{\tilde{h}}(\tilde{N})= \mathrm{vol}_h(N)$ and show that $(\tilde{N},\tilde{h})$ is isometric to $(N,h)$ via a boundary-preserving isometry. The assumption implies that all the inequalities in
(\ref{eq:final_inequalities1}) and
(\ref{eq:final_inequalities2}) become equalities.
In particular,
\begin{itemize}
    \item The equality
    $\mathrm{vol}_{\tilde{h}}(\tilde{N})
    =\mathrm{vol}_{\tilde{h}}(\tilde{V}_1)$,
    along with the fact that $\tilde{V}_1$ is closed
    in $\tilde{N}$, implies $\tilde{V}_1=\tilde{N}$.
    In other words,
    $\tilde{\Phi}(\tilde{N})\subseteq\mathcal{V}_1$.

    \item The equality
    \[
        \int_{\tilde{N}} J_n\tilde{\Phi}\,
        d\mathrm{vol}_{\tilde{h}}
        =\mathrm{vol}_{\tilde{h}}(\tilde{N}),
    \]
    together with Lemma \ref{lem:volume_non-increasing},
    implies that $J_n\tilde{\Phi}=1$ almost everywhere
    in $\tilde{N}$, and hence that $D_x\tilde{\Phi}$
    is a linear isometry onto its image for almost
    every $x\in\tilde{N}$.

    \item The equality $\mathbf{M}_G(T)=\mathbf{M}_G(S)$,
    together with strict minimality of $S$, implies
    $T=S$. Moreover, equality in the mass estimate
    for the pushforward current $T$ implies that $\|T\|_G
        =\tilde{\Phi}_{\sharp}
        (d\mathrm{vol}_{\tilde{h}}).$
    Taking supports, we obtain
    \[
        \tilde{\Phi}(\tilde{N})
        =\mathrm{spt}(T)
        =\mathrm{spt}(S)
        =\Phi(N).
    \]
\end{itemize}
It now follows from \cite[Lemma 9.1]{Burago-Ivanov-2010}
that
\[
    \Phi^{-1}\circ\tilde{\Phi}:
    (\tilde{N},\tilde{h})\rightarrow (N,h)
\]
is a boundary-preserving isometry. This completes the proof of Theorem \ref{thm:main_theorem}.

\bibliography{bibliography} 
\bibliographystyle{plain}

\newpage

\appendix

\section{Background on Hilbert manifolds}\label{sec:Hilbert_manifolds}

In this Appendix, we review some basic definitions and results related to Hilbert manifolds. These results are used throughout the paper.

\subsection{Smooth Hilbert Manifolds}

Hilbert manifolds provide an infinite-dimensional generalization of smooth finite-dimensional manifolds, in which the model space is a Hilbert space rather than $\mathbb{R}^n$. Much of the theory of smooth finite-dimensional manifolds carries over to Hilbert manifolds without difficulties. One notable exception is the theory of volume forms and integration, where dimensionality plays an important role. For more details, see Lang's book on differential geometry \cite{Lang1999}.

We review the basic definitions. To define smooth Hilbert manifolds, we must first define smoothness of maps between Hilbert spaces. We base our definitions on the \emph{Fr\'{e}chet derivative}, defined in the more general context of Banach spaces.

\begin{definition}\label{def:Frechet_differential}
    Let $\mathcal{X},\mathcal{Y}$ be Banach spaces, $\mathcal{U}\subseteq \mathcal{X}$ an open set and $f:\mathcal{U} \rightarrow \mathcal{Y}$ a function. We say that $f$ is \emph{Fr\'{e}chet differentiable} at a point $x_0 \in \mathcal{U}$ if there exists a bounded linear map $D:\mathcal{X}\rightarrow \mathcal{Y}$ such that $$\lim_{x\rightarrow x_0} \frac{\left\|f(x)-f(x_0)-D(x-x_0)\right\|_{\mathcal{Y}}}{\left\| x-x_0 \right\|_{\mathcal{X}}}=0.$$
    In this case, $D$ is called the \emph{Fr\'{e}chet derivative} (or simply the \emph{derivative}, or the \emph{differential}) of $f$ at $x_0$, and denoted $D_{x_0}f$. 
\end{definition}

Given a vector $v\in \mathcal{X}$, we write $D_{x_0}f[v]$ for the evaluation of $D_{x_0}f$ at $v$. The square brackets help distinguish between evaluation at a vector and evaluation at a point.

\begin{remark}
Recall that a linear map between Banach spaces is bounded if and only if it continuous. It follows that if $f$ is differentiable at $x_0$ then it is also continuous at $x_0$. 
\end{remark}

Assume that $f:\mathcal{U}\rightarrow \mathcal{Y}$ is Fr\'{e}chet differentiable at every $x \in \mathcal{U}$. Then its derivative is a function $Df:\mathcal{U}\rightarrow \mathrm{Lin}(\mathcal{X},\mathcal{Y})$, where $\mathrm{Lin}(\mathcal{X},\mathcal{Y})$ is the space of bounded linear maps $\mathcal{X}\rightarrow \mathcal{Y}$. Recall that $\mathrm{Lin}(\mathcal{X},\mathcal{Y})$ admits the structure of a Banach space with the operator norm. This allows us to define higher-order derivatives and smoothness. 

\begin{definition}\label{def:Frechet_smooth}
    Let $\mathcal{X},\mathcal{Y}$ be Banach spaces, $\mathcal{U}\subseteq \mathcal{X}$ an open set and $f:\mathcal{U} \rightarrow \mathcal{Y}$ a function.
    \begin{itemize}
    \item We say that $f$ is $C^1$-smooth if its Fr\'{e}chet derivative $Df:\mathcal{U}\rightarrow\mathrm{Lin}(\mathcal{X},\mathcal{Y})$ exists and is continuous. 
    \item We say that $f$ is $C^{k}$-smooth (for $k\geq 1$) if its $k$-th order Fr\'{e}chet derivative $$D^kf=D(D^{k-1}f):\mathcal{U}\rightarrow \mathrm{Lin}(\mathcal{X},\mathrm{Lin} (\mathcal{X}, \dots , \mathrm{Lin}(\mathcal{X},\mathcal{Y})\dots))$$ exists and is continuous.  
    \item We say that $f$ is $C^{\infty}$-smooth if it is $C^k$-smooth for every $k\geq 1$. 
    \end{itemize}
\end{definition}

Note that the codomain of $D^kf$ can be identified with the space $\mathrm{Lin}^k(\mathcal{X};\mathcal{Y})$ of bounded $k$-linear maps $\mathcal{X}^k\rightarrow \mathcal{Y}$. 

We now define Hilbert manifolds in analogy to finite-dimensional manifolds. From now, by \emph{smooth} we always mean $C^{\infty}$-smooth. 

\begin{definition}\label{def:Hilbert_manifold}
Let $\mathcal{L}$ be a Hilbert space. A \emph{smooth $\mathcal{L}$-manifold} is a Hausdorff, second countable topological space $\mathcal{M}$ together with an atlas $\{(\varphi_\alpha, \mathcal{U}_\alpha)\}$ such that:
\begin{enumerate}
    \item Each $\mathcal{U}_\alpha \subset \mathcal{M}$ is open and $\bigcup_\alpha \mathcal{U}_\alpha = \mathcal{M}$.
    \item Each chart $\varphi_\alpha : \mathcal{U}_\alpha \to \varphi_\alpha(\mathcal{U}_\alpha) \subset \mathcal{L}$ is a homeomorphism onto an open subset of $\mathcal{L}$.
    \item For any overlapping charts $\mathcal{U}_\alpha \cap \mathcal{U}_\beta \neq \emptyset$, the transition maps
    \[
        \varphi_\beta \circ \varphi_\alpha^{-1} : \varphi_\alpha(\mathcal{U}_\alpha \cap \mathcal{U}_\beta) \to \varphi_\beta(\mathcal{U}_\alpha \cap \mathcal{U}_\beta)
    \]
    are smooth maps between open subsets of $\mathcal{L}$.
\end{enumerate}
We say that $\mathcal{M}$ is \emph{modeled on} $\mathcal{L}$ and that $\mathcal{L}$ is the \emph{model space} of $\mathcal{M}$. 
\end{definition}
 
 Many notions from the finite-dimensional theory extend to Hilbert manifolds. For example,
 \begin{itemize}
     \item Given a smooth $\mathcal{L}$-manifold $\mathcal{M}$, its \emph{tangent space} $T_x \mathcal{M}$ at each point $x\in \mathcal{M}$ is well-defined and is naturally a Hilbert space (isomorphic to $\mathcal{L}$). 
     \item Given two Hilbert manifolds $\mathcal{M},\mathcal{N}$ (possibly with different model spaces), a map $f:\mathcal{M}\rightarrow \mathcal{N}$ is \emph{smooth} if for every chart $(\varphi, \mathcal{U})$ on $\mathcal{M}$ and every chart $(\psi, \mathcal{V})$ on $\mathcal{N}$, the composition $\psi\circ f\circ\varphi^{-1}$ is a smooth map between open subsets of Hilbert spaces. In this case, the \emph{differential} of $f$ at $x\in \mathcal{M}$ is a bounded linear map $D_x f:T_x\mathcal{M}\rightarrow T_{f(x)}\mathcal{N}$. 
     \item A smooth map $f:\mathcal{M}\rightarrow \mathcal{N}$ is called an \emph{immersion} if its differential $D_x f$ is injective for all $x\in \mathcal{M}$, a \emph{submersion} if $D_x f$ is surjective for all $x\in \mathcal{M}$, and a \emph{diffeomorphism} if it is a bijection with a smooth inverse.
    
 \end{itemize}

Next, we generalize the notion of manifolds with boundary.

\begin{definition}
    Let $\mathcal{L}$ be a Hilbert space. A \emph{half-space} in $\mathcal{L}$ is a subset of the form $\mathcal{L}^+=\left\{x\in \mathcal{L}:\alpha(x)\geq 0 \right\}$ where $\alpha:\mathcal{L}\rightarrow\mathbb{R}$ is a continuous linear map.
\end{definition}
\begin{definition}
    Let $\mathcal{X}^+,\mathcal{Y}^+$ be half-spaces in Hilbert spaces $\mathcal{X}$ and $\mathcal{Y}$ respectively. Let $\mathcal{U}\subseteq \mathcal{X}^+$ and $\mathcal{V}\subseteq \mathcal{Y}^+$ be open sets. A map $f:\mathcal{U}\rightarrow \mathcal{V}$ is called \emph{smooth} if for every $x\in \mathcal{U}$ there exists an open neighborhood $\tilde{\mathcal{U}}$ of $x$ in $\mathcal{X}$, an open neighborhood $\tilde{\mathcal{V}}$ of $f(x)$ in $\mathcal{Y}$ and a smooth map $\tilde{f}:\tilde{\mathcal{U}}\rightarrow \mathcal{V}$ such that $$\left.\tilde{f}\right|_{\tilde{\mathcal{U}}\cap \mathcal{U}}=f.$$
\end{definition}

\begin{definition}
Let $\mathcal{L}$ be a Hilbert space. A \emph{smooth $\mathcal{L}$-manifold with boundary} is a Hausdorff, second countable topological space $\mathcal{M}$ together with an atlas $\{(\varphi_\alpha, \mathcal{U}_\alpha)\}$ such that:
\begin{enumerate}
    \item Each $\mathcal{U}_\alpha \subset \mathcal{M}$ is open and $\bigcup_\alpha \mathcal{U}_\alpha = \mathcal{M}$.
    \item Each chart map $\varphi_\alpha : \mathcal{U}_\alpha \to \varphi_\alpha(\mathcal{U}_\alpha) \subset \mathcal{L}$ is a homeomorphism onto an open subset of $\mathcal{L}$, \emph{or an open subset of a half-space $\mathcal{L}^+$}.
    \item For any overlapping charts $\mathcal{U}_\alpha \cap \mathcal{U}_\beta \neq \emptyset$, the transition maps
    \[
        \varphi_\beta \circ \varphi_\alpha^{-1} : \varphi_\alpha(\mathcal{U}_\alpha \cap \mathcal{U}_\beta) \to \varphi_\beta(\mathcal{U}_\alpha \cap \mathcal{U}_\beta)
    \]
    are smooth maps between open subsets of $\mathcal{L}$ or half-spaces of $\mathcal{L}$.
\end{enumerate}  
\end{definition}

The notions of tangent space, differential, immersion, submersion and diffeomorphism all naturally generalize to Hilbert manifolds with boundary. 

Finally, we mention one more useful result: an infinite-dimensional generalization of the Inverse Mapping Theorem (see \cite[Chapter I, Theorem 5.2]{Lang1999}). 

 \begin{theorem}[Inverse Mapping Theorem for Hilbert manifolds]
    Let $\mathcal{M},\mathcal{N}$ be two Hilbert manifolds and let $f:\mathcal{M}\rightarrow \mathcal{N}$ be a smooth map. Assume that for some point $x_0\in \mathcal{M}$, the differential $D_{x_0}f :T_{x_0}\mathcal{M}\rightarrow T_{f(x_0)}\mathcal{N}$ is a bijection. Then $f$ is a local diffeomorphism near $x_0$.
 \end{theorem}

\subsection{Embeddings into $\mathcal{L}$}

Fix a Hilbert space $\mathcal{L}$ and let $N$ be a finite-dimensional smooth manifold (possibly with boundary).

\begin{definition}
   A smooth map $\Phi:N\rightarrow \mathcal{L}$ is called a \emph{smooth embedding} if $\Phi$ is an immersion and a homeomorphism onto its image. 
\end{definition}

Given a smooth embedding $\Phi$, the differential $D_x\Phi :T_x N\rightarrow T_{\Phi(x)}\mathcal{L}$ at each point $x\in N$ is an injective linear map. We call its image the \emph{tangent space to $\Phi$ at $x$} and denote it $T_x \Phi$. Since there is a natural identification $T_{\Phi(x)}\mathcal{L}\cong \mathcal{L}$, we can think of $T_x\Phi$ as a finite-dimensional subspace of $\mathcal{L}$ (of the same dimension as $N$).

\begin{remark}\label{rem:coordinate_functions}
In Section \ref{sec:minimal_embedding}, we study embeddings of simple manifolds into the Hilbert space $\mathcal{L}=L^2(\mathbb{S}^{n-1})$. This is the space of (equivalence classes of)
square-integrable functions $f:\mathbb{S}^{n-1}\rightarrow \mathbb{R}$, equipped with the normalized $L^2$-metric
$$\left\langle f _1, f_2\right \rangle _{\mathcal{L}}= \int _S f_1 (s)f_2 (s) d\mathrm{vol}_S(s).$$
Here $S=\mathbb{S}^{n-1}$ and $d\mathrm{vol}_S$ is the standard probability measure on $S$. 

One way to construct smooth maps into this Hilbert space is through a family of \emph{coordinate functions}. Formally, let $\left\{ \Phi_s : N\rightarrow \mathbb{R}\right\}_{s\in S}$ be a family of functions such that the map $N\times S\rightarrow \mathbb{R}$ given by $(x,s)\mapsto \Phi_s(x)$ is smooth. Define $\Phi:N\rightarrow \mathcal{L}$ by $$\Phi(x)(s)=\Phi_s(x)\qquad\forall x\in N, s\in S.$$ More precisely, $\Phi(x)$ is the equivalence class of the map $s\mapsto \Phi_s(x)$ in $L^2(S)$. 

First, note that $\Phi$ is well-defined. Indeed, since $S$ is compact and the map $s\mapsto \Phi_s(x)$ is continuous, it follows that $\Phi(x)$ is bounded, and in particular $\Phi(x)\in L^2(S)$. Second, note that $\Phi$ is differentiable (in the Fr\'{e}chet sense) at every $x\in N$, with the differential $D_x\Phi : T_x N\rightarrow \mathcal{L}$ given by 
\begin{equation} \label{eq:D_x Phi}
    D_x\Phi[v](s)=D_x\Phi_{s}[v]\qquad \forall v\in T_xN, \;s\in S.
\end{equation}
This follows directly from the definitions and from compactness of $S$. By iterating, it follows that $\Phi : N\rightarrow\mathcal{L}$ is smooth (in the Fr\'{e}chet sense).
\end{remark}

\subsection{Tubular neighborhoods}
A useful property of smooth embeddings is the existence of \emph{tubular neighborhoods}. Let us recall the relevant definitions. We continue to let $\mathcal{L}$ denote a Hilbert space and $N$ a finite-dimensional smooth manifold. 

\begin{definition}\label{def:normal bundle}
    Let $\Phi:N\rightarrow \mathcal{L}$ be a smooth embedding. For every $x\in N$ let $\nu_x\Phi$ be the orthogonal complement of $T_x\Phi$ in $\mathcal{L}$ (with respect to $\left\langle \cdot,\cdot\right\rangle_{\mathcal{L}}$). We call $\nu_x\Phi$ the \emph{normal space to $\Phi$ at $x$}. The disjoint union of all normal spaces to $\Phi$ forms the \emph{normal bundle} $\nu\Phi=\left\{  (x,v): x\in N, v\in \nu_x\Phi\right\}.$
\end{definition}
The normal bundle is naturally a smooth Hilbert manifold, with $\mathcal{L}$ as its model space. The map $\pi: \nu\Phi \rightarrow N$ defined by $\pi(x,v)= x$ is called the \emph{canonical projection}, and it is a smooth submersion. The map $E:\nu\Phi \rightarrow \mathcal{L}$ defined by $E(x,v)=\Phi(x)+v$ is the \emph{exponential map}. It is smooth, but generally not a diffeomorphism. 

\begin{definition}\label{def:delta-tube}
   Given a positive-valued function $\delta:N\rightarrow (0,\infty)$, the \emph{open $\delta$-tube} in the normal bundle is $$\nu_{<\delta}\Phi = \left\{  (x,v)\in \nu\Phi : \left\|v \right\|_{\mathcal{L}}<\delta(x) \right\}.$$
    A \emph{tubular neighborhood} of $\Phi$ is a subset $\mathcal{U}\subseteq\mathcal{L}$ that is the diffeomorphic image under $E$ of some open $\delta$-tube. 
\end{definition}

Note that a tubular neighborhood of $\Phi$ must contain $\Phi(N)$. 

\begin{theorem}[Tubular Neighborhood Theorem]\label{thm:tubular_neighborhood}
    Let $\Phi:N\rightarrow \mathcal{L}$ be a smooth embedding. Then $\Phi$ admits a tubular neighborhood. Furthermore, if $N$ is compact, the radius function $\delta$ can be taken to be a positive constant. 
\end{theorem}

The result follows from \cite[Chapter IV, Theorem 5.1]{Lang1999}, together with \cite[Chapter II, Corollary 3.4]{Lang1999} (which ensures that the Hilbert space $\mathcal{L}$ admits a partition of unity).

\subsection{Riemannian Hilbert domains}\label{subsec:Riemannian_Hilbert_domains}

In this subsection, we define smooth Riemannian metrics on domains in Hilbert spaces. We begin with some preliminary definitions (see \cite[Chapter VII, Section 1]{Lang1999}).

\begin{definition}\label{def:positive_symmetric_bilinear_forms}
Let $\mathrm{Sym}^2(\mathcal{L})$ denote the space of bounded, symmetric bilinear forms $\mathcal{L}\times\mathcal{L}\rightarrow\mathbb{R}$. This is a Banach space with respect to the operator norm.
A bilinear form $g\in \mathrm{Sym}^2(\mathcal{L})$ is called \emph{positive definite} if there exists $c>0$ such that 
\[
g(v,v)\geq c\|v\|^2_{\mathcal{L}} \qquad \forall v\in \mathcal{L}.
\]
\end{definition}

\begin{definition}\label{Smooth_Riem_Metric_Def}
    Let $\mathcal{U}\subseteq\mathcal{L}$ be an open subset. A \emph{smooth Riemannian metric} on $\mathcal{U}$ is a map $G:\mathcal{U}\rightarrow \mathrm{Sym}^2(\mathcal{L})$ such that:
    \begin{itemize}
        \item $G$ is smooth (in the Fr\'{e}chet sense).
        \item $G(x)$ is positive definite for every $x\in \mathcal{U}$. 
    \end{itemize}
\end{definition}

\begin{definition}\label{def:Riemannian_Hilbert_domain}
    A \emph{Riemannian Hilbert domain} is a pair $(\mathcal{U},G)$, where $\mathcal{U}$ is an open subset of a Hilbert space and $G$ is a smooth Riemannian metric on $\mathcal{U}$. 
\end{definition}

We often use the standard notation $G_{x}=G(x)$. 

Many notions from finite-dimensional differential geometry extend to Riemannian Hilbert domains. These  include distances, geodesics, the exponential map, the Levi-Civita connection and the curvature tensor (see \cite{Lang1999}). In the next subsection we define minimal submanifolds, which play a central role in this paper.

\subsection{Finite-dimensional submanifolds in $\mathcal{L}$}\label{subsec:minimal_embedding_into_Hilbert}

Fix a Riemannian Hilbert domain $(\mathcal{U},G)$ with $\mathcal{U}\subseteq \mathcal{L}$ and a smooth embedding $\Phi:N\rightarrow \mathcal{U}$ of an $n$-dimensional smooth manifold $N$. We define the second fundamental form and the mean curvature vector of $\Phi(N)$. The definitions are entirely analogous to those in the finite-dimensional case, but we repeat them here for completeness. 

We begin with the second fundamental form. Let $\nabla^G$ denote the Levi-Civita connection of the Riemannian Hilbert domain $(\mathcal{U},G)$. Fix a point $x\in \Phi(N)$. For every tangent vector $v\in T_x \Phi(N)$, let $v^\perp$ denote the $G$-orthogonal projection of $v$ into the $G$-orthogonal complement $(T_x\Phi(N))^{\perp}\subseteq T_x \mathcal{U}$.
\begin{definition}\label{def:second_fundamental_form}
    The \emph{second fundamental form} of $\Phi(N)$ at $x$ is the symmetric bilinear map
    \[
    \mathrm{II}_x:T_x\Phi(N) \times T_x \Phi(N)\rightarrow (T_x\Phi(N))^\perp
    \]
    given by
    \[
    \mathrm{II}_x(X,Y)=\bigl( \nabla^G_{\tilde{X}}\tilde{Y} \bigr)^\perp_x,
    \]
    where $\tilde{X},\tilde{Y}$ are any smooth tangent vector fields on $\Phi(N)$ with $\tilde{X}(x)=X$ and $\tilde{Y}(x)=Y$. 
\end{definition}
As in the finite-dimensional case, it can be shown that this definition does not depend on the extensions $\tilde{X},\tilde{Y}$.

\begin{definition}
    The \emph{mean curvature vector} of $\Phi(N)$ at $x$, which we denote $H_x$, is the trace of the quadratic form $X\mapsto \mathrm{II}_x (X,X)$, taken with respect to the inner product $G\big|_{T_x\Phi(N)}$.
\end{definition}

The importance of the mean curvature vector comes from its role in the first variation formula for the volume. A \emph{smooth variation} of $\Phi$ is a smooth map $F:N\times (-\varepsilon,\varepsilon)\rightarrow \mathcal{U}$ such that
\begin{itemize}
    \item $\Phi_t :=F(\cdot,t):N\rightarrow\mathcal{U}$ is a smooth embedding for every $t\in (-\varepsilon,\varepsilon)$.
    \item $\Phi_0 = \Phi$.
\end{itemize}
Note that if $N$ is compact then the first property is automatically true for $\varepsilon>0$ sufficiently small. Define the \emph{variation vector field} $V$ by
\[
V_x= \left.\frac{d}{dt}\right|_{t=0} \Phi_t(\Phi^{-1}(x))\in T_{x}\mathcal{U} \quad \forall x \in \Phi(N).
\]
If $N$ has boundary, we say that the variation \emph{fixes the boundary} if $$\Phi_t\big|_{\partial N}=\Phi_0\big|_{\partial N}\quad \forall t\in (-\varepsilon,\varepsilon).$$
We say that the variation is \emph{normal} if $V_x\perp T_x\Phi(N)$ for every $x\in \Phi(N)$.

\begin{proposition}[First variation formula]
    Let $\left\{\Phi_t\right\} _{t\in (-\varepsilon,\varepsilon)}$ be a smooth variation of $\Phi$ fixing $\partial N$. Let $V$ be the variation vector field. Then
    \[
    \left.\frac{d}{dt}\right|_{t=0} \mathrm{vol}_G(\Phi_t(N))=-\int_{\Phi(N)}G_x(H_x,V_{x}) d\mathrm{vol}_{\Phi(N)}(x).  
    \]
    Here $\mathrm{vol}_{\Phi(N)}$ is the volume form on $\Phi(N)$ induced by $G$. 
\end{proposition}

For a proof of the formula, see for example \cite[Page 4]{Li2012}. The proof is given in the classical context of finite-dimensional geometry, but carries over verbatim to the Riemannian Hilbert setting.  

\begin{definition}\label{def:minimal_embedding}
    The embedding $\Phi:N\rightarrow \mathcal{U}$ is called \emph{minimal} if $H_x=0$ for every $x\in \Phi(N)$. In this case, we say that $\Phi(N)$ is a \emph{minimal submanifold} of $(\mathcal{U},G)$. 
\end{definition}

\begin{remark}\label{rem:equivalent_def_minimal_embedding}
From the first variation formula, it follows that $\Phi$ is minimal if and only if $\Phi(N)$ is a \emph{critical point} of the volume functional with respect to variations fixing its boundary. That is, 
\[
\left.\frac{d}{dt}\right|_{t=0} \mathrm{vol}_G(\Phi_t(N))=0
\]
for every smooth variation $\left\{ \Phi_t \right\}_{t\in (-\varepsilon,\varepsilon)}$ fixing $\partial N$. Moreover, it suffices to consider only the normal variations. 
\end{remark}

\begin{remark}
In \cite[Section 3]{Burago-Ivanov-2013}, Burago and Ivanov take a different approach to the definition of minimal submanifolds in Riemannian Hilbert domains, relying on finite-dimensional extensions. For every vector $\nu \in (T_x\Phi(N))^\perp$, they define the mean curvature vector with respect to $\nu$ as
\[
H_{x,\nu}=G\big(\nabla_{\tilde X}\tilde{Y}, \nu\big)
\]
where $\nabla$ is the Levi-Civita connection on $F$, and $F$ is a finite-dimensional extension of $\Phi(N)$ such that $\nu \in T_xF$. Then, they define a minimal embedding as an embedding satisfying $H_{x,\nu}=0$ for every $x\in \Phi(N)$ and $\nu\in (T_x\Phi(N))^\perp$. 

We note here that this definition is equivalent to Definition \ref{def:minimal_embedding}. This immediately follows from the fact that $H_{x,\nu}=G(H_x,\nu)$ for every $x,\nu$, which can be easily verified from the definitions. 
\end{remark}

\section{Background on metric integral currents}\label{sec:GMT}

The classical theory of integral currents in finite-dimensional manifolds was originally developed by Federer and Fleming \cite{Federer-Fleming1960}. The theory has proved successful because integral currents combine several useful properties: they provide a mild generalization of smooth submanifolds, satisfy powerful compactness theorems, and admit strong regularity theory for volume minimizers \cite{Almgren2000, DeLellisSpadaro2014}. In this section, we review a generalization of this theory to complete metric spaces, developed by Ambrosio and Kirchheim \cite{ambrosio2000currents, Ambrosio-Kirchheim2000}. In particular, this framework applies to Riemannian Hilbert domains, which is relevant to Sections \ref{sec:slicing_method} and \ref{sec:global_minimality}. 

\subsection{Basic definitions}

Let $(E,d)$ be a complete metric space and let $n\geq0$. We define $\mathcal{D}^n(E)$ as the set of $(n+1)$-tuples $(f,\pi_1,\dots,\pi_n)$ of Lipschitz functions on $E\rightarrow \mathbb{R}$, with $f$ bounded. We think of the elements of $\mathcal{D}^n(E)$ as generalized differential $n$-forms, motivating the standard notation $fd\pi_1\wedge \dots\wedge d\pi_n$. The following definitions are taken from \cite{ambrosio2000currents}.

\begin{definition}\label{def:metric_currents}
    An \emph{$n$-dimensional metric current} in $(E,d)$ is a multilinear functional $T:\mathcal{D}^n(E)\rightarrow \mathbb{R}$ satisfying the following properties:
    \begin{enumerate}
        \item If $\pi_i^j\xrightarrow[j\rightarrow\infty]{} \pi_i$ pointwise for every $1\leq i\leq n$, and $\bigl\{\pi_i^j\bigr\}$ are uniformly Lipschitz, then 
        \[
        \lim_{j\rightarrow\infty}T(fd\pi_1^j\wedge \dots\wedge d\pi_n^j)=T(fd\pi_1\wedge \dots\wedge d\pi_n).
        \]
        \item If $\pi_i$ is constant on a Borel set $B_i$ for every $1\leq i\leq n$, and $f\equiv 0$ outside $\bigcup_{i=1}^n B_i$, then 
        \[
        T(fd\pi_1\wedge \dots\wedge d\pi_n)=0.
        \]
        \item There exists a finite Borel measure $\mu$ on $E$ such that
        \begin{equation}\label{eq:current_mass}
        \left| T(fd\pi_1\wedge \dots\wedge d\pi_n)\right|\leq \prod_{i=1}^n\mathrm{Lip}(\pi_i) \int _E |f| d\mu
        \end{equation}
        for all $fd\pi_1\wedge \dots\wedge d\pi_n\in \mathcal{D}^n(E)$. 
    \end{enumerate}
\end{definition}

We let $\mathbf{M}_n(E)$ denote the vector space of $n$-dimensional metric currents in $E$. We think of currents $T\in \mathbf{M}_n(E)$ as a flexible generalization of $n$-dimensional smooth submanifolds.

Given a current $T\in\mathbf{M}_n(E)$, its \emph{mass} is defined as the minimal Borel measure $\mu$ satisfying Inequality (\ref{eq:current_mass}); we denote it by $\|T\|$. The \emph{total mass} of $T$ is defined as $$\mathbf{M}(T):=\|T\|(E).$$
We think of the mass measure as representing $n$-dimensional volume density, and of the total mass as the $n$-dimensional volume of $T$.

The \emph{support} of $T$, denoted $\mathrm{spt}(T)$, is the support of the measure $\|T\|$ in the usual sense: 
\[
    \mathrm{spt}(T):=\left\{ x\in E: \|T\|(B(x,r))>0 \;\;\forall r>0 \right\}.
\]
The \emph{canonical set} of $T$, denoted $\mathrm{set}(T)$, is defined as the set of points with positive volume density:
\[
    \mathrm{set}(T):=\bigl\{ x\in E: \liminf_{r\rightarrow 0^+}\left(r^{-n}\|T\|(B(x,r))\right)>0 \bigr\}.
\]
In general, $\mathrm{set}(T)\subseteq \mathrm{spt}(T)$, but the inclusion may be strict. 

Given a Lipschitz map $\varphi:E\rightarrow E'$ into another complete metric space $E'$, the \emph{pushforward} of $T$ by $\varphi$ is the metric current in $E'$ given by 
\[
(\varphi_\sharp T)(f d\pi_1 \wedge \dots \wedge d\pi_n)=T((f\circ \varphi)d(\pi_1 \circ \varphi)\wedge \dots\wedge d(\pi_n\circ\varphi)).
\]
Given a Borel subset $A\subseteq E$, the \emph{restriction} of $T$ to $A$ is the metric current given by 
\[
(T\llcorner A)(f d\pi_1 \wedge \dots \wedge d\pi_n)= T((\mathbf{1}_Af)d\pi_1 \wedge \dots \wedge d\pi_n).
\]

Finally, we define the boundary of a metric current.

\begin{definition}\label{def:current_boundary}
    Let $T\in\mathbf{M}_n(E)$. The \emph{boundary} of $T$ is the multilinear functional $\partial T : \mathcal{D}^{n-1}(E)\rightarrow \mathbb{R}$ given by
    \[
    \partial T(f d\pi_1 \wedge \dots \wedge d\pi_{n-1})=T(1df\wedge d\pi _1 \wedge \dots \wedge d\pi_{n-1}).
    \]
\end{definition}

It can be shown that $\partial T$ satisfies conditions (1) and (2) from the definition of a metric current. However, it may fail to have finite mass. If $\partial T$ has finite mass, we say that $T$ is \emph{normal}. In other words, a current $T\in \mathbf{M}_n(E)$ is normal if and only if $\partial T\in\mathbf{M}_{n-1}(E)$. We use the notation $\mathbf{N}_n(E)$ for the space of normal currents in $E$.

It is easy to verify from the definitions that the pushforward by a Lipschitz map $\varphi$ commutes with the boundary operator: 
\[
\varphi_{\sharp}(\partial T)=\partial(\varphi_\sharp T).
\]

\subsection{Integral currents}

In this text, we focus on a special class of metric currents, called \emph{integral currents}. Integral currents are defined as integer-rectifiable currents which are also normal. Roughly speaking, an \emph{integer-rectifiable current} is obtained by pushing forward countably many elementary currents (see below) under Lipschitz maps. As explained in Section \ref{subsec:currents_in_Hilbert_manifolds}, integer-rectifiable currents admit a simple characterization in Riemannian Hilbert domains: they are precisely the currents obtained by integrating over countably rectifiable sets with integer multiplicities and orientations.

We begin by recalling the definition of elementary currents. Let $A\subseteq \mathbb{R}^n$ be a Borel set and let $\theta\in L^1(A,\mathbb{Z})$. The associated elementary current $\llbracket \theta \rrbracket$ is defined by 
\[
\llbracket \theta \rrbracket(f d\pi_1 \wedge \dots \wedge d\pi_n) = \int_A \theta fd\pi_1 \wedge \dots \wedge d\pi_n
\]
for every $f d\pi_1 \wedge \dots \wedge d\pi_n\in \mathcal{D}^n(\mathbb{R}^n)$.

Integer rectifiable currents and integral currents admit the following characterizations, which we will take as their definitions (see \cite[Theorem 4.5, Theorem 8.6]{ambrosio2000currents}). 

\begin{definition}
    An $n$-dimensional current $T$ in a complete metric space $E$ is \emph{integer-rectifiable} if and only if there exist countably many precompact Borel measurable sets $A_i\subseteq \mathbb{R}^n$, Lipschitz maps $\varphi_i : A_i\rightarrow E$ and $\theta_i \in L^1(A_i, \mathbb{N})$ such that the images $\varphi_i(A_i)$ are pairwise disjoint, and
    \[
        T=\sum_{i=1}^\infty(\varphi_i)_\sharp \llbracket \theta_i \rrbracket, \quad \|T\| = \sum_{i=1}^\infty\big\|(\varphi_i)_\sharp \llbracket \theta_i \rrbracket\big\|.
    \]
    The current $T$ is an \emph{integral current} if and only if it is integer-rectifiable and normal (meaning that $\mathbf{M}(\partial T)<\infty$).
\end{definition}

Here we adopt the convention $\mathbb{N}=\left\{ 1,2,3,\dots \right\}$, making the functions $\theta_i$ positive-valued. 

We use the notation $\mathcal{I}_n(E)$ for the space of $n$-dimensional integer-rectifiable currents and $\mathbf{I}_n(E)$ for the space of $n$-dimensional integral currents. In Section \ref{subsec:weak_flat_topologies} we will see two ways to topologize $\mathbf{I}_n(E)$. 

We also remark that, if $T$ is an integral current, then $\partial T$ is integer-rectifiable (see \cite[Theorem 8.6]{ambrosio2000currents}).

\subsection{Integral currents in Riemannian Hilbert domains}\label{subsec:currents_in_Hilbert_manifolds} 

We review the relevant material on integral currents in Riemannian Hilbert domains, which follows from the corresponding theory for Banach spaces. In this setting, every Lipschitz map is differentiable almost everywhere, every countably rectifiable set admits an approximate tangent plane almost everywhere, and every integer-rectifiable current is represented by integration over a countably rectifiable set equipped with an integer-valued multiplicity and an orientation.

From now on, let $E=(\mathcal{U},G)$ be a Riemannian Hilbert domain (see Definition \ref{def:Riemannian_Hilbert_domain}). For notational convenience, we identify $E$ with the underlying set $\mathcal{U}$.  We also use the notation $\mathcal{L}^n$ for the Lebesgue measure on $\mathbb{R}^n$, and $\mathcal{H}^n$ for the $n$-dimensional Hausdorff measure (which is well-defined in every metric space).

\subsubsection*{Differentiability of Lipschitz maps}

In \cite[Theorem 3.5]{Ambrosio-Kirchheim2000}, Ambrosio and Kirchheim proved that every Lipschitz map $\varphi:\mathbb{R}^n\rightarrow Y$ into a Banach space $Y$ is weak*-differentiable and metrically differentiable at $\mathcal{L}^n$-almost every point. If $Y$ is a Hilbert space, then weak*-differentiability is simply weak differentiability. Since weak convergence together with convergence of norms implies strong convergence in Hilbert spaces, it follows that every Lipschitz map $\varphi:\mathbb{R}^n\to Y$ is Fr\'{e}chet-differentiable at $\mathcal{L}^n$-almost every point. This proves the following corollary.

\begin{corollary}\label{cor:Lipschitz_differentiability}
   Let $\varphi:\mathbb{R}^n\rightarrow E$ be a Lipschitz map. Then $\varphi$ is Fr\'{e}chet-differentiable at $\mathcal{L}^n$-almost every point.  
\end{corollary}

Using the differentiability of Lipschitz maps, we can define tangent spaces to their images. 

\begin{definition}
    Let $\varphi:\mathbb{R}^n\rightarrow E$ be a Lipschitz map. Assume $B\subseteq \mathbb{R}^n$ is a Borel set such that $\varphi$ is one-to-one on $B$, and let $X=\varphi(B)$. For every $x\in X$ such that $\varphi$ is differentiable at $y=\varphi^{-1}(x)$ and $D_y\varphi$ has full rank, we define the \emph{approximate tangent space} to $X$ at $x$ as the image of the differential:
    \[
    \mathrm{Tan}^n(X,x):=(D_y\varphi)(\mathbb{R}^n).
    \]
\end{definition}

\begin{remark}
By definition, $\mathrm{Tan}^n(X,x)$ is an $n$-dimensional subspace of $T_xE$. The Riemannian structure on $E$ induces an inner product on $\mathrm{Tan}^n(X,x)$.
\end{remark}

Corollary \ref{cor:Lipschitz_differentiability} implies that for $\mathcal{H}^n$-almost every $x\in X$, $\varphi$ is differentiable at $y=\varphi^{-1}(x)$. Moreover, an application of the area formula \cite[Theorem 5.1]{Ambrosio-Kirchheim2000} shows that for $\mathcal{H}^n$-almost every $x\in X$, the differential $D_{\varphi^{-1}(x)} \varphi$ has full rank (this is analogous to Sard's Theorem). This proves the following corollary.

\begin{corollary}\label{cor:approx_tangent_spaces}
    Let $X=\varphi(B)\subseteq E$ as above. Then the approximate tangent space $\mathrm{Tan}^n(X,x)$ exists for $\mathcal{H}^n$-almost every $x\in X$.
\end{corollary}

In \cite[Lemma 5.6]{Ambrosio-Kirchheim2000}, Ambrosio and Kirchheim proved the following \emph{locality property} for approximate tangent spaces.

\begin{proposition}\label{prop:locality_property_for_tangents}
    Let $X_1=\varphi_1(B_1)$ and $X_2=\varphi_2(B_2)$ be two Lipschitz parameterizations as above. Then \[\mathrm{Tan}^n(X_1,x)=\mathrm{Tan}^n(X_2,x)\]
for $\mathcal{H}^n$-almost every $x\in X_1\cap X_2$. 
\end{proposition}
In particular, the approximate tangent space is, $\mathcal{H}^n$-almost everywhere, independent of the choice of Lipschitz parameterization.

Next, we recall the definition of \emph{tangential differentials}. Let $X=\varphi(B)\subseteq E$ as above, and let $\pi:E\rightarrow \Sigma$ be a Lipschitz function between Riemannian Hilbert manifolds. Then $\pi \circ \varphi:\mathbb{R}^n\rightarrow \Sigma$ is also Lipschitz function, and so it is differentiable $\mathcal{L}^n$-almost everywhere. Let $x\in X$ such that $\varphi$ and $\pi\circ \varphi$ are both differentiable at $y=\varphi^{-1}(x)$ and $D_y\varphi$ has full rank. Then, the equation
\[
D_y(\pi\circ \varphi) = D_x^X\pi \circ D_y\varphi
\]
uniquely defines a linear map
\[
D_x^X\pi:\mathrm{Tan}^n(X,x)\rightarrow T_{\pi(x)}\Sigma.
\]
The map $D_x^X\pi$ is called the \emph{tangential differential} of $\pi$ at $x$. Note that $D_x^X\pi$ is defined for $\mathcal{H}^n$-almost every $x\in X$. 

\subsubsection*{Countably $\mathcal{H}^n$ rectifiable sets}
Recall the definition of a countably $\mathcal{H}^n$-rectifiable set, given in \cite[Definition 5.3]{Ambrosio-Kirchheim2000}.
\begin{definition}\label{def:countably_rectifiable_set}
    Let $X\subseteq E$ be an $\mathcal{H}^n$-measurable set. We say that $X$ is \emph{countably  $\mathcal{H}^n$-rectifiable} if there exist countably many sets $A_i\subseteq \mathbb{R}^n$ and Lipschitz functions $\varphi_i : A_i\rightarrow E$ such that 
    \[
    \mathcal{H}^n\left( X \setminus \bigcup_{i=1}^\infty \varphi_i(A_i) \right)=0.
    \]
\end{definition}

By decomposing each map $\varphi_i$ into countably many bi-Lipschitz maps (see \cite[Lemma 5.2]{Ambrosio-Kirchheim2000}) and applying Corollary \ref{cor:approx_tangent_spaces}, it follows that if $X$ is a countably $\mathcal{H}^n$-rectifiable set then $\mathrm{Tan}^n(X,x)$ exists for $\mathcal{H}^n$-almost every $x\in X$. Moreover, if $\pi:E\rightarrow \Sigma$ is a Lipschitz map, then the tangential differential 
\[
D_x^X\pi:\mathrm{Tan}^n(X,x)\rightarrow T_{\pi(x)}\Sigma
\]
is defined for $\mathcal{H}^n$-almost every $x\in X$. Using the locality property, it can be shown that $\mathrm{Tan}^n(X,x)$ and $D_x^X\pi$ do not depend on the Lipschitz parameterization of $X$. 

\begin{definition}\label{def:orientation_rectifiable}
    Let $X\subseteq E$ be a countably $\mathcal{H}^n$-rectifiable set. An \emph{orientation} on $X$ is an $n$-vector field $\tau=\tau_1\wedge \dots \wedge \tau _n$, where each $\tau_i$ is a Borel-measurable vector field on $X$, and for $\mathcal{H}^n$-almost every $x\in X$, the vectors $\tau_1(x),\dots ,\tau_n(x)$ form an orthonormal basis of $\mathrm{Tan}^n(X,x)$.
\end{definition}

\subsubsection*{Integral currents}

A countably $\mathcal{H}^n$-rectifiable current, equipped with an orientation and a multiplicity function, defines an $n$-dimensional current in $E$ as follows. 

\begin{definition}\label{def:associated_integer_rectifiable_current}
Let $X\subseteq E$ be a countably $\mathcal{H}^n$-rectifiable set, let $\theta\in L^1(X,\mathbb{N})$ and let $\tau$ be an orientation on $X$. We define the associated $n$-dimensional current $T=\llbracket X, \theta, \tau \rrbracket$ by
\[
T(fd\pi_1 \wedge \dots \wedge d\pi_n)=\int_Xf(x)\theta(x)\left\langle \bigwedge D_x^X\pi, \tau(x) \right\rangle d\mathcal{H}^n(x)
\]
where
\[
\bigwedge D_x^X\pi :=D_x^X\pi_1 \wedge\dots \wedge D_x^X\pi_n.
\] 
\end{definition}

Note that both $\tau(x)$ and the tangential differentials $D_x^X\pi_i$
are defined for $\mathcal{H}^n$-almost every $x\in X$. Thus, the above integral is well-defined. Moreover, $T$ is indeed an $n$-dimensional current in $E$. Its mass is
\[
\|T\| = \theta \mathcal{H}^n\llcorner X
\]
and its total mass is 
\[
\mathbf{M}(T)=\int_X \theta(x)d\mathcal{H}^n(x).
\]

The following theorem follows from \cite[Theorem 9.1]{ambrosio2000currents}, which is the analogous result for currents in Banach spaces.

\begin{theorem}\label{thm:integer-rectifiable_currents_in_Hilbert_manifolds}
    Let $T\in \mathbf{M}_n(E)$. Then $T\in \mathcal{I}_n(E)$ if and only if there exist a countably $\mathcal{H}^n$-rectifiable set $X$, a function $\theta\in L^1(X,\mathbb{N})$ and an orientation $\tau$ on $X$ such that $T=\llbracket X, \theta, \tau \rrbracket$.
\end{theorem}

\begin{remark}\label{rem:notation_for_[[M]]}
    We record the fact that smoothly embedded, oriented manifolds are a special case of integer-rectifiable currents. Indeed, let $\Phi:N\rightarrow E$ be a smooth embedding, where $N$ is an oriented, Riemannian $n$-dimensional manifold. Then the set $X=\Phi(N)$ is countably $\mathcal{H}^n$-rectifiable, and the orientation on $N$ induces an orientation $\tau$ on $X$. Taking multiplicity identically equal to 1 defines the integer-rectifiable current $\llbracket X, 1, \tau \rrbracket$. Equivalently, this current is equal to the pushforward $\Phi_\sharp\llbracket N\rrbracket$, where $\llbracket N\rrbracket$ is the canonical current in $N$ given by 
    \[
    \llbracket N \rrbracket (fd\pi_1\wedge \dots \wedge d\pi_n)= \int_N fd\pi_1\wedge \dots \wedge d\pi_n.
    \]

\end{remark}

\subsection{The slicing operator and the coarea formula}\label{subsec:slicing_currents}

We recall two useful tools: the slicing operator for currents and the coarea formula for countably $\mathcal{H}^n$-rectifiable sets. Both tools involve the intersection of a current with the level sets of a Lipschitz map, and are used in Section \ref{sec:slicing_method}. 

\subsubsection*{The slicing operator}

Let $E$ be a complete metric space. Let $T\in \mathbf{N}_n(E)$ be a normal current. We first define slicing by a Lipschitz function $f:E\rightarrow \mathbb{R}$, and then generalize to higher codimensions. For every $c\in \mathbb{R}$, the \emph{slicing} of $T$ by $f$ at $c$ is given by 
\begin{equation}\label{eq:slicing_operator}
    \left\langle T,f,c \right\rangle := \partial (T\llcorner \left\{ f<c \right\})-(\partial T)\llcorner \left\{ f<c \right\}.
\end{equation}
It follows from \cite[Theorem 5.6]{ambrosio2000currents} that, for $\mathcal{L}^1$-almost every $c\in \mathbb{R}$,
\[
\left\langle T,f,c \right\rangle\in \mathbf{N}_{n-1}(E)\quad \mathrm{and} \quad \mathrm{spt}(\left\langle T,f,c \right\rangle)\subseteq f^{-1}(c).
\]
Moreover, the slicing operator commutes with the boundary operator, up to sign (see \cite[Equation (5.13)]{ambrosio2000currents}):
\begin{equation*}
    \partial \left\langle T,f,c \right\rangle = - \left\langle \partial T,f,c \right\rangle.
\end{equation*}

Intuitively, we think of $\left\langle T,f,c \right\rangle$ as the intersection of $T$ with the level set $f^{-1}(c)$. This interpretation can also be seen geometrically from Equation (\ref{eq:slicing_operator}). Indeed, the boundary of $T\llcorner \left\{ f<c \right\}$ consists of the portion of $\partial T$ lying inside $\left\{ f<c\right\}$, as well as the new boundary component along $f^{-1}(c)$. Subtracting the former leaves exactly this new boundary component, which may be viewed as the portion of $T$ intersecting $f^{-1}(c)$.

Now consider a Lipschitz function $$f=(f_1,\dots,f_k):E\rightarrow \mathbb{R}^k,$$ where $0\leq k\leq n$. The slicing of $T\in \mathbf{N}_n(E)$ by $f$ at $c=(c_1,\dots,c_k)\in \mathbb{R}^k$ is defined iteratively:
\[
\left\langle T,f,c \right\rangle := \left\langle \left\langle \cdots \left\langle T,f_k,c_k \right\rangle \cdots,f_2,c_2 \right\rangle ,f_1,c_1 \right\rangle.
\]
Finally, consider a Lipschitz function $f:E\rightarrow \Sigma$, where $\Sigma$ is an \emph{oriented} $k$-dimensional Riemannian manifold and $0\leq k\leq n$.
Fix $c\in \Sigma$ and let $\varphi:U\rightarrow \mathbb{R}^k$ be a smooth, orientation-preserving chart with $c\in U$. The slicing of $T\in \mathbf{N}_n(E)$ by $f$ at $c$ is defined by
\[
\left\langle T,f,c \right\rangle := \left\langle T,\varphi\circ f,\varphi(c) \right\rangle.
\]
It can be verified that this definition is independent of the choice of the orientation-preserving chart. From \cite[Theorem 5.6]{ambrosio2000currents}, we have the following properties of the slicing operator.
\begin{proposition}\label{prop:slicing_currents}
    For $\mathrm{vol}_\Sigma$-almost every $c\in \Sigma$,
    \begin{enumerate}
        \item $\left\langle T,f,c \right\rangle\in \mathbf{N}_{n-k}(E).$
        \item $\mathrm{spt}(\left\langle T,f,c \right\rangle)\subseteq \mathrm{spt}(T)\cap f^{-1}(c)$.
        \item $\partial \left\langle T,f,c \right\rangle=(-1)^k \left\langle \partial T,f,c \right\rangle$.
    \end{enumerate}
\end{proposition}

\subsubsection*{Slicing integral currents in Riemannian Hilbert domains}

We now return to the special case where $E$ is a Riemannian Hilbert domain and $T\in \mathbf{I}_n(E)$. As seen in Theorem \ref{thm:integer-rectifiable_currents_in_Hilbert_manifolds}, we can write $T=\llbracket X, \theta, \tau \rrbracket$ where $X\subseteq E$ is a countably $\mathcal{H}^n$-rectifiable set, $\theta\in L^1(X,\mathbb{N})$ and $\tau$ is an orientation on $X$. 

In what follows, $\Sigma$ always denotes an oriented Riemannian manifold of dimension $0\leq k\leq n$.
Let $f:E\rightarrow \Sigma$ be a Lipschitz function. From \cite[Theorems 5.7, 9.7]{ambrosio2000currents}, we have the following properties of the slices of $T$ by $f$.

\begin{proposition}\label{prop:slicing_integral_currents}
    For $\mathrm{vol}_\Sigma$-almost every $c\in \Sigma$,
    \begin{enumerate}
        \item The set $X[c]:=X\cap f^{-1}(c)$ is countably $\mathcal{H}^{n-k}$-rectifiable. 
        \item $\left\langle T,f,c \right\rangle\in\mathbf{I}_{n-k}(E)$.
        \item There exists an orientation $\tau_c$ on $X[c]$ such that 
        $$\left\langle T,f,c \right\rangle = \llbracket X[c], \theta, \tau_c\rrbracket.$$
    \end{enumerate}
\end{proposition}

\begin{remark}
    By following the proof of \cite[Theorem 9.7]{ambrosio2000currents}, it follows that for $\mathrm{vol}_\Sigma$-almost every $c\in \Sigma$, the orientation $\tau_c$ on $X[c]$ is induced by the orientations on $X$ and $\Sigma$ in the following way. Let $x\in X[c]$ such that the approximate tangent $\mathrm{Tan}^{n-k}(X[c],x)$ and the tangential differential $$D_x^{X}f:\mathrm{Tan}^{n}(X,x)\rightarrow T_c\Sigma$$ are well-defined, and $D_x^{X}f$ has full rank $k$.
    Choose $v_1,\dots ,v_k\in \mathrm{Tan}^n(X,x)$ such that $$D_x^Xf(v_1),\dots ,D_x^Xf(v_k)$$ form a positively oriented basis of $T_c\Sigma$. Then a basis $e_1,\dots,e_{n-k}$ of $\mathrm{Tan}^{n-k}(X[c],x)$ is declared positively oriented if 
    \[
    v_1,\dots,v_k,e_1,\dots,e_{n-k}
    \]
    is a positively oriented basis of $\mathrm{Tan}^n(X,x)$.
\end{remark}

\subsubsection*{The coarea formula}

We continue to assume that $E$ is a Riemannian Hilbert domain, and that $\Sigma$ is an oriented Riemannian manifold of dimension $0\leq k\leq n$. We now recall the coarea formula for countably $\mathcal{H}^n$-rectifiable sets in $E$.

First, recall the definition of the $k$-dimensional Jacobian of a linear map. Let $L:A\rightarrow B$ be a bounded linear map between Hilbert spaces. For every $k\geq 1$, the \emph{k-dimensional Jacobian} $J^k(L)$ is defined as
\[
J^k(L):=\sup \left\{ \| Le_1 \wedge \dots \wedge Le_k \| : e_1,\dots,e_k\in A\;\text{are orthonormal} \right\}.
\]
In particular, if $k=\dim A$ then $J^k(L)$ coincides with the usual Jacobian of $L$.

Given a Lipschitz function $f:E\rightarrow \Sigma$ and a countably $\mathcal{H}^n$-rectifiable set $X\subseteq E$, recall that the tangential differential 
\[
D_x^Xf:\mathrm{Tan}^n(X,x)\rightarrow T_{f(x)}\Sigma
\]
is defined for $\mathcal{H}^n$-almost every $x\in X$. In that case, we denote
\begin{equation}
    J_x^k\bigl(\left.f\right|_{X}\bigr):= J^k(D_x^Xf).
\end{equation}

From \cite[Theorem 9.4]{Ambrosio-Kirchheim2000}, we get the following coarea formula for countably $\mathcal{H}^n$-rectifiable sets.

\begin{theorem}[Coarea Formula]\label{thm:rectifiable_coarea_formula}
Let $X\subseteq E$ be a countably $\mathcal{H}^n$-rectifiable set and let $f:E\rightarrow \Sigma$ be a Lipschitz function. Denote $X[c]:=X\cap f^{-1}(c)$ for $c\in \Sigma$. Then, for every Borel-measurable function $g:X\rightarrow [0,\infty]$,
    \[
    \int _X g(x)J_x^k\bigl(\left.f\right|_{X}\bigr)d\mathcal{H}^n(x)=\int_\Sigma \left( \int_{X[c]} g(y)d\mathcal{H}^{n-k}(y) \right)d\mathrm{vol}_\Sigma^k(c).
    \]    
\end{theorem}

We remark that in \cite[Theorem 9.4]{Ambrosio-Kirchheim2000}, the Jacobian of $D_x^X f$ is replaced with a more general quantity $C^k(D_x^Xf)$, which is also defined for Banach spaces. However, it is easy to verify that the two quantities coincide for Hilbert spaces, and more generally Riemannian Hilbert domains.

As a corollary, we show that two integral currents with the same slices must be equal, provided that the slicing function is non-degenerate. 

\begin{corollary}\label{cor:coarea_equailty_rectifiable}
    Let $T_1,T_2\in \mathbf{I}_n(E)$, and write $T_i=\llbracket X_i,\theta_i,\tau_i\rrbracket$ for $i=1,2$. Let $f:E\rightarrow \Sigma$ be a Lipschitz function. Assume:
    \begin{itemize}
        \item For $i=1,2$, $J_x^k\bigl(\left.f\right|_{X_i}\bigr)>0$ for $\mathcal{H}^n$--almost every $x\in X_i$.
        \item For $\mathrm{vol}_\Sigma$-almost every $c\in \Sigma$, $\left\langle T_1,f,c\right\rangle=\left\langle T_2,f,c\right\rangle
        $
        
    \end{itemize}
    Then $T_1=T_2$.
\end{corollary}

\begin{proof}
Let $R=T_1-T_2$. Note that $R\in \mathbf{I}_n(E)$. We need to prove $R=0$.

Write $R=\llbracket X_R,\theta_R,\tau_R \rrbracket$. We first show that
\[
J_x^k\bigl(\left.f\right|_{X_R}\bigr)>0
\]
for $\mathcal{H}^n$-almost every $x\in X_R$. To see this, set $X:=X_1\cup X_2$. Then $X$ is countably $\mathcal{H}^n$-rectifiable, and from the locality property of the approximate tangent spaces (Proposition \ref{prop:locality_property_for_tangents}), for $i=1,2$ we have
\[
\mathrm{Tan}(X,x)=\mathrm{Tan}(X_i,x) 
\]
for $\mathcal{H}^n$-almost every $x\in X_i$. Note that $\|R\|\leq \|T_1\|+\|T_2\|$, which implies
\[
\mathcal{H}^n(X_R\setminus X)=0.
\]
Again by the locality property, we have
\[
\mathrm{Tan}(X_R,x)=\mathrm{Tan}(X,x) 
\]
for $\mathcal{H}^n$-almost every $x\in X_R$. Then, the first assumption implies
\[
J_x^k\bigl(\left.f\right|_{X_R}\bigr)=J^k\bigl(D_x^{X_R}f\bigr)>0
\]
for $\mathcal{H}^n$-almost every $x\in X_R$.

Next, we apply the coarea formula on $X_R$ and use Proposition \ref{prop:slicing_integral_currents}:
\begin{align*}
\int_{X_{R}}\theta_{R}(x)J_x^k\bigl(\left.f\right|_{X_R}\bigr)d\mathcal{H}^{n}(x) & =\int_{\Sigma}\left(\int_{X_{R}[c]}\theta_{R}(y)d\mathcal{H}^{n-k}(y)\right)d\mathrm{vol}_{\Sigma}^{k}(c)\\
 & =\int_{\Sigma}\mathbf{M}\left(\left\langle R,f,c\right\rangle \right)d\mathrm{vol}_{\Sigma}^{k}(c).
\end{align*}
The second assumption implies $\mathbf{M}\left(\left\langle R,f,c\right\rangle \right)=0$ for $\mathrm{vol}_\Sigma$-almost every $c\in \Sigma$. Therefore, 
\[
\int_{X_{R}}\theta_{R}(x)J_x^k\bigl(\left.f\right|_{X_R}\bigr)d\mathcal{H}^{n}(x)=0.
\]
But $\theta_R(x)>0$ for every $x\in X_R$ (by convention) and $J_x^k\bigl(\left.f\right|_{X_R}\bigr)>0$ for $\mathcal{H}^n$-almost every $x\in X_R$, as explained above. This forces $\mathcal{H}^n(X_R)=0$, which in turn implies $R=0$, thus completing the proof.
\end{proof}

\subsection{Mass-minimizing currents}

In this short subsection we record a simple fact about mass-minimizing integral currents, used in Section \ref{sec:slicing_method}. We note that mass-minimizing currents are of great independent interest and lie at the center of a deep regularity theory \cite{Almgren2000, DeLellisSpadaro2014}. We will not need any of these regularity results here. 

\begin{definition}\label{def:mass_minimizing_current}
    An integral current $S\in \mathbf{I}_n(E)$ is called \emph{mass-minimizing} if for every $T\in \mathbf{I}_n(E)$ with $\partial T=\partial S$ we have 
    \[\mathbf{M}(T)\geq \mathbf{M}(S).\]
    We say that $S$ is \emph{strictly mass-minimizing} if, in addition, equality holds only when $T=S$. 
\end{definition}

\begin{lemma}\label{lem:mass_minimizing}
    Let $S\in \mathbf{I}_n(E)$ and let $A\subseteq E$ be a Borel subset such that $S\llcorner A\in \mathbf{I}_n(E)$. If $S$ is strictly mass-minimizing then $S\llcorner A$ is strictly mass-minimizing.  
\end{lemma}

\begin{proof}
Assume that $S$ is strictly mass-minimizing and that $S':=S\llcorner A$ is an integral current. Let $T'\in \mathbf{I}_n(E)$ satisfy $\partial T'=\partial S'$. We prove $\mathbf{M}(T')\geq\mathbf{M}(S')$. 

Define $T=S-S'+T'$. From linearity of the boundary operator, we have
\[
\partial T=\partial S-\partial S' +\partial T'=\partial S.
\]
Since $S$ is mass-minimizing, we get $\mathbf{M}(T)\geq \mathbf{M}(S)$.  

Next, note that
\begin{align*}
\mathbf{M}(S) & =\mathbf{M}(S\llcorner A)+\mathbf{M}(S\llcorner(E\setminus A))=\mathbf{M}(S')+\mathbf{M}(S-S'),\\
\mathbf{M}(T) & \leq\mathbf{M}(S-S')+\mathbf{M}(T')
\end{align*}
where the second line follows from the triangle inequality. Overall, we get
\[
\mathbf{M}(T')\geq \mathbf{M}(T)-\mathbf{M}(S-S')\geq \mathbf{M}(S)-\mathbf{M}(S-S')=\mathbf{M}(S').
\]
This proves that $S'$ is mass-minimizing.

To prove that it is \emph{strictly} mass-minimizing, assume further that $\mathbf{M}(T')=\mathbf{M}(S')$, and let us prove $T'=S'$. Indeed, in this case
\[
    \mathbf{M}(S)\leq \mathbf{M}(T)\leq\mathbf{M}(S-S')+\mathbf{M}(T')=\mathbf{M}(S-S')+\mathbf{M}(S')=\mathbf{M}(S),
\]
thus $\mathbf{M}(T)=\mathbf{M}(S)$. Since $S$ is strictly mass-minimizing, we deduce $T=S$. From the definition of $T$ we immediately get $T'=S'$, as desired. 
\end{proof}

\subsection{Weak and flat topology}\label{subsec:weak_flat_topologies}
There are two fundamental notions of convergence for integral currents in a
metric space: the weak and flat convergences.

Let $\left\{ T_m \right\}\subseteq \mathbf{I}_n(E)$ be a sequence of $n$-dimensional integral currents. we say that it \emph{weakly converges} to some current $T$ if for every $fd\pi_1\wedge \dots\wedge d\pi_n\in\mathcal{D}^n(E)$, 
\[
\lim_{m\rightarrow\infty}T_m(fd\pi_1\wedge \dots\wedge d\pi_n)=T(fd\pi_1\wedge \dots\wedge d\pi_n).
\]
In \cite[Theorem 8.5]{ambrosio2000currents}, Ambrosio and Kirchheim prove the following important \emph{closure theorem} for integral currents.

\begin{theorem}
Let $\left\{ T_m \right\}\subseteq \mathbf{I}_n(E)$ be a sequence weakly converging to a current $T$. Assume 
\[
\sup_{m\in \mathbb{N}}(\mathbf{M}(T_m)+\mathbf{M}(\partial T_m))<\infty.
\]
Then $T\in \mathbf{I}_n(E)$.
\end{theorem}

To define the flat topology on $\mathbf{I}_n(E)$, we first define the \emph{flat norm}: 
\[
\mathcal{F}(T):=\inf \left\{ \mathbf{M}(R)+\mathbf{M}(S):R\in \mathbf{I}_n(E),\;S\in \mathbf{I}_{n+1}(E),\;T=R+\partial S \right\}.
\]
We say that a sequence $\left\{ T_m\right\}\subseteq \mathbf{I}_n(E)$ converges to a current $T$ in the \emph{flat topology} if there exist sequences $\left\{U_m \right\}\subseteq \mathbf{I}_n(E)$ and $\left\{ V_m\right\}\subseteq \mathbf{I}_{n+1}(E)$ such that
\[
T_m-T=U_m+\partial V_m, \quad \lim_{m\rightarrow \infty}\mathbf{M}(U_m)=\lim_{m\rightarrow \infty}\mathbf{M}(V_m)=0.
\]
Convergence in the flat topology implies convergence in the weak topology. A partial converse is proved in \cite{Wenger2007}.

\section{Supplementary Results}

\subsection{Deducing boundary rigidity of almost Euclidean manifolds}

The following corollary of Theorem  \ref{thm:main_theorem} follows from the special case where $\Sigma$ is a single point. It is the same as the result of Burago and Ivanov \cite{Burago-Ivanov-2010} on boundary
rigidity of almost Euclidean manifolds, except that it assumes $C^m$-closeness to the Euclidean metric in place of $C^2$-closeness.

\begin{corollary}\label{cor:deducing_Burago_Ivanov}
    Let $M\subseteq \mathbb{R}^n$ be a compact smooth domain. There exists a sufficiently large integer $m$ and a $C^m$-neighborhood $U$ of the Euclidean metric $g_{\mathrm{Euc}}$ on $M$, such that for every $g\in U$, the manifold $(M,g)$ is a strict orientable minimal filling and is boundary rigid. 
\end{corollary}

As mentioned in Section \ref{sec:introduction}, careful analysis shows that one may take $m=8$. 

\begin{proof}
Fix an integer $m\geq 2$ sufficiently large for the application of
Theorem \ref{thm:main_theorem}.
Since simplicity is an open condition in the $C^2$ topology
(cf.\ the proof of Proposition 3.8.7 in
\cite{PaternainSaloUhlmann2023}), there exists $0<\kappa<1/n$
such that $(\mathbb{D}^n,g)$ is simple whenever
\begin{equation}\label{eq:Cm_bound}
    \|g-g_{\mathrm{Euc}}\|_{C^m(\mathbb{D}^n)}\leq \kappa.
\end{equation}

Every metric $g$ satisfying (\ref{eq:Cm_bound}) also satisfies
\[
    \|g\|_{C^m}\leq \|g_{\mathrm{Euc}}\|_{C^m}+\kappa,
    \qquad
    (1-\kappa)g_{\mathrm{Euc}}\leq g\leq
    (1+\kappa)g_{\mathrm{Euc}}.
\]
Moreover, by simplicity of $(\mathbb{D}^n,g)$ and the lower
bound on $g$, we have
\[
    \mathrm{inj}_g(0)
    =\mathrm{dist}_g(0,\partial\mathbb{D}^n)
    \geq\sqrt{1-\kappa}.
\]
We have therefore established, for every metric $g$ satisfying (\ref{eq:Cm_bound}), a uniform upper bound on $\|g\|_{C^m}$, a uniform ellipticity
bound on $g$ and a uniform positive lower bound on the injectivity radius of $\Sigma=\left\{ 0 \right\}$ (for which the second fundamental form
vanishes trivially). Overall, from the quantitative assertion of Theorem \ref{thm:main_theorem} we obtain a constant $\varepsilon>0$, depending only on $\kappa$, such that the following holds. For every metric $g$ satisfying (\ref{eq:Cm_bound}), the closed geodesic ball
$\overline{B}_g(0,\varepsilon)$ and all its compact smooth
subdomains are strict orientable minimal fillings and are
boundary rigid. Note that for every such metric $g$ we have $\varepsilon_0\mathbb{D}^n \subseteq \overline{B}_g(0,\varepsilon)$ where $\varepsilon_0:=\varepsilon/\sqrt{1+\kappa}$.

Now let $M\subseteq\mathbb{R}^n$ be a compact smooth domain.
By rescaling, we may assume that
$M\subseteq\varepsilon_0\mathbb{D}^n$.
A standard extension argument (using, for example, the Seeley
extension theorem \cite{Seeley-1964} in boundary charts and
a partition of unity) yields a constant $C_M>0$ such that
every smooth symmetric $2$-tensor $s$ on $M$ admits a smooth
extension $\tilde{s}$ to $\mathbb{D}^n$ satisfying
\[
    \|\tilde{s}\|_{C^m(\mathbb{D}^n)}
    \leq C_M\|s\|_{C^m(M)}.
\]

Let $g$ be a smooth metric on $M$ satisfying
\[
    \|g-g_{\mathrm{Euc}}\|_{C^m(M)}
    \leq \frac{\kappa}{C_M}.
\]
Applying the above extension argument to
$s=g-g_{\mathrm{Euc}}$, we obtain an extension
$\tilde{g}:=g_{\mathrm{Euc}}+\tilde{s}$ of $g$ to $\mathbb{D}^n$ satisfying
(\ref{eq:Cm_bound}). In particular, $\tilde{g}$ is a
Riemannian metric. Since
\[
    M\subseteq\varepsilon_0\mathbb{D}^n
    \subseteq\overline{B}_{\tilde{g}}(0,\varepsilon),
\]
it follows that $(M,g)$ is a strict minimal orientable
filling and is boundary rigid. This completes the proof of the corollary.
\end{proof}

\subsection{Minimal submanifolds are locally volume-minimizing}

In the proof of Theorem \ref{thm:locally_volume_minimizing}, we used the fact that finite-dimensional minimal submanifolds of Riemannian Hilbert domains are locally volume-minimizing. Here, volume minimality is interpreted in the strong sense of strict mass minimality of the induced integral current. For completeness, we provide a proof of this fact below. The argument is based on another application of the Lawlor-Morgan slicing method, as developed in Section \ref{sec:slicing_method}.

Formally, let $(\mathcal{U},G)$ be a Riemannian Hilbert domain, and let $N\subseteq \mathcal{U}$ be a smoothly
embedded, oriented, $n$-dimensional compact submanifold (possibly with boundary). Let $h=G|_N$ denote the induced metric on $N$, and let $\overline{B}_G(x,r)$ denote the closed $G$-geodesic ball of radius $r$ centered at $x$. 

\begin{theorem}\label{thm:quantitative_volume_minimization_radius}
    Assume that $N$ is minimal submanifold of $(\mathcal{U},G)$, and fix $x\in \mathrm{Int}(N)$. Then there exists a constant $r>0$ such that the integral current induced by $N\cap \overline{B}_G(x,r)$ is strictly mass-minimizing in $(\overline{B}_G(x,r),G)$. 

    Moreover, $r$ can be chosen to depend only on upper bounds on $\|G\|_{C^m}$ and $\|\mathrm{II}_N\|$ for some sufficiently large integer $m$, a uniform ellipticity bound on $G$, and positive lower bounds on the normal injectivity radius of $N$ and on $d_h(x,\partial N)$. 
\end{theorem}
As mentioned above, the proof follows another application of the slicing method from Section \ref{sec:slicing_method}.
The idea is to slice $N$ into $1$-dimensional curves, which
become geodesics with respect to the metric induced by the slicing. The theorem then follows from the local length-minimality of geodesics, a classical result that carries over to the setting of Riemannian Hilbert domains and remains valid in the stronger sense of strict mass-minimality of the induced integral currents.

We begin with the following observation.

\begin{proposition}\label{prop:normal_neighborhood_geodesics}
    There exists $r_0>0$ such that every geodesic segment
$\gamma:[0,1]\rightarrow\overline{B}_G(x,r_0)$ is strictly
length-minimizing among all Lipschitz curves in $\mathcal{U}$
with the same endpoints.

Moreover, $r_0$ can be chosen to depend only on an upper bound on $\|G\|_{C^m}$ for some sufficiently large integer $m$, a uniform ellipticity bound on $G$, and a positive lower bound on the injectivity radius at $x$. 
\end{proposition}
The proof follows from the standard argument given in \cite[Proposition 4.2]{doCarmo1992}. Although the cited result is stated for finite-dimensional Riemannian manifolds and piecewise $C^1$ curves, the proof carries over directly to Riemannian Hilbert manifolds and Lipschitz curves (using almost-everywhere differentiability of Lipschitz curves). 
Moreover, standard ODE estimates for the geodesic equation and uniformity of the inverse function theorem with respect to initial data allow the argument to be made uniform under the stated bounds.

Since our ultimate notion of minimization is strict mass-minimization of the induced integral current, we also need the following lemma. 

\begin{lemma}\label{lem: Lipschitz_minimal_is_current_minimal}
    Let $\gamma: [0,1]\rightarrow \overline{B}_G(x,r_0)$ be a Lipschitz curve. Assume that $\gamma$ is strictly length-minimizing among all Lipschitz curves in $\overline{B}_G(x,r_0)$ with the same endpoints. Then the integral $1$-current induced by $\gamma$ is strictly mass-minimizing in $(\overline{B}_G(x,r_0),G)$. 
\end{lemma}

\begin{proof}[Proof of Lemma~\ref{lem: Lipschitz_minimal_is_current_minimal}]
Let $x_1=\gamma(0)$ and $x_2=\gamma(1)$. Let $S$ denote the integral $1$-current induced by $\gamma$. 
Note that $\partial S= \delta_{x_2}-\delta_{x_1}$, where $\delta_x$ denotes the $0$-current induced by the point $x$.

Let $T$ be an integral $1$-current in $\overline{B}_G(x,r_0)$ satisfying $\partial T= \delta_{x_2}-\delta_{x_1}$. By definition of the boundary of a metric current, for every Lipschitz function $f:\mathcal{U}\rightarrow \mathbb{R}$ we have
\[
T(1,f)=(\delta_{x_2}-\delta_{x_1}) (f) = f(x_2)-f(x_1). 
\]
In particular, take $f$ to be the distance function $f(x)=d_G(x,x_1)$.
Then $f$ is $1$-Lipschitz. From the definition of the mass of a metric current,
\[
|T(1,f)|\leq \mathrm{Lip}(f) \mathbf{M}_G(T) \leq \mathbf{M}_G(T).
\]
On the other hand, since $S$ is induced by a length-minimizing curve,
\[
|T(1,f)|=|f(x_2)-f(x_1)|=d_G(x_1,x_2)=\mathbf{M}_G(S).
\]
This proves $\mathbf{M}_G(T)\geq \mathbf{M}_G(S)$, thus $S$ is mass minimizing.

To prove that $S$ is \emph{strictly} mass minimizing, assume $\mathbf{M}_G(T)= \mathbf{M}_G(S)$. We use the decomposition theorem for integral $1$-currents in complete metric spaces, given in \cite{BonicattoDelNinPasqualetto2022}. The theorem provides a decomposition of $T$ into countably many components $T=\sum_i T_i$ such that
\[
\mathbf{M}_G(T)=\sum_i \mathbf{M}_G(T_i), \quad \mathbf{M}_G(\partial T)=\sum_i \mathbf{M}_G(\partial T_i)
\]
and each current $T_i$ is induced either by an injective Lipschitz curve (\emph{non-closed} component) or by an injective Lipschitz loop (\emph{closed} component). Note that
\[
\mathbf{M}_G(\partial T_i)=
\begin{cases}
2 & \text{if } T_i \text{ is non-closed},\\
0 & \text{if } T_i \text{ is closed}.
\end{cases}
\]
Since $\mathbf{M}_G(\partial T)=2$, additivity of the boundary mass implies that exactly one component is non-closed. Call it $T_0$. All remaining components $C_i$ are closed loops. Since closed loops have zero boundary, we get $\partial T_0 =\partial T=\delta_{x_2}-\delta_{x_1}$. Therefore $T_0$ is induced by a Lipschitz curve $\alpha$ joining $x_1$ to $x_2$. 
Overall, we have
\[
L_G(\gamma) =\mathbf{M}_G(S)=\mathbf{M}_G(T)\geq \mathbf{M}_G(T_0)=L_G(\alpha).
\]
However, $\gamma$ is strictly minimizing among Lipschitz curves joining $x_1$ to $x_2$. This implies that $\alpha=\gamma$ up to reparameterization, which in turn implies $T_0=S$. Finally, it follows that the total mass of all closed components $C_i$ must be zero, thus $T=T_0=S$ as desired. 
\end{proof}

\begin{proof}[Proof of Theorem \ref{thm:quantitative_volume_minimization_radius}]
    To apply the general framework of Section \ref{subsec:general_slicing}, we first define an $(n-1)$-dimensional submanifold $\Sigma\subseteq N$ passing through $x$. Choose $\rho_x$ small enough such that the exponential map
    \[
    \exp_x^h:B_{h_x}(0,\rho_x)\rightarrow B_h(x,\rho_x)
    \]
    is a diffeomorphism. Define 
    \[
    \Sigma=\exp_x^h(\Pi\cap \overline{B}_{h_x}(0,\rho_x/2))
    \]
    where $\Pi$ is an arbitrary $(n-1)$-dimensional subspace of $T_xN$. Then $\Sigma$ is a smoothly embedded, oriented $(n-1)$-dimensional compact submanifold of $N$ (with boundary). By Lemma \ref{lem:N_epsilon(Sigma)}, there exists a constant $\varepsilon_0>0$ such that the nearest-point projection $$ P_{\Sigma}:N_{\varepsilon_0}(\Sigma)\rightarrow \Sigma$$
    is a smooth Lipschitz submersion and $J^{n-1}P_{\Sigma}\in [1/2,2]$. Let $N_0=N_{\varepsilon_0}(\Sigma)$. 

    Similarly, by Lemma \ref{lem:V_delta(N)} there exists a constant $\delta_0>0$ such that the nearest-point projection
    \[
    P_N:\mathcal{V}_{\delta_0}(N_0)\rightarrow N_0
    \]
    is a smooth Lipschitz submersion and $J^{n-1}(P_{\Sigma}\circ P_N)\in [1/4,4]$.
    
    Let $\mathcal{V}_0=\mathcal{V}_{\delta_0}(N_0)$ and let $f=P_\Sigma \circ P_N:\mathcal{V}_0\rightarrow \Sigma$ be the slicing function. Recall the following notations. For every $c\in \Sigma$. let
    \[
    \mathcal{V}_0[c]=f^{-1}(c), \quad N_0[c]=N_0\cap f^{-1}(c).
    \]
    We also define a new metric on $\mathcal{V}_0$ by $$\tilde{G}=\left(J^{n-1}f \right)^{-2}G$$
    (this is Equation (\ref{eq:tilde_G}) with $k=n-1$) and let $\tilde{G}_c=\tilde{G}|_{\mathcal{V}_0[c]}$ for every $c\in \Sigma$.

    By assumption, $N$ is a minimal submanifold of $(\mathcal{U},G)$. Theorem \ref{thm:general_minimal_submanifold_slicing} then implies that for every $c\in \Sigma$, the slice $N_0[c]$ is a minimal submanifold of $(\mathcal{V}_0[c], \tilde{G}_c)$. Since $\dim \Sigma =n-1$, the slices $N_0[c]$ are $1$-dimensional; that is, each slice $N_0[c]$ is a geodesic in $(\mathcal{V}_0[c],\tilde{G}_c)$.  For each $c\in \Sigma$, let $r_0(c)$ be the positive constant provided by Proposition \ref{prop:normal_neighborhood_geodesics}, applied to $(\mathcal{V}_0[c],\tilde{G}_c)$ at the point $c$. (Strictly speaking, Proposition \ref{prop:normal_neighborhood_geodesics} does not apply directly to $(\mathcal{V}_0[c],\tilde{G}_c)$, since it is not a Riemannian Hilbert domain; however, it can be identified with a Hilbert domain through uniformly bounded local trivializations).

   Moreover, we claim that there exists a positive $\delta_1$ such that $r_0(c)\geq \delta_1$ for every $c\in \Sigma$. Indeed, the assumed bounds on $G$ and $\mathrm{II}_N$ imply uniform bounds on the metrics $\tilde{G}_c$, and standard estimates for the exponential map yield a uniform positive lower bound on the injectivity radii at $c$ (we omit the details, which involve standard but somewhat technical estimates). Then, the existence of $\delta_1$ follows from the quantitative assertion of Proposition \ref{prop:normal_neighborhood_geodesics}.

    Let $\mathcal{B}_c$ denote the closed geodesic ball of radius $\delta_1$ centered at $c$ in $(\mathcal{V}_0[c],\tilde{G}_c)$. From Proposition \ref{prop:normal_neighborhood_geodesics}, the geodesic segment $N_0[c]\cap \mathcal{B}_c$ is strictly length-minimizing in $(\mathcal{B}_c,\tilde{G}_c)$ among Lipschitz curves with the same endpoints. It then follows from Lemma \ref{lem: Lipschitz_minimal_is_current_minimal} that the integral current induced by $N_0[c]\cap \mathcal{B}_c$ is strictly mass-minimizing in $(\mathcal{B}_c,\tilde{G}_c)$. 

We can now complete the proof. Assuming a positive lower bound on the normal injectivity radius $\mathrm{inj}^\perp (N)\geq \rho_N$,  define
    \[
    \varepsilon_1 = \min \left\{\varepsilon_0, \delta_0, \frac{1}{8}\delta_1,\frac{1}{4}\rho_x, \frac{1}{4}\rho_N \right\}
    \]
    and 
    \[
    N_1:=N_{\varepsilon_1}(\Sigma)\subseteq N_0, \quad \mathcal{V}_1:=\mathcal{V}_{\varepsilon_1}(N_1) \subseteq \mathcal{V}_0.
    \]
    As in the proof of Theorem \ref{thm:locally_volume_minimizing}, we deduce from Theorem \ref{thm:general_strict_minimality_slicing} that the integral current induced by $N_1$ is strictly mass-minimizing in $(\mathcal{V}_1,G)$.
    \begin{claim}
        Let $r= \varepsilon_1/4$. Then 
        \[
        N\cap \overline{B}_{G}(x,r)\subseteq N_1, \qquad \overline{B}_G(x,r) \subseteq \mathcal{V}_1.
        \]
    \end{claim}
    \begin{proof}
        We first prove $\overline{B}_G(x,r) \subseteq \mathcal{V}_1$. Let $y\in \overline{B}_G(x,r)$; then there exists a curve $\gamma:[0,1]\rightarrow \mathcal{U}$ of length $\ell(\gamma)<\varepsilon_1/3$. Let $t^*$ be the supremum of all $t$ with $\gamma([0,t])\subseteq \mathcal{V}_1$. Since $\mathcal{V}_1$ is closed, $\gamma([0,t_*])\subseteq \mathcal{V}_1$. Assume by contradiction $t^*<1$. Then $\varphi:= \gamma(t^*)$ lies on $\partial \mathcal{V}_1$. Write $\varphi=\exp_p^G(v)$ where $p=P_N(\varphi)$ and $\|v\|_G\leq \varepsilon_1$. 

        Recall from Lemma \ref{lem:V_delta(N)} that $\|DP_N\|\leq 2$. Therefore the curve $P_N\circ \gamma|_{[0,t^*]}$ joins $x$ to $p$ and its length is at most $2\ell(\gamma)$. Hence $$d_h(x,p)\leq 2\ell(\gamma)<\varepsilon_1.$$
        Since $\varepsilon_1\leq \rho_x/4$, this implies $p\in \mathrm{Int}(N_1)$. A boundary point of $V_1$ over an interior point of $N_1$ must satisfy $|v|=\varepsilon_1$. Therefore $d_G(p,\varphi)=\varepsilon_1$. But on the other hand,
        $$d_G(p,\varphi)\le d_G(p,x)+d_G(x,\varphi)\le d_h(p,x)+\ell(\gamma)\le 3\ell(\gamma)<\varepsilon_1,$$
    a contradiction. Therefore $t^*=1$ and $y\in \mathcal{V}_1$.

    For the first part of the claim, note that
    \[
    N\cap \overline{B}_G(x,r)\subseteq N\cap\mathcal{V}_1=N_1,
    \]
where the last equality holds because $\varepsilon_1$ is chosen to be smaller than the normal injectivity radius of $N$.
    \end{proof}
Since $N_1$ induces a strictly mass-minimizing current and strict mass-minimization is a hereditary property (Lemma \ref{lem:mass_minimizing}), we conclude that the integral current induced by $N\cap \overline{B}_{G}(x,r)$ is strictly mass-minimizing in $(\overline{B}_G(x,r),G)$. 

Finally, to see that $r=\varepsilon_1/4$ can be chosen to depend only on the assumed bounds on $G$ and $N$, it suffices to show that this is the case for each of the constants used to define $\varepsilon_1$, namely $\varepsilon_0,\delta_0, \delta_1, \rho_x,\rho_N$. First, $\rho_N$ is already the assumed lower bound on the normal injectivity radius of $N$. For $\delta_1$, this follows from Proposition \ref{prop:normal_neighborhood_geodesics}, as explained above. For $\varepsilon_0$ and $\delta_0$, this follows by inspecting the proofs of Lemmas \ref{lem:N_epsilon(Sigma)} and \ref{lem:V_delta(N)}, and noting that the estimates used to control the relevant exponential maps and their inverses, as well as the radii on which these maps are well-defined and injective, depend only on the assumed bounds on $G$ and $N$ (again, we omit the technical details, which involve only standard estimates). For $\rho_x$, this follows from a similar argument (controlling the derivatives of the exponential map $\exp_x^h$ and its inverse), combined with the assumed lower bound on $d_h(x,\partial N)$.
\end{proof}

\end{document}